\documentclass[11pt,letterpaper]{article}
\usepackage[T1]{fontenc}
\usepackage[utf8]{inputenc}
\usepackage{lmodern,amsmath,amssymb,amsthm,mathtools}
\usepackage[margin=1.07in,headheight=15pt,headsep=17pt,footskip=28pt]{geometry}
\usepackage{microtype,booktabs,array,longtable,xcolor,tikz}
\usetikzlibrary{arrows.meta,positioning,calc}
\usepackage{fancyhdr,xurl}
\definecolor{ink}{HTML}{132F45}
\definecolor{teal}{HTML}{006963}
\definecolor{light}{HTML}{EBF5F2}
\usepackage[colorlinks,linkcolor=teal,citecolor=teal,urlcolor=teal,
 pdftitle={A formally verified proof of the critical connectivity of Kuramoto networks},
 pdfauthor={Ting-Chun Huang}]{hyperref}
\usepackage{etoolbox}
\allowdisplaybreaks[2]
\newtheorem{theorem}{Theorem}[section]
\newtheorem{lemma}[theorem]{Lemma}
\newtheorem{proposition}[theorem]{Proposition}
\newtheorem{corollary}[theorem]{Corollary}
\theoremstyle{definition}

\theoremstyle{remark}

\numberwithin{equation}{section}
\newcommand{\evidence}[1]{\hypertarget{back#1}{}\textsuperscript{\hyperlink{lean#1}{\textsf{#1}}}}
\def\trimCore KuramotoCore.#1\endCore{\nolinkurl{#1}}
\newcommand{\leanref}[2]{\nolinkurl{#1}, %
 \ifnum\pdfstrcmp{#1}{Round12Exact}=0 \nolinkurl{#2}\else\trimCore#2\endCore\fi}
\newcommand{\term}[1]{\nolinkurl{#1}}
\newcounter{sourceid}
\newcommand{\leanrows}{}
\newcommand{\sourcerow}[1]{%
 \hypertarget{lean#1}{\hyperlink{back#1}{\textsf{#1}}}&%
 \csname leaninfo#1\endcsname\\[2pt]}
\newcommand{\formalnote}[1]{%
 \stepcounter{sourceid}%
 \expandafter\gdef\csname leaninfo\arabic{sourceid}\endcsname{#1}%
 \xappto{\leanrows}{\noexpand\sourcerow{\arabic{sourceid}}}%
 \evidence{\arabic{sourceid}}}
\newcommand{\R}{\mathbb R}
\newcommand{\T}{\mathbb T}
\newcommand{\one}{\mathbf 1}
\newcommand{\ip}[2]{\langle #1,#2\rangle}
\newcommand{\norm}[1]{\lVert #1\rVert}
\newcommand{\code}[1]{\mbox{\nolinkurl{#1}}}
\begin{document}
\begin{center}
{\LARGE\bfseries\color{ink}A formally verified proof of the critical\\[3pt]
connectivity of Kuramoto networks\par}
\vspace{12pt}
{\large Ting-Chun Huang\par}
\vspace{3pt}
Yuanpei College, Peking University, Beijing, China\\[2pt]
Email: \href{mailto:2300017770@stu.pku.edu.cn}{\texttt{2300017770@stu.pku.edu.cn}}\\[3pt]
\small First submitted 16 December 2026
\end{center}
\begin{abstract}
For identical Kuramoto oscillators with uniform attractive coupling on a finite simple graph, we determine the minimum degree fraction that guarantees synchronization for every wiring.
The threshold for excluding nonsynchronous local energy minima equals the threshold for convergence to synchrony from Lebesgue-almost every initial state.
Both conclusions hold when $(\delta(G)+1)/n\ge\mu_0=0.69290770636958636\ldots$, where $\delta(G)$ is the minimum degree and $n\ge2$ is the number of vertices.
O'Keeffe's seven-cluster construction gives counterexamples with $\delta(G)/(n-1)$ arbitrarily close to $\mu_0$ from below.
For the upper bound, Fourier moments and sector populations force every nonsynchronous equilibrium with positive semidefinite Hessian onto a square.
On any connected graph, all nonsynchronous square equilibria together attract a set of measure zero.
We prove this by comparing trajectories along each possible direction of approach, allowing disconnected groups at the same corner to move independently.
We formalize both results in Lean 4. The dynamical theorem takes the {\L}ojasiewicz gradient inequality and the limiting-secant theorem of Kurdyka, Mostowski and Parusi\'nski as explicit hypotheses.
\end{abstract}

\begin{quote}\small
\end{quote}

\section{Introduction}\label{sec:intro}

How many neighbours does each oscillator need for a network to synchronize, regardless of its wiring?
A ring of five identical oscillators admits a stable state with successive phases $72^\circ$ apart.
On a four-cycle the spacing is $90^\circ$. The torques still balance, but their derivatives vanish.
This degeneracy persists in dense graphs and is the main obstacle to passing from local minima to dynamics.

Let $G$ be a finite simple undirected graph on $n\ge2$ vertices with
minimum degree $\delta(G)$. Write
\[
 d(G)=\frac{\delta(G)}{n-1},\qquad b(G)=\frac{\delta(G)+1}{n}.
\]
We call $d(G)$ the connectivity. The fraction $b(G)$ also counts the vertex itself.
For identical oscillators with uniform attractive coupling, take a frame rotating at their common natural frequency and rescale time to set the coupling to one. The energy is
\begin{equation}\label{eq:energy}
 E_G(\theta)=\sum_{\{i,j\}\in E(G)}(1-\cos(\theta_i-\theta_j)),
 \qquad \theta\in\mathbb R^n .
\end{equation}
Its negative gradient generates the Kuramoto flow
\begin{equation}\label{eq:flow}
 \dot\theta_i=-\partial_i E_G(\theta)
     =\sum_{j\sim i}\sin(\theta_j-\theta_i).
\end{equation}
Synchrony means equality of phases modulo $2\pi$.
Let $\mu_c$ and $\mu_g$ denote the infima of the degree fractions $d(G)$ sufficient, respectively, to exclude nonsynchronous local minima and to ensure convergence to synchrony from almost every initial state. Both guarantees must hold for every graph size (Section~\ref{sec:definitions}).\formalnote{%
\leanref{KuramotoCore}{KuramotoCore.energy},
\leanref{KuramotoCore}{KuramotoCore.Synchronous},
\leanref{KuramotoCore}{KuramotoCore.UniversalSynchronization},
\leanref{CriticalThreshold}{KuramotoCore.criticalConnectivity}.}

Two modes of O'Keeffe's seven-cluster family lose stiffness together.
Eliminating the angular parameter gives the polynomial below (Section~\ref{sec:lower}).

\begin{theorem}\label{thm:main}
Let $q_*$ be the unique zero in $(0,1)$ of
\begin{equation}\label{eq:polynomial}
P(q)=9q^8+72q^7+288q^6+448q^5+470q^4+88q^3-208q^2-128q-15 .
\end{equation}
Put
\[
 \boxed{\displaystyle\mu_0=\frac{4+2q_*}{7+q_*}
       =0.69290770636958636\ldots}
\]
\begin{enumerate}
\renewcommand{\labelenumi}{\textup{(\alph{enumi})}}
\item \textbf{Local minima.} $\mu_c=\mu_0$. If $b(G)\ge\mu_0$,
every local minimum of $E_G$ is synchronous.\formalnote{%
\leanref{Round12Exact}{criticalConnectivity_eq},
\leanref{ThresholdAttainment}{KuramotoCore.universalSynchronization_at_critical},
\leanref{S7AlgebraicLower}{KuramotoCore.S7Analytic.nonsynchronousLocalMinimumExists_lt_mu0},
\leanref{S7Algebra}{KuramotoCore.S7Algebra.exists_unique_root},
\leanref{ExplicitCandidate}{KuramotoCore.S7Explicit.mu0_eq_of_root},
\leanref{SmallModelRoot}{KuramotoCore.Round12.SmallArc.qCoeff}.}
\item \textbf{Dynamics.} $\mu_g=\mu_0$. If $b(G)\ge\mu_0$, the solution
of \eqref{eq:flow} converges to a synchronous limit for Lebesgue-almost
every initial condition in $\R^n$.
\end{enumerate}
In particular, $d(G)\ge\mu_0$ suffices in both parts, including the
endpoint. For every $\tau<\mu_0$ there is a graph with $d(G)\ge\tau$
that has a nonsynchronous local minimum and a nonempty open set of
initial conditions converging to nonsynchronous equilibria.
\end{theorem}

For $n=101$, a minimum degree of $69$ gives $d(G)=0.69<\mu_0$ but $b(G)=70/101>\mu_0$, so the stronger finite-size bound applies. Exceptional initial states are unavoidable. Even on a complete graph any mixture of phases $0$ and $\pi$ is stationary.

\paragraph{Independent work.}
Kevin P. O'Keeffe~\cite{OKindependent} independently obtained both
the static and the dynamical thresholds by a different method.

\paragraph{The obstruction at a square.}
A point can attract an open set without minimizing the energy.
For $E(x)=x^3$ every solution of $\dot x=-3x^2$ starting at $x_0>0$ tends to zero.
In the network the difficulty arises when the phases lie among the four corners of a rotated square.
An edge spanning a right angle transmits torque but contributes no quadratic energy cost.
At a local minimum the cubic term must vanish in every neutral direction (Lemma~\ref{lem:necessary}).\formalnote{%
\leanref{CubicNecessity}{KuramotoCore.localMinimum_cubic_eq_zero_of_hessian_zero},
\leanref{CutRotation}{KuramotoCore.localMinimum_vertex_conditions},
\leanref{QuarterSupport}{KuramotoCore.QuarterSupport.energy_zero_of_localMinimum},
\leanref{KuramotoCore}{KuramotoCore.IsLocalMinimum}.}
For the dynamics we need a directional test.
After removing common rotation, suppose a nonsynchronous square equilibrium has positive semidefinite Hessian.
For each nonzero kernel vector $e$ we find a kernel vector $h$ with $D^3E_G(\theta)[e,h,h]<0$.
Thus curvature in direction $h$ becomes negative as we move out along $e$.
A comparison of nearby trajectories then gives a null basin on any connected graph.

\subsection{Earlier bounds and independent constructions}
Taylor~\cite{taylor} asked when high minimum degree rules out stable nonsynchronous equilibria.
Ling, Xu and Bandeira~\cite[Theorem~3.1 and Open Problem~3.2]{ling} studied local minima.
Townsend, Stillman and Strogatz~\cite{townsend} conjectured $3/4$ for almost-everywhere synchronization.
Kassabov, Strogatz and Townsend~\cite[Sections~I--II]{kst} defined the dynamical threshold and proved a $3/4$ bound for stable equilibria.
Lepsveridze and Zhang~\cite[Theorem~1 and Remark~1]{lz} went below $3/4$ for local minima and identified the difficulty of clustered equilibria.

O'Keeffe introduced the seven-cluster bound $\mu_0$~\cite{OKlower}, then obtained $0.717$ for the static problem~\cite{OKupper} and for the dynamics by analysing degenerate squares~\cite[Theorem~1 and eq.~(4)]{OKdynamics}.
Besevic reports successively smaller upper bounds~\cite{Besevic702,Besevic699}.
Table~\ref{tab:history} distinguishes the two questions. The earlier stability conventions differ~\cite{OKupper}.

\begin{table}[htbp]\centering\small
\caption{Selected bounds for local minima (upper panel) and almost-everywhere
synchronization (lower panel). Historical decimals are approximate.}\label{tab:history}
\begin{tabular}{@{}lll@{}}
\toprule
Construction or estimate & Lower bound & Upper bound\\
\midrule
Wiley--Strogatz--Girvan and Taylor \cite{wiley,taylor}& $0.6809$ & $0.9395$\\
Canale--Monz\'on \cite{monzon}& $0.6818$ & \\
Ling--Xu--Bandeira \cite{ling}&& $0.7929$\\
Lu--Steinerberger \cite{lu}&& $0.7889$\\
Townsend--Stillman--Strogatz \cite{townsend}& $0.6828$ &\\
Yoneda--Tatsukawa--Teramae \cite{yoneda}& $0.6838$ &\\
Kassabov--Strogatz--Townsend \cite{kst}&& $3/4$\\
Canale \cite{canale}& $11/16$ &\\
Lepsveridze--Zhang \cite{lz}&& $3/4-\varepsilon$, $\varepsilon>0$\\
O'Keeffe \cite{OKlower,OKupper}& $\mu_0$ & $0.717$\\
Besevic, reported \cite{Besevic702,Besevic699}&& $0.702$, then $0.699$\\
Theorem~\ref{thm:main}(a) and O'Keeffe \cite{OKindependent}& $\mu_0$ & $\mu_0$\\
\midrule
O'Keeffe, dynamics \cite{OKlower,OKdynamics}& $\mu_0$ & $0.717$\\
Besevic, dynamics, reported \cite{Besevic702,Besevic699}&& $0.702$, then $0.699$\\
Theorem~\ref{thm:main}(b) and O'Keeffe \cite{OKindependent}& $\mu_0$ & $\mu_0$\\
\bottomrule
\end{tabular}
\end{table}

\section{Definitions and proof strategy}\label{sec:definitions}

\subsection{The two universal statements}
A local minimum may be degenerate. We require only $E_G(\theta)\le E_G(\psi)$ for all $\psi$ near $\theta$ in $\R^n$.

For $\tau\in\R$, let $\mathcal U_c(\tau)$ and $\mathcal U_g(\tau)$
quantify over every $n\ge2$ and every graph $G$ with $d(G)\ge\tau$.
The first requires every local minimum of $E_G$ to be synchronous.
The second requires that for Lebesgue-almost every $\theta\in\R^n$
there exists a classical forward solution of \eqref{eq:flow} from
$\theta$ and there exists a synchronous $p\in\R^n$ to which all such
solutions converge. The limit may depend on $\theta$. Define
\[
 \mu_c=\inf\{\tau\in\R:\mathcal U_c(\tau)\},\qquad
 \mu_g=\inf\{\tau\in\R:\mathcal U_g(\tau)\}.
\]
Both sets equal $[\mu_0,\infty)$, including their lower endpoint.\formalnote{%
\leanref{CriticalThreshold}{KuramotoCore.synchronization_thresholds_nonempty},
\leanref{CriticalThreshold}{KuramotoCore.synchronization_thresholds_bddBelow},
\leanref{ThresholdAttainment}{KuramotoCore.universalSynchronization_iff_critical_le}.}

\begin{table}[htbp]\centering\small
\caption{Dictionary for the static statement. All names are under \texttt{KuramotoCore}.}\label{tab:core}
\begin{tabular}{@{}p{.37\linewidth}p{.55\linewidth}@{}}
\toprule
Mathematical object & Lean declaration and source\\\midrule
Simple graph and phase vector & \term{Graph}, \term{Phase} in \term{KuramotoCore.lean}\\
$\delta(G)$ and $\delta(G)/(n-1)$ & \term{minimumDegree}, \term{connectivity} in \term{KuramotoCore.lean}\\
Energy and ordinary local minimum & \term{energy}, \term{IsLocalMinimum} in \term{KuramotoCore.lean}, using Mathlib's \term{IsLocalMin}\\
Agreement modulo $2\pi$ & \term{Synchronous} in \term{KuramotoCore.lean}\\
$\mathcal U_c(\tau)$ and a witness against it & \term{UniversalSynchronization}, \term{NonsynchronousLocalMinimumExists} in \term{KuramotoCore.lean}\\
Infimum of universal thresholds & \term{criticalConnectivity} in \term{CriticalThreshold.lean}\\
Scalar cut, root and constant & \term{S7Explicit.rootCut}, \term{S7Explicit.canonicalQ}, \term{S7Explicit.mu0} in \term{ExplicitCandidate.lean}\\
\bottomrule
\end{tabular}
\end{table}

\subsection{Identifying the number without using graphs}
For $q>0$, $P(q)/q^2$ is strictly increasing. Its nonconstant terms are positive multiples of positive powers of $q$, together with $-128/q$ and $-15/q^2$.
Since $P(0)<0<P(1)$, its unique zero in $(0,1)$ is $\sup\{q\in[0,1]:P(q)\le0\}$. This defines $\mu_0$ independently of the graph problem.\formalnote{%
\leanref{S7Algebra}{KuramotoCore.S7Algebra.scaled_polynomial_strict},
\leanref{S7Algebra}{KuramotoCore.S7Algebra.exists_unique_root},
\leanref{ExplicitCandidate}{KuramotoCore.S7Explicit.canonicalQ_eq},
\leanref{ExplicitCandidate}{KuramotoCore.S7Explicit.canonicalQ_spec}.}

One may also specify the answer directly in the connectivity variable.
Put
\[
\begin{split}
 Q(x)={}&312976x^8-1211776x^7+2547752x^6-3537088x^5\\
       &+3260545x^4-1949592x^3+724012x^2-151504x+13636 .
\end{split}
\]
For $x=(4+2q)/(7+q)$ one has
$(7+q)^8 Q(x)=1562500P(q)$. Conversely,
$(2-x)^8P((7x-4)/(2-x))=64Q(x)$. For $.69<x<.70$
the inverse parameter belongs to $(0,1)$. The uniqueness just proved
and the rational sign bounds on $P$ therefore identify $\mu_0$ as
the unique zero of $Q$ in
$(6929077063/10^{10},6929077064/10^{10})$.\formalnote{%
\leanref{CandidatePolynomial}{KuramotoCore.S7Explicit.forward_polynomial_identity},
\leanref{CandidatePolynomial}{KuramotoCore.S7Explicit.inverse_polynomial_identity},
\leanref{CandidatePolynomial}{KuramotoCore.S7Explicit.inverseParameter_interval},
\leanref{CandidatePolynomial}{KuramotoCore.S7Explicit.mu0_unique_root},
\leanref{ExplicitCandidate}{KuramotoCore.S7Explicit.mu0_bounds}.}

The residues of $Q(0),\ldots,Q(10)$ modulo $11$ are
\[
 7,\ 7,\ 1,\ 1,\ 3,\ 9,\ 5,\ 10,\ 1,\ 1,\ 10.
\]
If a reduced fraction $a/c$ were a root with $11\nmid c$, it would
give a root modulo $11$. If $11\mid c$, clearing denominators gives
$4a^8\equiv0\pmod{11}$, again impossible. Thus $\mu_0$ is irrational.
In particular, $b(G)\ge\mu_0$ implies $b(G)>\mu_0$ for each finite
graph. This justifies using the strict degree inequality in the
static reduction.\formalnote{%
\leanref{EndpointArithmetic}{KuramotoCore.S7Explicit.endpoint_no_natural_ratio},
\leanref{ClosedCriticalDensity}{KuramotoCore.Round12.closed_density_ne_mu0}.}

\subsection{How the two arguments fit together}
The Hessian gap in Section~\ref{sec:lower} gives both a local minimum and an open basin (Section~\ref{sec:basin}). For the upper bound we use closed neighbourhoods. Adding the diagonal changes neither torque nor energy, and
\[
 b(G)=d(G)+\frac{1-d(G)}{n}\ge d(G),
\]
so the bound on $b(G)$ suffices.\formalnote{%
\leanref{ClosedCriticalDensity}{KuramotoCore.Round12.closed_endpoint_iff},
\leanref{S7AlgebraicLower}{KuramotoCore.S7Analytic.mu0_le_criticalConnectivity}.}

A square and a regular pentagon both have zero first moment. Quadrupling the angles aligns the square and leaves the pentagon evenly spaced.

For integer $k$ write
\[
 \rho_k=n^{-1}\sum_j e^{ik\theta_j},\qquad
 r=|\rho_1|,\qquad s=|\rho_2|,\qquad D=1-|\rho_4|.
\]
Rotate to make $\rho_4$ real and nonnegative. Then $D$ is the mean of $1-\cos4\theta_i$. It vanishes exactly on squares. Small $D$ still permits a few phases far from every corner.\formalnote{%
\leanref{OrderParameters}{KuramotoCore.orderNormSq},
\leanref{SecondMomentProjection}{KuramotoCore.secondNorm},
\leanref{CurrentReduction}{KuramotoCore.Round12.Current.residual_of_valid},
\leanref{AbsoluteQuarterRoot}{KuramotoCore.QuarterKernel.WeakTangent.absolute_quarter_root_sync}.}

\begin{figure}[htbp]\centering
\begin{tikzpicture}[>=Stealth,font=\small,
 box/.style={draw=teal,fill=light,rounded corners=2pt,align=center,inner sep=6pt,text width=11.2cm},
 part/.style={box,text width=5.2cm}, pathline/.style={->,thick,color=teal}]
\node[box] (top) {A nonsynchronous local minimum with $\delta+1>\mu_0 n$};
\node[box,below=5mm of top] (loc) {Harmonic localization and the cubic test\\$0<D<1/10$ and $|\rho_1|^2\le .002353$};
\node[box,below=5mm of loc] (sector) {Actual sector masses and the equilibrium current};
\node[part,below=6mm of sector,xshift=-3cm] (left) {Large deficit\\$1/200\le D\le1/10$\\8 regions, 24 pieces};
\node[part,below=6mm of sector,xshift=3cm] (right) {Small deficit\\$0<D\le1/200$\\12 mass tetrahedra};
\node[box,below=6mm of right,xshift=-3cm] (end) {Both ranges excluded, hence $\mu_c\le\mu_0$\\The seven-cluster family gives $\mu_c\ge\mu_0$};
\draw[pathline] (top)--(loc);\draw[pathline] (loc)--(sector);
\draw[pathline] (sector.south -| left.north)--(left);
\draw[pathline] (sector.south -| right.north)--(right);
\draw[pathline] (left)--(end.north -| left.south);
\draw[pathline] (right)--(end.north -| right.south);
\end{tikzpicture}
\caption{Static upper bound. The deficit $D$ measures how far the fourth harmonic falls short of full alignment. Both tests cover $D=1/200$, so their ranges leave no gap.}\label{fig:roadmap}
\end{figure}
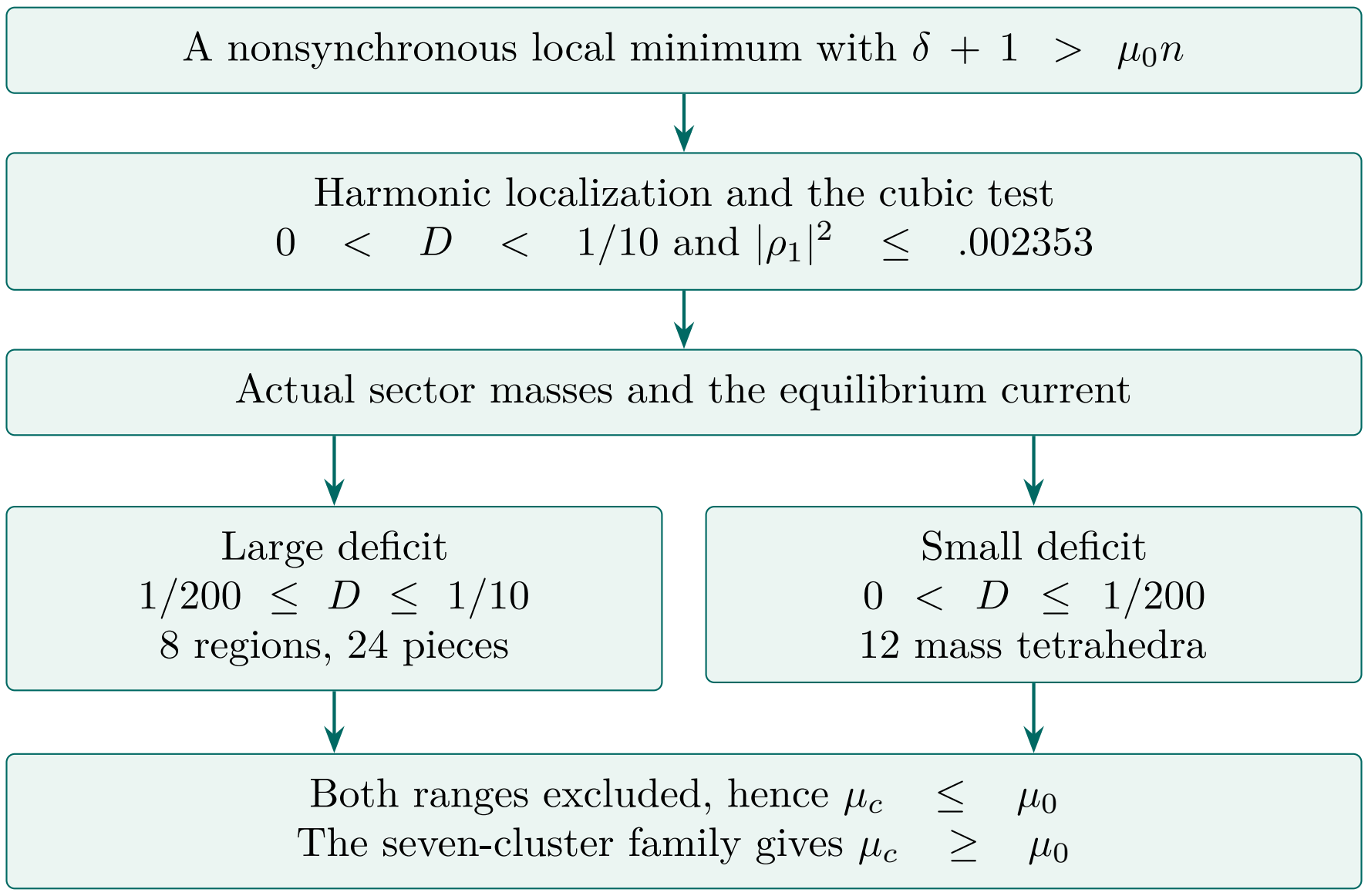

In Figure~\ref{fig:roadmap}, the large-deficit tests allow rounding the degree floor down to $.6929$. The small-deficit tests need the exact algebraic value.\formalnote{%
\leanref{CurrentHardFinal}{KuramotoCore.Round12.Current.critical_eq_mu0_iff_residual_empty},
\leanref{SectorEndpoint}{KuramotoCore.Round12.SectorTrial.critical_eq_of_sector_trials},
\leanref{SmallArcReduction}{KuramotoCore.Round12.SmallArc.critical_eq_of_twelve}.}

Part~\ref{part:dynamics} separates the two uses of the graph.
Connectedness suffices for the square argument (Section~\ref{sec:square}).
The degree bound excludes every other nonsynchronous equilibrium with positive semidefinite Hessian (Section~\ref{sec:transfer}).

\paragraph{Scope of the formalization.}
The Lean proof of part~(a) uses no additional analytic hypotheses.
For part~(b) the local gradient inequality and the limiting-secant
theorem enter as explicit hypotheses. Section~\ref{sec:verify} gives
their precise statements and instructions for checking both parts.
Superscript numbers link the static calculations to declarations
in Appendix~\ref{app:lean}.

\clearpage
\part{Local minima of the Kuramoto energy}\label{part:static}
\section{The lower bound from seven clusters}\label{sec:lower}

\begin{proposition}\label{prop:s7-lower}
For every real $\tau<\mu_0$ there is a finite simple graph $G$ on
$N\ge 2$ vertices with $\delta(G)/(N-1)\ge\tau$ and a nonsynchronous
local minimum of the energy. Consequently $\mu_0\le\mu_c$.\formalnote{%
\leanref{S7AlgebraicLower}{KuramotoCore.S7Analytic.nonsynchronousLocalMinimumExists_lt_mu0},
\leanref{S7AlgebraicLower}{KuramotoCore.S7Analytic.mu0_le_criticalConnectivity}.}
\end{proposition}

We use O'Keeffe's $S_7$ construction \cite{OKlower}. Start with four
groups of oscillators a quarter turn apart, with links only within
groups and between consecutive groups. Every link between groups has
zero cosine weight. Thus the Hessian vanishes on displacements that
are constant within each group. Splitting three groups into pairs
of nearby phases gives us six relative displacements to control. The
key calculation below keeps track of how motion within a pair can
reduce the cost of moving the pair as a whole.\formalnote{%
\leanref{S7AnalyticDefs}{KuramotoCore.S7Analytic.baseDensity},
\leanref{S7Modes}{KuramotoCore.S7Analytic.displacement},
\leanref{S7LeadingForm}{KuramotoCore.S7Analytic.preScaledForm_zero}.}

At zero separation, cluster~0 counts two units at its own corner and $1+q$ at each adjacent corner. This gives the fraction $(4+2q)/(7+q)$. How large can $q$ be while preserving stability as the clusters separate?

\subsection{The template and its equilibrium equations}

Write $m_i>0$ for the mass of cluster $i$, with $\sum_i m_i=1$, and
$p_{ij}=p_{ji}\in[0,1]$ for the density of links. We use $p_{ii}=1$
to represent a clique. For phases $\phi_i$ set
$c_{ij}=\cos(\phi_i-\phi_j)$ and $s_{ij}=\sin(\phi_i-\phi_j)$.
The quantities needed for a finite realization are
\begin{equation}\label{eq:s7-template}
\begin{aligned}
 d_i&=\sum_j p_{ij}m_j, &
 \gamma_i&=m_i+2\sum_j \min(c_{ij},0)p_{ij}m_j,\\
 F_i&=\sum_j p_{ij}m_j s_{ij}, &
 Q(v)&=\tfrac12\sum_{i,j}m_im_jp_{ij}c_{ij}(v_i-v_j)^2 .
\end{aligned}
\end{equation}
We seek rational masses and densities with $d_i>\tau$, $F_i=0$,
$\gamma_i>0$ and $Q(v)>0$ for every nonconstant $v$. The closed degree
$d_i$ counts the whole clique, including the vertex itself. The margin
$\gamma_i$ will control deviations from the mean displacement in that
clique.\formalnote{%
\leanref{S7TemplateExists}{KuramotoCore.S7Analytic.TemplateReady},
\leanref{S7TemplateMargins}{KuramotoCore.S7Analytic.closedDegree},
\leanref{S7TemplateMargins}{KuramotoCore.S7Analytic.varianceMargin},
\leanref{S7QuotientLimit}{KuramotoCore.S7Analytic.quotient}.}

Use the cyclically ordered groups $(0,1),(2,3),(4,5),(6)$. For
$\frac{16}{25}\le q\le\frac{3253}{5000}$ and
$\frac{139}{100}\le w\le\frac75$, put
$\alpha=2\arctan(h/2)$ and $\beta=2\arctan(wh/2)$. Set
\[
 m=\frac{(1,1,1,1,1,1,1+q)}{7+q},\quad
 \phi=\left(-\alpha,\alpha,\tfrac\pi2-\beta,\tfrac\pi2+\beta,
              \pi-\alpha,\pi+\alpha,\tfrac{3\pi}2\right).
\]
Clusters $0$ and $4$ always differ by $\pi$. At $h=0$ use density
$p^0=1$ within each group and $0$ between opposite groups. Between
consecutive groups set $p^0=1$ except on the four unordered pairs
$03,12,25,34$, which have density $q$. The first six closed degrees
are $d(q)=(4+2q)/(7+q)$ and the last is $(5+q)/(7+q)\ge d(q)$.
Also $\gamma_i=m_i$ at $h=0$, since all links with negative cosine
have density zero.\formalnote{%
\leanref{S7AnalyticDefs}{KuramotoCore.S7Analytic.phase},
\leanref{S7AnalyticDefs}{KuramotoCore.S7Analytic.mass_sum},
\leanref{S7TemplateMargins}{KuramotoCore.S7Analytic.phase_notSynchronous},
\leanref{S7TemplateMargins}{KuramotoCore.S7Analytic.closedDegree_zero_lower},
\leanref{S7TemplateMargins}{KuramotoCore.S7Analytic.varianceMargin_zero}.}

To perturb the densities, let $k=19/10$ and define
\[
\begin{aligned}
 U&=\tfrac12(2q^2w^2+2q^2w-q^2-6q+4w^2-2w+3),\\
 A_1&=w(w+1)-U/2,\qquad A_2=U/2-w(w-1).
\end{aligned}
\]
Start with $\widetilde p=p^0+hS$, where the symmetric matrix $S$
vanishes except on the pairs in the table.\formalnote{%
\leanref{S7CornerAlgebra}{KuramotoCore.S7Corner.u13},
\leanref{S7AnalyticDefs}{KuramotoCore.S7Analytic.slopeDensity},
\leanref{S7AnalyticDefs}{KuramotoCore.S7Analytic.preliminary}.}
\begin{center}
\begin{tabular}{@{}ll@{\qquad\qquad}ll@{}}
\toprule
Pairs & $S_{ij}$ & Pairs & $S_{ij}$ \\
\midrule
$02,35$ & $A_1-k$ & $06,56$ & $(A_1+2-2k)/(1+q)$ \\
$12,34$ & $A_2-k$ & $16,46$ & $(A_2-2-2k)/(1+q)$ \\
$03,13,24,25$ & $-k$ & & \\
\bottomrule
\end{tabular}
\end{center}

\begin{lemma}\label{lem:s7-repair}
For all sufficiently small $h>0$ one can choose densities
$p=p^0+hS+o(h)$ in $[0,1]$ with $p_{ii}=1$ and $F_i=0$ exactly.
They are rational when $q,w,h$ are rational.
\end{lemma}

\begin{proof}
Write $J_{ij}=m_im_js_{ij}$ and $r_i=\sum_j\widetilde p_{ij}J_{ij}$.
Skew symmetry gives $\sum_i r_i=0$. At $h=0$ the two neighboring groups
exert equal and opposite forces on each cluster. The first derivatives
also cancel. Indeed $\phi'(0)=(-1,1,-w,w,-1,1,0)$, so in differentiating
the sine only links within a group contribute. For rows $0,1,2$ the
derivatives of $r_i$, multiplied by $(7+q)^2$, are respectively
\[
\begin{aligned}
 &-2-(A_1-2k)+(A_1+2-2k),\\
 &\phantom{-}2-(A_2-2k)+(A_2-2-2k),\\
 &-2w+A_1+A_2 .
\end{aligned}
\]
All three vanish. Reflection $\phi\mapsto\pi-\phi$ modulo $2\pi$
exchanges $0,1,2$ with $5,4,3$ respectively and fixes $6$, reversing
the forces. Hence $r_i=o(h)$ for all seven rows.\formalnote{%
\leanref{S7AnalyticStationarity}{KuramotoCore.S7Analytic.residual_sum},
\leanref{S7AnalyticJets}{KuramotoCore.S7Analytic.phase_hasDerivAt},
\leanref{S7AnalyticJets}{KuramotoCore.S7Analytic.residual_zero},
\leanref{S7AnalyticJets}{KuramotoCore.S7Analytic.residual_hasDerivAt_zero}.}

Order the clusters along the path $(i_0,\ldots,i_6)=(0,2,4,6,5,3,1)$.
For $0\le\ell<6$ add to both orientations of edge $i_\ell i_{\ell+1}$ the amount
\[
 -\frac{\sum_{a=0}^{\ell} r_{i_a}}{J_{i_\ell i_{\ell+1}}}.
\]
Every denominator is nonzero at $h=0$ and stays so nearby. At each
interior vertex the incoming and outgoing partial sums differ by its
residual, and the last row uses $\sum_i r_i=0$. This makes $m_iF_i=0$
and changes each density by $o(h)$.\formalnote{%
\leanref{S7PathRepair}{KuramotoCore.S7PathRepair.repairs_residual},
\leanref{S7AnalyticStationarity}{KuramotoCore.S7Analytic.eventually_stationary},
\leanref{S7RepairJets}{KuramotoCore.S7Analytic.density_hasDerivAt}.}

On the stated parameter rectangle, bounding the terms of $U$ gives
$79/25<U<7/2$, hence $A_1<9/5$ and $A_2<19/10$. The table gives
$S_{ij}<0$ on every link between consecutive groups with $p^0_{ij}=1$.
These densities fall below one for small $h>0$ and remain positive.
Those starting at $q$ stay in $(0,1)$ by continuity. Entries within
groups and between opposite groups are unchanged. The cosine and sine of
$2\arctan t$ are $(1-t^2)/(1+t^2)$ and $2t/(1+t^2)$. Thus the entire
correction uses rational arithmetic for rational inputs.\formalnote{%
\leanref{S7DensityBounds}{KuramotoCore.S7Analytic.u13_bounds},
\leanref{S7DensityBounds}{KuramotoCore.S7Analytic.eventually_density_bounds},
\leanref{S7TemplateMargins}{KuramotoCore.S7Analytic.density_diag},
\leanref{S7Phases}{KuramotoCore.S7Physical.cos_double_arctan},
\leanref{S7Phases}{KuramotoCore.S7Physical.sin_double_arctan},
\leanref{S7RationalData}{KuramotoCore.S7Rational.cast_mass},
\leanref{S7RationalData}{KuramotoCore.S7Rational.cast_density}.}
\end{proof}

\subsection{The six relative displacements}

Write $Q_h$ for the form in \eqref{eq:s7-template} after correction.
Subtract $v_6$ from every component. For $h\ne0$ the resulting vector
can be written uniquely as $v=g+h\xi$, where
\[
 g=(A,A,B,B,C,C,0),\qquad
 \xi=\tfrac12(-\zeta_A,\zeta_A,-\zeta_B,\zeta_B,-\zeta_C,\zeta_C,0).
\]
Thus $A,B,C$ are pair means relative to cluster $6$ and the three
entries of $\zeta$ are differences divided by $h$. This choice puts
the internal cost of separating the members of a pair on the same
scale as the first surviving cost of relative group motion.\formalnote{%
\leanref{S7QuotientLimit}{KuramotoCore.S7Analytic.displacement_coordinates},
\leanref{S7QuotientLimit}{KuramotoCore.S7Analytic.quotient_eq_fullForm},
\leanref{S7FullScaled}{KuramotoCore.S7Analytic.fullForm_eq_scaled}.}

For consecutive groups put $\sigma_{ij}(h)=c_{ij}/h$, extended by
continuity at $0$. For example, the block between the first two
groups equals
\[
 \frac1h
 \begin{pmatrix}
 \sin(\beta-\alpha)&-\sin(\beta+\alpha)\\
 \sin(\beta+\alpha)&-\sin(\beta-\alpha)
 \end{pmatrix}
 \longrightarrow
 \begin{pmatrix}w-1&-w-1\\w+1&1-w\end{pmatrix}.
\]
The diagonal entries cancel and the two off-diagonal entries cancel
even after weighting by $p^0$ and the masses. The next block has
the diagonal entries interchanged. The two blocks against cluster $6$
each have opposite entries. Consequently the weighted sum of
$p^0_{ij}h\sigma_{ij}(h)(g_i-g_j)^2$ vanishes identically.
After division by $h^2$ the correction from Lemma~\ref{lem:s7-repair}
contributes $o(1)$, since it occurs only on links whose
cosine is $O(h)$.\formalnote{%
\leanref{S7ScaledCosine}{KuramotoCore.S7Analytic.cosine_eq_scaled},
\leanref{S7Modes}{KuramotoCore.S7Analytic.base_cancellation},
\leanref{S7FullScaled}{KuramotoCore.S7Analytic.correction_term_scaled},
\leanref{S7FullScaled}{KuramotoCore.S7Analytic.fullScaledForm_zero}.}

Let $L$ be the limit of $(7+q)^2Q_h(g+h\xi)/h^2$. Within the pairs
the contribution is $\|\zeta\|^2$. On each unordered link between
consecutive groups the remaining contribution is
\[
 (7+q)^2 m_i m_j \sigma_{ij}(0)
 \bigl[S_{ij}(g_i-g_j)^2+2p^0_{ij}(g_i-g_j)(\xi_i-\xi_j)\bigr].
\]
For instance the coefficient of $(A-B)^2$ is
$(w-1)A_1+(w+1)A_2=U$, and that of $A^2$ from links to $6$ is
$A_1-A_2+4=4+2w^2-U$. With $\lambda=w-1-q(1+w)$, define $T$ by
\[
\begin{aligned}
 T_A&=\lambda(A-B)+(1+q)A,\\
 T_B&=(1-w-q(1+w))(A-C),\\
 T_C&=\lambda(B-C)-(1+q)C .
\end{aligned}
\]
Collecting the mixed terms gives $-2\zeta\cdot T$. Completing the
three squares yields\formalnote{%
\leanref{S7Modes}{KuramotoCore.S7Analytic.preliminary_term_scaled},
\leanref{S7LeadingForm}{KuramotoCore.S7Analytic.preScaledForm_zero},
\leanref{S7SchurPositive}{KuramotoCore.S7Corner.reduced}.}
\begin{equation}\label{eq:s7-leading}
\begin{aligned}
 L&=\|\zeta-T\|^2+R(A,B,C),\\
 R&=U\bigl((A-B)^2+(B-C)^2\bigr)
      +(4+2w^2-U)(A^2+C^2)-\|T\|^2 .
\end{aligned}
\end{equation}

To decide the sign of $R$, use the coordinates
$(A,B,C)=(y+2z,y-x+z,-x+z)$, with inverse
$(x,y,z)=((A-B-C)/2,B-C,(A-B+C)/2)$. Substitution gives
\[
\begin{aligned}
 R&=fx^2+2exy+fy^2+2(f+e)yz+bz^2,\\
 f&=-2q^2w^2-4q^2w-3q^2-2q+4w+1,\\
 e&=-(q+1)^2w^2+q^2+6q+1,\\
 b&=-6q^2w^2-4q^2w-q^2+10q+4w+11 .
\end{aligned}
\]
The three tests we shall enforce are
\begin{equation}\label{eq:s7-tests}
 f+e>0,\qquad f-e>0,\qquad b(f-e)-f(f+e)>0 .
\end{equation}
They imply $f>0$ and make each coefficient positive in
\[
 R=f\left(x+\frac e f y\right)^2
   +\frac{(f+e)(f-e)}{f}\left(y+\frac f{f-e}z\right)^2
   +\frac{b(f-e)-f(f+e)}{f-e}z^2 .
\]
Thus $R$ is positive definite, and \eqref{eq:s7-leading} gives the
same conclusion for $L$.\formalnote{%
\leanref{S7SchurPositive}{KuramotoCore.S7Corner.reduced_basis},
\leanref{S7SchurPositive}{KuramotoCore.S7Corner.schur_sos},
\leanref{S7LeadingForm}{KuramotoCore.S7Analytic.leading_positive}.}

This conclusion must hold uniformly over displacement directions.
After cancellation the scaled form extends continuously to $h=0$
jointly with $(A,B,C,\zeta)$. Indeed its coefficients involve only
continuous functions and the divided corrections, which tend to zero.
On the compact unit sphere in these six variables the limit is
strictly positive. By compactness the extended form remains positive
on the sphere for all sufficiently small $|h|$, and homogeneity then
handles all nonzero vectors. Since the coordinate change is invertible
modulo constants for $h\ne0$, this proves $Q_h(v)>0$ for all
nonconstant $v$ whenever \eqref{eq:s7-tests} holds and $h>0$ is small
enough.\formalnote{%
\leanref{S7FullContinuity}{KuramotoCore.S7Analytic.fullScaledForm_joint_continuousAt},
\leanref{S7FullContinuity}{KuramotoCore.S7Analytic.fullScaledForm_smul},
\leanref{FiniteFormPerturb}{KuramotoCore.FiniteQuadraticGap.eventually_positive},
\leanref{S7QuotientLimit}{KuramotoCore.S7Analytic.eventually_quotient_positive}.}

\subsection{Approaching the simultaneous zero with rational data}

At $z=0$ we have $2R=(f+e)(x+y)^2+(f-e)(x-y)^2$.
To make both coefficients vanish, eliminate $w^2$ by taking
$(1+q)^2f-2q^2e$. The resulting linear equation gives
\[
 w=W(q)=\frac{5q^4+20q^3+8q^2-1}{4(1-q)(1+q)^3}.
\]
Substituting back explains the polynomial in the theorem. For
$0<q<1$ one has
\[
 f(q,W(q))=\frac{-q^2P(q)}{8(q-1)^2(q+1)^6},\qquad
 e(q,W(q))=\frac{-P(q)}{16(q-1)^2(q+1)^4}.
\]
Set $r=q_*$ and $w_*=W(r)$. The rational bounds for $r$ give
$13/20<r<3253/5000$ and $139/100<w_*<7/5$.
At this point $f=e=0$, so the strict tests fail.\formalnote{%
\leanref{S7Algebra}{KuramotoCore.S7Algebra.root_rational_bounds},
\leanref{S7CornerAlgebra}{KuramotoCore.S7Corner.f_at_wAt},
\leanref{S7CornerAlgebra}{KuramotoCore.S7Corner.e_at_wAt},
\leanref{S7CornerAlgebra}{KuramotoCore.S7Corner.root_corner}.}

Keep $w=w_*$ fixed and take $q=r-t$ with $0<t\le1/100$.
Expanding about the simultaneous zero gives
\[
\begin{aligned}
 (f+e)/t&=(6r-3t+2)w^2+(8r-4t)w+4r-2t-4,\\
 (f-e)/t&=(w+2)\bigl((2r-t-2)w+4r-2t+4\bigr),\\
 f/t&=(4r-2t)w^2+(8r-4t)w+6r-3t+2 .
\end{aligned}
\]
Using the preceding intervals term by term gives
$15t\le f+e\le20t$, $f-e\ge15t$ and $0\le f\le20t$.
For example, the parenthesis on the second line is at least
$-(71/100)(7/5)+4(13/20)-2/100+4>5$.
Also $b>14$ by $q^2\le4/9$, $w^2\le2$, $w\le3/2$ and the lower
bounds on $q,w$. The last expression in \eqref{eq:s7-tests} is
therefore greater than $210t-400t^2>0$.\formalnote{%
\leanref{S7CornerAlgebra}{KuramotoCore.S7Corner.plus_difference},
\leanref{S7CornerAlgebra}{KuramotoCore.S7Corner.minus_difference},
\leanref{S7CornerAlgebra}{KuramotoCore.S7Corner.f_difference},
\leanref{S7CornerStability}{KuramotoCore.S7Corner.slope_bounds},
\leanref{S7CornerStability}{KuramotoCore.S7Corner.b33_lower},
\leanref{S7CornerStability}{KuramotoCore.S7Corner.leading_minors_positive}.}

Now fix $\tau<\mu_0=d(r)$. Choose a rational $q<r$ close enough that
$r-q<1/100$ and $d(q)>\tau$. With this $q$ fixed, strictness of
\eqref{eq:s7-tests} permits a rational $w$ sufficiently close to
$w_*$. Finally choose a sufficiently small positive rational $h$.
Lemma~\ref{lem:s7-repair} gives equilibrium and the density bounds.
The preceding compactness argument gives positivity of $Q_h$, while
continuity preserves $d_i>\tau$ and $\gamma_i>0$ from $h=0$.
With this order of choices the Hessian gap may depend on $q$ even as
$q$ approaches $q_*$.\formalnote{%
\leanref{S7RationalParameters}{KuramotoCore.S7Analytic.exists_rational_parameters},
\leanref{S7TemplateMargins}{KuramotoCore.S7Analytic.eventually_closedDegree_gt},
\leanref{S7TemplateMargins}{KuramotoCore.S7Analytic.eventually_varianceMargin_positive},
\leanref{S7TemplateExists}{KuramotoCore.S7Analytic.exists_rational_template},
\leanref{S7RationalBridge}{KuramotoCore.S7Analytic.rational_quotient},
\leanref{S7RationalBridge}{KuramotoCore.S7Analytic.rational_coefficient}.}

\subsection{A finite graph with the prescribed link densities}

Write $m_i=a_i/M$ with positive integers $a_i$ summing to $M$.
For $i\ne j$ write $p_{ij}=K_{ij}/L_0$ with a common positive
denominator, $K_{ij}=K_{ji}$ and $0\le K_{ij}\le L_0$. Set $K_{ii}=0$
as we treat cliques separately. For a positive integer $s$, replace
cluster $i$ by the clique
\[
 V_i=\{1,\ldots,sa_i\}\times(\mathbb Z/L_0\mathbb Z),\qquad
 n_i=|V_i|=Nm_i,\qquad N=sML_0 .
\]
Give every vertex in $V_i$ phase $\phi_i$. Join $(a,u)\in V_i$
and $(b,v)\in V_j$ for $i\ne j$ exactly when the least nonnegative
residue of $u+v$ modulo $L_0$ is less than $K_{ij}$. The rule is
symmetric. For fixed $u$, translation by $u$ permutes the residues,
so precisely $sa_jK_{ij}=p_{ij}n_j$ vertices in $V_j$ are neighbors.
The reverse count is $p_{ij}n_i$. This is a deterministic biregular
link between the two cliques.\formalnote{%
\leanref{RationalEncoding}{KuramotoCore.RationalEncoding.exists_positive_mass_encoding},
\leanref{RationalEncoding}{KuramotoCore.RationalEncoding.exists_density_encoding},
\leanref{RationalGraphDefs}{KuramotoCore.RationalGraph.productGraph},
\leanref{CyclicBiregular}{KuramotoCore.CyclicBiregular.expandedWeight_row_ratio},
\leanref{CyclicBiregular}{KuramotoCore.CyclicBiregular.expandedWeight_col_ratio}.}

At a vertex of $V_i$ the sine sum is $NF_i=0$. Its degree is
$n_i-1+\sum_{j\ne i}p_{ij}n_j=Nd_i-1$. Since every clique is
nonempty, the lifted phase $\theta$ is nonsynchronous.\formalnote{%
\leanref{RationalGraphDefs}{KuramotoCore.RationalGraph.graph_stationarity},
\leanref{RationalTemplateGraph}{KuramotoCore.RationalTemplate.encoded_degree_closed},
\leanref{RationalTemplateDiagonal}{KuramotoCore.RationalTemplate.cross_degree},
\leanref{RationalGraphDefs}{KuramotoCore.RationalGraph.phase_notSynchronous}.}

\begin{lemma}\label{lem:s7-fiber}
For an arbitrary displacement $u$ of the $N$ vertices, write
$u_a=y_i+e_a$ for $a\in V_i$, where $y_i$ is the mean on $V_i$.
Set $Z_i=\sum_{a\in V_i}e_a^2$. The Hessian form at $\theta$, counting
each edge once, satisfies
\begin{equation}\label{eq:s7-lift}
 H_\theta(u)\ \ge\ N^2 Q_h(y)+N\sum_i\gamma_i Z_i .
\end{equation}
\end{lemma}

\begin{proof}
Within $V_i$ every cosine is one and the sum of squared differences
over the clique is $n_iZ_i$. Between distinct cliques $i,j$, expand
the difference as $(y_i-y_j)+(e_a-e_b)$. Both mixed sums vanish by
biregularity and $\sum_{a\in V_i} e_a=0$. The terms involving just the
means give $N^2 Q_h(y)$ after summing over unordered pairs of cliques.
For the remaining terms, the same counts give
\[
 0\le\sum_{\substack{a\in V_i,\ b\in V_j\\a\sim b}}(e_a-e_b)^2
 \le 2p_{ij}(n_j Z_i+n_i Z_j).
\]
Multiply the lower bound by $c_{ij}$ when $c_{ij}\ge0$, and the upper
bound by $c_{ij}$ when $c_{ij}<0$. Adding the clique contributions
gives exactly the coefficient $N\gamma_i$ of $Z_i$ in the lower
bound.\formalnote{%
\leanref{RationalGraphHessian}{KuramotoCore.RationalGraph.graph_hessian},
\leanref{BiregularPair}{KuramotoCore.Biregular.deviation_pair_le},
\leanref{BiregularFiber}{KuramotoCore.Biregular.fiberForm_decomposition},
\leanref{BiregularFiber}{KuramotoCore.Biregular.fiberForm_lower},
\leanref{RationalTemplateGap}{KuramotoCore.RationalTemplate.scaled_quotient},
\leanref{RationalTemplateGap}{KuramotoCore.RationalTemplate.scaled_coefficient}.}
\end{proof}

\begin{proof}[Conclusion of Proposition~\ref{prop:s7-lower}]
By \eqref{eq:s7-lift} a zero of the Hessian must have $Z_i=0$ in
every clique and all means equal. Fixing one vertex displacement to
zero therefore gives a positive gap
$H_\theta(u)\ge\eta\sum_a u_a^2$ for some $\eta>0$, by compactness
on the unit sphere in this subspace.\formalnote{%
\leanref{RationalTemplateGap}{KuramotoCore.RationalTemplate.exists_fiber_gap},
\leanref{BiregularGap}{KuramotoCore.Biregular.fiber_grounded_gap}.}

For any nearby phase subtract a common rotation so its displacement
$u$ vanishes at the fixed vertex. The energy is unchanged. For
$|u_a-u_b|\le\varepsilon\le1$ the error after the quadratic Taylor
term on an edge is bounded by $2\varepsilon(u_a-u_b)^2$. The linear
terms sum to zero by stationarity, and the sum of squared differences
over edges is at most $4N^2\sum_a u_a^2$. Thus
\[
 E_G(\theta+u)-E_G(\theta)
 \ \ge\ \bigl(\eta/2-8\varepsilon N^2\bigr)\sum_a u_a^2 .
\]
Choosing $\varepsilon$ sufficiently small proves local
minimality.\formalnote{%
\leanref{HessianSufficiencyBounds}{KuramotoCore.HessianSufficiency.edge_taylor_bound},
\leanref{HessianSufficiencyBounds}{KuramotoCore.HessianSufficiency.edgeSquares_le},
\leanref{HessianSufficiency}{KuramotoCore.HessianSufficiency.localMinimum_of_grounded_hessian_gap},
\leanref{RationalTemplateGraph}{KuramotoCore.RationalTemplate.encoded_localMinimum}.}

Finally, if $d_{\min}=\min_i d_i$, then
\[
 \frac{\delta(G)}{N-1}=\frac{Nd_{\min}-1}{N-1}
    =d_{\min}-\frac{1-d_{\min}}{N-1}.
\]
This tends to $d_{\min}>\tau$ as $s$ grows. In particular we may
take $s>\max\{2,(1-\tau)/(d_{\min}-\tau)\}$. Thus every
$\tau<\mu_0$ fails $\mathcal U_c(\tau)$. The nonempty set of
universal thresholds has lower bound $\mu_0$, so its infimum is at
least $\mu_0$.\formalnote{%
\leanref{RationalTemplateWitness}{KuramotoCore.RationalTemplate.nonsynchronousLocalMinimumExists_of_rational_template},
\leanref{RationalTemplateFull}{KuramotoCore.RationalTemplate.nonsynchronousLocalMinimumExists_of_rational_full_template},
\leanref{CriticalThreshold}{KuramotoCore.synchronization_thresholds_nonempty},
\leanref{S7AlgebraicLower}{KuramotoCore.S7Analytic.criticalConnectivity_lower_candidate}.}
\end{proof}

\section{What a local minimum must satisfy}\label{sec:necessary}

For the upper bound in Part~\ref{part:static} suppose there is a
nonsynchronous local minimum. Use a closed minimum degree floor $\mu n$, with $\mu>1/2$.
Let $A$ be the adjacency matrix with ones added on the diagonal.
We put $d_i=\sum_j A_{ij}$ and $q=(1-\mu)n$. Thus each row of
$1-A$ has mass at most $q$. In this section $q$ is a count bound,
independent of the parameter $q_*$ of the lower construction.
Write $x_{ij}=\theta_i-\theta_j$, $c_{ij}=\cos x_{ij}$ and
$s_{ij}=\sin x_{ij}$. An unrestricted double sum counts ordered
pairs. A sum over edges counts each edge once.\formalnote{%
\leanref{ProjectiveGraphWeights}{KuramotoCore.Round12.Projective.closedEdge},
\leanref{ProjectiveGraphWeights}{KuramotoCore.Round12.Projective.sum_closedEdge_eq_degree},
\leanref{UpperOrderBounds}{KuramotoCore.Round12.localMinimum_closed_degree_order_bounds}.}

\subsection{The first three variations}

\begin{lemma}\label{lem:necessary}
At each vertex,
\[
 \sum_j A_{ij}s_{ij}=0,\qquad \sum_j A_{ij}c_{ij}\ge1 .
\]
For a real displacement $v$ put $v_{ij}=v_i-v_j$ and define
\[
 H_\theta(v)=\sum_{\{i,j\}\in E}c_{ij}v_{ij}^2,\quad
 C_\theta(v)=-\sum_{\{i,j\}\in E}s_{ij}v_{ij}^3.
\]
Then $H_\theta(v)\ge0$ for every $v$, and $H_\theta(v)=0$ implies
$C_\theta(v)=0$.\formalnote{%
\leanref{CutRotation}{KuramotoCore.localMinimum_vertex_conditions},
\leanref{HessianNecessity}{KuramotoCore.hessianForm},
\leanref{HessianNecessity}{KuramotoCore.localMinimum_hessian_nonneg},
\leanref{CubicNecessity}{KuramotoCore.cubicForm},
\leanref{CubicNecessity}{KuramotoCore.localMinimum_cubic_eq_zero_of_hessian_zero}.}
\end{lemma}

\begin{proof}
Rotate a single vertex by $t$. The first derivative of the energy
vanishes at zero and the second derivative is nonnegative. The added
diagonal contributes one to the displayed cosine sum. More generally
the restriction to $\theta+tv$ has first derivative
$\sum_{\{i,j\}\in E}s_{ij}v_{ij}$ at zero. Grouping by vertex shows
that this is zero. Its second and third derivatives at zero are
$H_\theta(v)$ and $C_\theta(v)$. The first nonzero term in the
Taylor expansion cannot have odd degree, since both signs of $t$
are allowed. In particular if the quadratic term vanishes then so
does the cubic one. The remainder after the cubic is bounded by
$|t|^4\sum_{\{i,j\}\in E}|v_{ij}|^4/24$.
\end{proof}

Rotating a whole subset gives the same first and second derivative
tests on its cut. For a more flexible choice of $v$, insert
$\cos\theta_i$ and $\sin\theta_i$ into the Hessian and add. The
squared chord is $2(1-c_{ij})$, so
\begin{equation}\label{eq:projective}
 \sum_{\{i,j\}\in E} c_{ij}(1-c_{ij})\ge0.
\end{equation}
The kernel is negative on long edges. A missing edge can remove
such a negative term, but many choices of the missing edges at one
vertex may be incompatible with its force balance.\formalnote{%
\leanref{CutRotation}{KuramotoCore.localMinimum_cut_conditions},
\leanref{ProjectiveNecessity}{KuramotoCore.hessian_circle_directions},
\leanref{ProjectiveNecessity}{KuramotoCore.localMinimum_projective_nonneg}.}

\subsection{Combining tests on the same graph}
An edge contributing $3$ in one test and $-2$ in another contributes at most $1$ to their sum. Maximizing separately would give $3$. We combine the tests before eliminating the adjacency matrix.

For nonnegative numbers $a_i$, real multipliers $f_i$ and vectors
$V_i$ in any fixed Euclidean space, put
\[
 K_{ij}=a_i+a_j+(f_i-f_j)s_{ij}+c_{ij}\|V_i-V_j\|^2 .
\]
If $M_{ij}\ge0$ and $M_{ij}\ge K_{ij}$, then
\begin{equation}\label{eq:envelope}
 2\mu n\sum_i a_i\ \le\ \sum_{i,j} A_{ij}K_{ij}
 \ \le\ \sum_{i,j} M_{ij}.
\end{equation}
Indeed the force term sums to zero. The last term sums to twice
the sum of the Hessians of the coordinates of $V$. The degree term
is $2\sum_i a_i d_i$. This proves the first inequality. For the
second, $0\le A_{ij}\le1$ gives $A_{ij}K_{ij}\le M_{ij}$ even on
a missing pair. The important choice is to take a majorant of the
\emph{sum} of the tests. Taking one positive part for each test
would allow each test to remove a different set of edges.\formalnote{%
\leanref{PhysicalDualEnvelope}{KuramotoCore.Round12.PhysicalDual.kernel},
\leanref{PhysicalDualEnvelope}{KuramotoCore.Round12.PhysicalDual.localMinimum_kernel_sum},
\leanref{PhysicalDualEnvelope}{KuramotoCore.Round12.PhysicalDual.localMinimum_dual_envelope}.}

Here is a useful choice of trial when a phase is written
$\theta_i=\alpha+j_i\pi/2+t_i\bmod 2\pi$. For a real parameter $k$
use the real and imaginary parts of
\[
 V_i=\mathrm i^{j_i}\big(1-(1+k^2/2)t_i^2+\mathrm i k t_i\big),
 \qquad f_i=t_i-\tfrac23 t_i^3 .
\]
Its squared length equals $1-2t_i^2+(1+k^2/2)^2t_i^4$. For
vertices $a,b$ with labels $j,j+1$, put $\Delta=t_a-t_b$.
Then $c_{ab}=\sin\Delta$ and $s_{ab}=-\cos\Delta$. Since the
squared trial distance starts at $2$, the linear parts of
$c_{ab}|V_a-V_b|^2$ and $s_{ab}(f_a-f_b)$ are $2\Delta$ and
$-\Delta$, respectively. Adding twice the vanishing force sum
to the Hessian sum thus cancels the linear term on each such edge.
The cubic correction in $f$ affects higher orders. The two real
Hessian tests and the force identity are exact for arbitrary offsets.
Smallness is used only for subsequent estimates.\formalnote{%
\leanref{QuarterTrial}{KuramotoCore.Round12.QuarterTrial.trial_norm_square},
\leanref{QuarterTrial}{KuramotoCore.Round12.QuarterTrial.adjacent_pairSquare},
\leanref{QuarterTrial}{KuramotoCore.Round12.QuarterTrial.multiplier_difference},
\leanref{QuarterTrial}{KuramotoCore.Round12.QuarterTrial.localMinimum_form_nonneg},
\leanref{QuarterTrial}{KuramotoCore.Round12.QuarterTrial.form_eq_edge_sum},
\leanref{QuarterTrial}{KuramotoCore.Round12.QuarterTrial.localMinimum_multiplier_cancellation}.}

\subsection{A first bound from the missing neighbours}
Let $Z=\sum_j e^{\mathrm i\theta_j}$, so $|Z|=nr$.
Stationarity implies $\sum_j A_{ij} e^{\mathrm i\theta_j}
=b_i e^{\mathrm i\theta_i}$ with $b_i\ge1$. Therefore
$|Z-b_i e^{\mathrm i\theta_i}|\le q$ for all $i$.
If $|Z|>q$ the projection of every $e^{\mathrm i\theta_i}$ along
$Z$ is positive, by squaring this inequality. All phases then have
lifts in a common open semicircle. At a largest lift the sines of
all differences to neighbours are nonnegative and can sum to zero
only if all those lifts agree. The graph is connected since any two
closed neighbourhoods intersect. Propagating the maximum proves
synchrony. Consequently
\begin{equation}\label{eq:firstdisk}
 r\le 1-\mu .
\end{equation}
This argument uses the actual rows, so it remains valid when several
vertices have the same phase.\formalnote{%
\leanref{DenseConnectivity}{KuramotoCore.preconnected_of_minDegree},
\leanref{MissingDisk}{KuramotoCore.positive_projection_of_disk_bound},
\leanref{PositiveProjection}{KuramotoCore.synchronous_of_positive_projection},
\leanref{UpperOrderBounds}{KuramotoCore.Round12.localMinimum_closed_degree_order_bounds}.}

\subsection{A weighted test for the first harmonic}
We now prove $r<23/200$ when $\mu\ge .6929$. Decimal coefficients
in the proof are exact terminating rationals. Rotate so that the mean
cosine is $r$ and the mean sine is zero. Writing $u_j(x)=(\cos jx,\sin jx)$,
use the fields
\[
\begin{aligned}
 a(x)&=(1-.46677\cos x)/2,\qquad f(x)=-.44533\sin x,\\
 V(x)&=\left(\sqrt{\tfrac{63879}{200000}}\,
     \big(u_1(x)-\tfrac{9582}{21293}u_2(x)\big),
     \sqrt{\tfrac{321471}{4258600000}}\,u_2(x)\right).
\end{aligned}
\]
For endpoint phases $x,y$ write $c=\cos(x-y)$ and
$z=(\cos x+\cos y)/2$. Expanding the four coordinates of this trial
reduces $K_{ij}$ to
\[
\begin{split}
 K(c,z)={}&1-.46677z-2(.44533)z(1-c)\\
 &+c\big[.63879(1-c)+.12951(2-2c^2)-4(.28746)z(1-c)\big].
\end{split}
\]
The last mixed term comes from the inner product of the first and
second harmonic chords.\formalnote{%
\leanref{WeightedOrientationTransportField}{KuramotoCore.Round12.Transport.trial_gram},
\leanref{WeightedOrientationTransportField}{KuramotoCore.Round12.Transport.field_identity},
\leanref{WeightedOrientationTransport}{KuramotoCore.Round12.Transport.first_aligned}.}

Define $B_{ab}(x,y)=[\cos(ax-by)+\cos(ay-bx)]/2$ and
\[
\begin{split}
 M={}&.75040-.91210z+.74742c\\
 &-\big(.14818 B_{11}+.24990 B_{22}+.09949 B_{33}
           -.15770 B_{12}-.28764 B_{23}\big).
\end{split}
\]
To see how the pointwise verification works, use
$B_{12}=z(2c-1)$, $B_{23}=z(4c^2-2c-1)$ and
$B_{aa}=\cos(a(x-y))$. Put $t=\cos((x-y)/2)$ and
$u=\cos((x+y)/2)$. Then $c=2t^2-1$, $z=tu$. Both $M$ and $M-K$
are affine in $u$. Substitution of $-t$ interchanges the two tests
at $u=1$ and $u=-1$. It is therefore enough to check two univariate
polynomials of degree at most six on $[-1,1]$. For each, the
certificate is a sum of four positive rational multiples of squared
cubics plus $1-t^2$ times three positive rational multiples of
squared quadratics. Lean expands the two identities over the rationals.
Interpolation with weights $(1\pm u)/2$ proves both required
inequalities on the entire domain.\formalnote{%
\leanref{WeightedOrientationTransportSOS}{KuramotoCore.Round12.Transport.Q_end},
\leanref{WeightedOrientationTransportSOS}{KuramotoCore.Round12.Transport.Q_sub_K_end},
\leanref{WeightedOrientationTransportSOS}{KuramotoCore.Round12.Transport.Q_physical},
\leanref{WeightedOrientationTransportMoments}{KuramotoCore.Round12.Transport.Q_mix}.}

The mean of $B_{ab}$ over ordered pairs is
$\operatorname{Re}(\rho_a\overline{\rho_b})$ in the rotated frame.
The bracket in $M$ has nonnegative mean. Indeed the real quadratic
form in the three harmonics has diagonal $(.14818,.24990,.09949)$,
successive off-diagonals $-.07885,-.14382$ and zero in the remaining
off-diagonal position. Two successive completions of squares leave
positive pivots. Apply this to the real and imaginary parts separately.
Dividing \eqref{eq:envelope} by $n^2$ now gives
\[
 .6929(1-.46677r)\le .75040-.91210r+.74742r^2 .
\]
The difference of the right and left sides is convex and negative
at $r=.115$ and $r=1/2$. It is negative throughout that interval.
By \eqref{eq:firstdisk} this proves the claimed first harmonic
bound.\formalnote{%
\leanref{WeightedOrientationTransportMoments}{KuramotoCore.Round12.Transport.scalar_gram},
\leanref{WeightedOrientationTransportMoments}{KuramotoCore.Round12.Transport.sum_Q_le},
\leanref{WeightedOrientationTransportMoments}{KuramotoCore.Round12.Transport.gap},
\leanref{WeightedOrientationTransport}{KuramotoCore.Round12.Transport.localMinimum_first_cap}.}

\subsection{A principal axis for the second harmonic}

\begin{lemma}\label{lem:second}
If $\mu>1/2$ then a nonsynchronous local minimum at closed degree
at least $\mu n$ satisfies
\[
 (2\mu-1)^2r^2
 \ \le\ \big[(1-\mu)(1+s)-r^2\big]\frac{3-4\mu-s}{2}.
\]
In particular $s\le3-4\mu$. At $\mu=\mu_0$ both $r$ and $s$ are
at most $3-4\mu_0$.\formalnote{%
\leanref{QuadrupoleCap}{KuramotoCore.Round12.Quadrupole.closed_moments},
\leanref{QuadrupoleCap}{KuramotoCore.Round12.Quadrupole.localMinimum_second_cap},
\leanref{ExplicitCandidate}{KuramotoCore.S7Explicit.mu0_bounds},
\leanref{WeightedOrientationTransport}{KuramotoCore.Round12.Transport.localMinimum_first_cap}.}
\end{lemma}

\begin{proof}
Here we are treating a nonsynchronous \emph{local minimum}.
The closed-degree synchronization theorem for local minima therefore
allows us to take $\mu<3/4$. Section~\ref{sec:transfer} explains how
to use the estimate without this reduction for general equilibria.
Pad $1-A$ with a diagonal correction to form the symmetric matrix
$B_{ij}=1-A_{ij}+\mathbf1_{i=j}(q-n+d_i)$. Its entries are
nonnegative and all row sums equal $q$. Rotate so that
$\sum_i e^{2\mathrm i x_i}=ns$, where $x_i=\theta_i-\phi$.
Set $v_i=\cos x_i$, $X=\sum_i v_i^2=n(1+s)/2$, $L=\sum_i v_i$
and $U=|Z|^2$. Then $\sum_i v_i\sin x_i=0$ and
$|\sum_i v_i e^{\mathrm i\theta_i}|^2=X^2$.\formalnote{%
\leanref{ClosedDegreeSynchronization}{KuramotoCore.localMinimum_synchronous_closed_degree},
\leanref{QuadrupoleWeights}{KuramotoCore.Round12.Quadrupole.padded_row},
\leanref{QuadrupoleWeights}{KuramotoCore.Round12.Quadrupole.padded_nonneg},
\leanref{PrincipalHarmonicDirection}{KuramotoCore.PrincipalHarmonic.exists_principal_direction}.}

Let $T=\sum_{ij}B_{ij}s_{ij}^2$ and
$W=\sum_{ij} B_{ij}(v_i+v_j-2L/n)^2$. Multiplying the force
equations by $v_i\sin x_i$ and adding the Hessian gives
\[
 H_\theta(v)=\sum_{ij}A_{ij}(1-c_{ij})v_iv_j.
\]
For verification, the ordered pair identity is
$c_{ij}(v_i-v_j)^2+(v_i\sin x_i-v_j\sin x_j)s_{ij}
=2(1-c_{ij})v_iv_j$. On replacing $A$ by $1-B$ in the last sum
the diagonal correction disappears. The complete sum is $L^2-X^2$.
Use
\[
 2(c_{ij}-1)v_iv_j=2v_i^2+2v_j^2-(v_i+v_j)^2-s_{ij}^2
\]
and the row sums of $B$ to obtain
\[
 n(2X^2+2H_\theta(v)+W+T)=2(n-2q)L^2+4qnX .
\]
The subtraction of $2L/n$ in $W$ keeps the contribution of the
chosen direction of the mean.\formalnote{%
\leanref{QuadrupoleTrial}{KuramotoCore.Round12.Quadrupole.axis_force_trial},
\leanref{QuadrupoleTrial}{KuramotoCore.Round12.Quadrupole.axis_complement_pair},
\leanref{QuadrupoleBalance}{KuramotoCore.Round12.Quadrupole.localMinimum_axis_centered}.}

Stationarity leaves $\sum_j B_{ij}s_{ij}=\sum_j s_{ij}$.
Cauchy--Schwarz in each row therefore yields
$qT\ge\sum_i(\sum_j s_{ij})^2\ge(n-X)U$. For the second
inequality the two orthogonal columns $(\cos x_i)_i$ and
$(\sin x_i)_i$ have squared norms $X$ and $n-X$, and the sum
is the squared norm of their linear combination with coefficients
of squared length $U$. Since $L^2\le U$, rearrangement gives
\[
\begin{split}
 n(2qX-U)(2q-X)={}&nq(2H_\theta(v)+W)+n(qT-(n-X)U)\\
 &+2q(n-2q)(U-L^2)+(n-2q)^2U .
\end{split}
\]
Discard all but the last term on the right and substitute $U=n^2r^2$.
This gives the asserted inequality. Its bracket is strictly positive
by \eqref{eq:firstdisk}, since $0<1-\mu<1$. Hence $s\le3-4\mu$.
At the algebraic floor the previous test gives
$r<.115<3-4\mu_0$.\formalnote{%
\leanref{QuadrupoleWeights}{KuramotoCore.Round12.Quadrupole.padded_torque},
\leanref{SecondMomentProjection}{KuramotoCore.transverse_square_sum_lower},
\leanref{QuadrupoleCap}{KuramotoCore.Round12.Quadrupole.axis_budget},
\leanref{QuadrupoleCap}{KuramotoCore.Round12.Quadrupole.principal_budget}.}
\end{proof}

The inequality does not constrain the relative angles of the
harmonics strongly enough on its own. The next two sections address
opposite ends of the fourth-harmonic range. The first treats
arbitrarily small $D$, including a singular endpoint. The second
forces the remaining witnesses into $D<1/10$.

\section{An absolute neighborhood of four quarter turns}\label{sec:tangent}

A small fourth-harmonic deficit controls the average angular error but permits outliers. We exclude a neighbourhood of the square uniformly in graph size. Here we use cubic vanishing at a local minimum. Section~\ref{sec:transfer} treats the case of a semidefinite Hessian alone.

\begin{proposition}\label{prop:tangent}
There is an absolute $D_*>0$ such that, if $\delta(G)+1\geq\mu_0 n$,
a local minimum with $D=1-|\rho_4|\leq D_*$ is synchronous.
The tolerance is independent of both $n$ and the excess degree.\formalnote{%
\leanref{AbsoluteQuarterRoot}{KuramotoCore.QuarterKernel.WeakTangent.absolute_quarter_deficit_pos},
\leanref{AbsoluteQuarterRoot}{KuramotoCore.QuarterKernel.WeakTangent.absolute_quarter_root_sync}.}
\end{proposition}

\paragraph{The exact support and the cubic test.}
First suppose $\theta_i=\alpha+j_i\pi/2\bmod 2\pi$.
For each $a=0,1,2,3$ put $v^a_i=(j_i-a)\bmod 4$, taking values
in $\{0,1,2,3\}$. Each edge contributes a nonpositive quantity to
$H_\theta(v^a)$, so this Hessian and hence its corresponding cubic
vanish. With $d_a=v^a_i-v^a_j$ and $x=\theta_i-\theta_j$, direct
substitution of the sixteen label pairs gives
\[
 24(1-\cos x)=\sum_{a=0}^3
 \big(-\sin x\,d_a^3+\sin x\,d_a-3\cos x\,d_a^2\big).
\]
Summing over edges, the linear terms vanish by stationarity, so
the energy is zero. The graph is connected since every closed
neighborhood contains more than half the vertices.\formalnote{%
\leanref{QuarterSupport}{KuramotoCore.QuarterSupport.energy_identity},
\leanref{QuarterSupport}{KuramotoCore.QuarterSupport.energy_zero_of_localMinimum},
\leanref{TangentEndpoint}{KuramotoCore.QuarterKernel.WeakTangent.tangent_zero_sync}.}

\paragraph{The main set.}
Write $\eta=1/800000$. Let $K$ be one plus the sum of the three
coefficient bounds in \texttt{WeakShiftSector}. For each sector
the bound is $\sum_{v,i}(|a_v|+|\beta_{vi}|+|\gamma_{vi}|+
\sum_j|H_{vij}|)$ for the scales, two degree multipliers and mass
coefficients of its four vertex tests. Set
\[
 \xi=\frac{10^{-100}}{1+K},\quad \varepsilon=\xi^2,\quad
 b=\varepsilon/4,\quad \sigma=(\varepsilon/8)^2/8,\qquad
 D_*=\tfrac12\big(\eta\sigma^3/(2\cdot10^7)\big)^2 .
\]
Align the fourth harmonic and take nearest quarter offsets. Their
mean square is at most $D/2$. Keep offsets of magnitude at most
$\varepsilon/8$ in $B$ and recenter them by their mean, shifting
$\alpha$ accordingly. For the new offsets $t$ and $\beta=|B^c|$,
Cauchy--Schwarz and the square bound give
\[
 \sum_B t_i=0,\quad |t_i|\leq b\ (i\in B),\quad
 \beta\leq\varepsilon^2n/100,\quad
 \sum_B|t_i|+\beta\leq n\eta\sigma^3/10^7 .
\]
Outside $B$, both squared coordinates relative to $\alpha$ are
at least $\sigma$. This separation permits a small exceptional set
even when $n$ is arbitrarily large.\formalnote{%
\leanref{WeakShiftSector}{KuramotoCore.QuarterKernel.weakShiftBound},
\leanref{WeakShiftPenalty}{KuramotoCore.QuarterKernel.weakShiftSize},
\leanref{WeakShiftRadius}{KuramotoCore.QuarterKernel.weakShiftRadius_tiny},
\leanref{MixedStraySetup}{KuramotoCore.Round12.WeakStray.weakDeficit},
\leanref{MixedStraySetup}{KuramotoCore.Round12.WeakStray.weak_deficit_setup},
\leanref{WeakQuarterDecomposition}{KuramotoCore.Round12.WeakStray.exists_weak_quarter_decomposition},
\leanref{WeakQuarterCenteredSetup}{KuramotoCore.Round12.WeakStray.exists_centered_weak_quarter_setup}.}

\paragraph{Why the masses approach the seven-cluster pattern.}
Assume nonsynchrony. Retain in $R\subset B$ the vertices with at
most $\varepsilon n$ neighbors of opposite label. The two quarter
coordinate Hessians penalize opposite edges, and stationarity
approximately balances the two adjacent degrees. The resulting
repair retains $|R^c|\leq3\varepsilon n$ and gives each present
adjacent link in $R$ a weight in $[1-48000\varepsilon,1]$ so
that incoming and outgoing weights agree at every vertex. Thus
each interface has the same total. In units of $|R|^2$ this total
$F$ satisfies, for $X_i=|R_i|/|R|$ and $\Delta=48004\varepsilon$,
\[
 X_i(\mu_0-\Delta-X_i)/2\leq F\leq X_iX_{i+1}.
\]
The lower bound counts closed degrees after allowing every internal
link. Moving to $Y_i=(1-200\Delta)X_i+200\Delta/4$ restores the
same inequalities with $\Delta=0$ and a new common total, namely
$Y_0(\mu_0-Y_0)/2$ when $Y_0$ is largest.\formalnote{%
\leanref{WeakMassRepair}{KuramotoCore.Round12.WeakStray.weak_mass_repair},
\leanref{ShiftedMassWitness}{KuramotoCore.Round12.WeakStray.shifted_mass_witness},
\leanref{WeakShiftFlow}{KuramotoCore.QuarterKernel.weakShift_flow}.}

Order the labels also so that $X_1\geq X_3$. To justify the
normalization, let $C_R=\frac12\sum_{\ell=0}^3
\sum_{a,b\in R_\ell}(t_a-t_b)^2$. The cost of exceptional vertices
and the comparison with the four complete groups give, respectively,
\[
 \eta\sigma^2\beta\leq 16384\sum_{i\in B}t_i^2,\qquad
 n\sum_{i\in B}t_i^2\leq2048 C_R .
\]
If $C_R=0$, every retained or discarded vertex in $B$ has zero
offset and $\beta=0$. The cubic test for exact quarter support
then gives synchrony, a contradiction.\formalnote{%
\leanref{QuarterCliqueProfile}{KuramotoCore.QuarterRepair.retainedCliqueEnergy},
\leanref{ShiftedMassWitness}{KuramotoCore.Round12.WeakStray.shifted_mass_witness},
\leanref{WeakMaskedEnergy}{KuramotoCore.QuarterRepair.weak_masked_energy},
\leanref{ShiftedMaskApplication}{KuramotoCore.QuarterRepair.shifted_ordered_shape},
\leanref{QuarterSupport}{KuramotoCore.QuarterSupport.synchronous_of_supported_localMinimum}.}

The shifted vector
has barycentric weights $r_v$ in one of three tetrahedra. Here the
finite calculation uses two $5\times5$ response matrices at each
of the $3\cdot4$ vertices. They test the quarter coordinates
with four groupwise linear corrections. After division by $C_R$,
the Hessian lower bound on the
combined response is $-2\cdot10^6\xi$. The upper bound uses the
degree bounds and four two-variable covariance forms. In each
sector the four polynomial remainders are sums of squares,
nonnegative multiples of the interface slacks and
$\sum_{v,w}N_{vw}r_vr_w$, with $N_{vw}\geq0$ and
$N_{vv}\geq1/2000$ for $v\ne2$. Thus each is at least
$(1-r_2)^2/6000$ by Cauchy--Schwarz. Allowing the coefficient
error from shifting gives
\[
 (1-r_2)^2/6000\leq 2\cdot10^6\xi+112K(200\Delta).
\]
Hence the distance in maximum norm from $X$ to vertex 2 is at most
\[
 200\Delta+\sqrt{6000(2\cdot10^6\xi+112K(200\Delta))}\leq10^{-40}.
\]
Restoring $B\setminus R$ and rotating labels puts the smaller
group at 2.\formalnote{%
\leanref{WeakShiftPenalty}{KuramotoCore.QuarterKernel.weakShift_penalty},
\leanref{WeakShiftPhysical}{KuramotoCore.QuarterRepair.weakShift_physical},
\leanref{WeakShiftSector}{KuramotoCore.QuarterKernel.weakShift_sector},
\leanref{ShiftedMaskApplication}{KuramotoCore.QuarterRepair.shifted_ordered_shape},
\leanref{WeakShiftRadius}{KuramotoCore.QuarterKernel.weakShiftRadius_error},
\leanref{EndpointQuarterSetup}{KuramotoCore.QuarterRepair.endpoint_quarter_setup}.}

\paragraph{A test at the limiting masses.}
Put $d=(1+q_*)/2$, $M=|B|/(3+d)$ and give each vertex mass $1/M$.
Write $m_i=|B_i|/M$, $h=\|m-(1,1,d,1)\|_\infty\leq10^{-30}$,
$u=\beta/M$, $S_i=\int_{B_i}t$, $V_i=\int_{B_i}t^2$,
$V=\sum V_i$, $W=\int_B t^4$. All pair masses below use $M^{-2}$
and count each unordered pair once. Take $w=w_*$ from
Section~\ref{sec:lower}, and set $A=-(f_w+e_w)/(f_w-e_w)>0$
using the derivatives there at $(q_*,w)$. Use the trial pair
$(\cos(i\pi/2),\sin(i\pi/2))+k_i t$ in group $i$, where
\begin{align*}
 k^c&=(0,-K_c,0,K_c), & k^s&=(K_0,-K_1,-K_2,-K_1),\\
 K_1&=(1-d)w,\quad K_c=2d-K_1, &
 K_0&=2(d-(1-d)/w),\quad K_2=(1+d)/d .
\end{align*}
Use squared norm $A x^2+y^2$. To the two weighted Hessians on
$B$ add the restricted first variation with group multiplier
$P t+\ell_i t^2+J_i t^3$, $P=A+1$. Call the normalized sum
$\mathcal T$. The coefficients below give a multiplier of magnitude
at most $4|t|$.\formalnote{%
\leanref{QuarterS7Dual}{KuramotoCore.QuarterKernel.sineDual},
\leanref{S7CriticalDual}{KuramotoCore.QuarterKernel.critical_weights},
\leanref{WeakTangentDefs}{KuramotoCore.QuarterKernel.WeakTangent.mult},
\leanref{WeakTangentPhysicalScalar}{KuramotoCore.QuarterKernel.WeakTangent.mult_bound},
\leanref{TangentLower}{KuramotoCore.QuarterKernel.WeakTangent.tangentValue_split}.}

For a scalar trial $v$ put $R_e(v)=\sum_{i\in B,\ i\sim e}
\cos(\theta_e-\theta_i)v_i$ and $D_e=\beta+\sum_{i\sim e}
\cos(\theta_e-\theta_i)$. Give the exceptional vertices values
$w_e$. In the expanded Hessian, the sum over ordered adjacent
pairs of distinct exceptional vertices satisfies
\[
 -\sum_{\substack{e,f\notin B\\ e\sim f}}\cos(\theta_e-\theta_f)w_ew_f
 \leq \sum_{e,f\notin B}\frac{w_e^2+w_f^2}{2}
 =\beta\sum_{e\notin B}w_e^2 .
\]
Thus the Hessian is bounded above by its restriction to $B$ plus
$\sum_{e\notin B}\big(R_e(v^2)-2R_e(v)w_e+D_e w_e^2\big)$.
If there are exceptional vertices, the open row field is nonnegative,
so $D_e\geq\beta>0$. Choosing $w_e=R_e(v)/D_e$ leaves the boundary
term $R_e(v^2)-R_e(v)^2/D_e$ in this upper bound.\formalnote{%
\leanref{FiniteStraySchur}{KuramotoCore.QuarterKernel.supported_dirichlet_diagonal_upper},
\leanref{FiniteStraySchur}{KuramotoCore.QuarterKernel.finite_stray_schur},
\leanref{PhysicalStrayGeneral}{KuramotoCore.Round12.WeakStray.general_zeroExtension_boundary},
\leanref{PhysicalStrayGeneral}{KuramotoCore.Round12.WeakStray.general_zeroExtension_laplacian},
\leanref{PhysicalStrayGeneral}{KuramotoCore.Round12.WeakStray.localMinimum_general_main_stray_cost}.}

For weights $(A/2,1/2)$ the combined term is at most
$-\eta\sigma^2 n/2048$ by the signed row estimate. Its capacity
conditions reduce to group sizes at most $.262n$, at least $.6929n$
neighbors in $B$ per exceptional vertex, and
$((A+1)/2+\eta)\cdot .262\leq2\min(1,A)(.6929-2\cdot .262)$.
Doubling and normalizing gives at least $\eta\sigma^2u/400$
from the restricted Hessians. Stationarity bounds the multiplier
error by $4\beta\sum_B|t_i|/M^2\leq\eta\sigma^2u/2000$. Thus
$\mathcal T\geq\eta\sigma^2u/500$.\formalnote{%
\leanref{PhysicalStrayGeneral}{KuramotoCore.Round12.WeakStray.localMinimum_general_main_stray_cost},
\leanref{MixedStrayActual}{KuramotoCore.Round12.WeakStray.localMinimum_mixed_far_row},
\leanref{WeakTangentTrial}{KuramotoCore.QuarterKernel.WeakTangent.raw_trial_lower},
\leanref{TangentLower}{KuramotoCore.QuarterKernel.WeakTangent.tangent_lower}.}

\paragraph{Accounting for missing links.}
On a consecutive pair with offsets $x,y$ the linear terms cancel.
The remaining polynomial through degree three is
\begin{align*}
 E_i(x,y)&=-2(x-y)(g_i^+x-g_{i+1}^-y)-\ell_i x^2+\ell_{i+1}y^2\\
 &\quad +(x-y)\big(P(x-y)^2/3+\|k_i x-k_{i+1}y\|^2\big)
         -J_i x^3+J_{i+1}y^3 .
\end{align*}
Here $g^+=(K_0,AK_c+K_1,K_2,AK_c-K_1)$ and $g^-$ exchanges
entries 1 and 3. The upper error is $1000(x^4+y^4)$. Choose
$J_i=P/3+\|k_i\|^2$ for $i\ne0$, then choose $J_0$ to make the
cubic part of $E_0(1,-1/w)$ vanish. This cubic is divisible by
$x+wy$, the very factor needed to bound it on missing links.\formalnote{%
\leanref{WeakTangentPhysicalCross}{KuramotoCore.QuarterKernel.WeakTangent.cross_le},
\leanref{WeakTangentPhysicalCubic}{KuramotoCore.QuarterKernel.WeakTangent.central_factor}.}

Let $O$ be the mass of opposite edges in $B$. Write $d_i'=2-d-m_{i+2}$.
At a vertex of group $i$ let $o$ denote its opposite neighbor mass
and $l$ its missing adjacent mass, both within $B$. The degree bound
gives $z=d_i'+u+o-l\geq0$. Define
\[
 L=O+\sum_i S_i^2+V_2+\int_B zt^2+\int_{\rm missing} R_i(x,y),
\]
where the last sum runs over missing consecutive pairs and
$(R_0,R_1,R_2,R_3)=((x+wy)^2,x^2+y^2,x^2+y^2,(y+wx)^2)$.
To bound the cost of deleting a pair, start with
$G_0=K_0+AK_c-K_1$, $\pi_0=2K_0+G_0/w$,
$\pi_1=\pi_3=2(AK_c-K_1)+G_0w$, $\pi_2=11$. Set
\[
 C_i=(P+\|k_i\|^2)m_i-2(g_i^+m_{i+1}+g_i^-m_{i-1})+\pi_i d_i',
 \qquad T=\frac{w^2 C_0+C_1+C_3}{w^2+2}.
\]
At $(1,1,d,1)$ the three coefficients in $T$ vanish exactly.
Add $a_j=(T-C_j)/(1-d)$ to $\pi_j$ for $j=1,3$, subtract
$(a_1+a_3)/(2w^2)$ from $\pi_0$, and set
$\ell_0=(a_1-a_3)/(2w^2)$, all other $\ell_i=0$.
With these adjusted prices, completing squares and using the
cubic factor gives\formalnote{%
\leanref{TangentDebtDefs}{KuramotoCore.QuarterKernel.WeakTangent.loss},
\leanref{WeakTangentZeros}{KuramotoCore.QuarterKernel.WeakTangent.baseCost_critical},
\leanref{WeakTangentDefs}{KuramotoCore.QuarterKernel.WeakTangent.price},
\leanref{WeakTangentPhysicalFull}{KuramotoCore.QuarterKernel.WeakTangent.missing_edge_le}.}
\[
 -E_i+.1R_i\leq\pi_i x^2+\pi_{i+1}y^2+
 130000h^2(x^2+y^2)+160000(x^4+y^4).
\]

Summing stationarity by group yields a common current $F'$ up
to errors bounded in terms of $E=V+O+u$. Specifically
$m_i(1+2d-m_i)/2-6E\leq F'\leq m_im_{i+1}+4E$.
Write $x=m_0-1$, $y=m_2-d$, $z'=|m_1-m_3|$.
Comparing the lower bounds at group 0 and the larger of 1 and 3
with the upper bound $m_2\min(m_1,m_3)+4E$ gives
\[
 x\leq50(E+h^2)+
 \begin{cases}.796y-.55z'& y\geq0,\\3y-z'&y<0.\end{cases}
\]
In $(w^2+2)T=H_0x+H_2y$ the coefficients lie in
$[10.415,10.416]$ and $[-8.409,-8.407]$ respectively.
Substitution using $h\leq|x|+|y|+z'$ gives
$T\leq-.006h+200(E+h^2)$.\formalnote{%
\leanref{WeakTangentCone}{KuramotoCore.QuarterKernel.WeakTangent.flow_cone},
\leanref{WeakTangentDerivative}{KuramotoCore.QuarterKernel.WeakTangent.T_identity},
\leanref{WeakTangentGain}{KuramotoCore.QuarterKernel.WeakTangent.directional_gain}.}
Consequently the adjusted coefficients
$C_i-\ell_i(m_{i+1}-m_{i-1})$, with $C_i$ recomputed using
the adjusted prices, are at most $-.005h+200E-{\bf1}_{i=2}$.
Sum over complete adjacent pairs, subtract the missing terms by
the last display and use $l=d_i'+u+o-z$. The within-group sums
use $\int_{x<y}(t_x-t_y)^2=m_iV_i-S_i^2$ over all unordered
pairs in group $i$, and each present opposite edge contributes
at most $-2$ before normalization. Collecting terms yields\formalnote{%
\leanref{TangentFlow}{KuramotoCore.QuarterKernel.WeakTangent.tangent_common_flow},
\leanref{WeakTangentGain}{KuramotoCore.QuarterKernel.WeakTangent.T_gain},
\leanref{WeakTangentCost}{KuramotoCore.QuarterKernel.WeakTangent.cost_bound},
\leanref{TangentAssembly}{KuramotoCore.QuarterKernel.WeakTangent.tangent_assembly},
\leanref{TangentUpper}{KuramotoCore.QuarterKernel.WeakTangent.tangent_upper}.}
\[
 \mathcal T\leq-.005hV-.05L+
 10^7\big((hb+h^2)V+V^2+W+uV+OV+b^2O\big).
\]

Two estimates close the argument without dividing by a possibly
zero loss. First $l+z\geq1/12$, and on missing pairs
$x^4+y^4\leq4b^2R_i+6x^2y^2$. Summation gives
$W\leq100(V^2+b^2L)$. Second, testing the group 1 and 3 force
inequalities with $t+b$ and $t-b$ gives
$V_1+V_3\leq2\sum S_i^2+64b(h+u+V+O)$. Using
$(1-d)V_0/2\leq2L+12(V_1+V_3)$ gives
$V\leq20000(L+bh+bu)$.\formalnote{%
\leanref{TangentFourthPoint}{KuramotoCore.QuarterKernel.WeakTangent.fourth_missing},
\leanref{TangentFourth}{KuramotoCore.QuarterKernel.WeakTangent.tangent_fourth_bound},
\leanref{TangentFaceBound}{KuramotoCore.QuarterKernel.WeakTangent.tangent_face_bound},
\leanref{TangentVariance}{KuramotoCore.QuarterKernel.WeakTangent.tangent_variance_bound}.}

Use the latter estimate on one factor of $V^2$. Since $O\leq L$,
$b,h\leq10^{-30}$ and $V\leq\min(4b^2,4b\eta\sigma^3/10^7)$,
the entire error multiplied by $10^7$ is at most
$.001hV+.01L+\eta\sigma^2u/1000$. Comparing with the lower
bound forces $u=L=hV=0$. Multiplying the variance bound by $V$
now gives $V^2=0$. Every vertex therefore lies on the exact
quarter support, and the cubic test proves the proposition.\formalnote{%
\leanref{TangentUpper}{KuramotoCore.QuarterKernel.WeakTangent.variance_controls},
\leanref{WeakTangentAbsorption}{KuramotoCore.QuarterKernel.WeakTangent.endpoint_absorption},
\leanref{TangentEndpoint}{KuramotoCore.QuarterKernel.WeakTangent.tangent_endpoint}.}

\section{Global localization}\label{sec:localize}

A small first moment allows many phase patterns. We distinguish those near a square by proving $|\rho_4|>0.9$.

\begin{proposition}\label{prop:global-localization}
Suppose a nonsynchronous local minimum exists and
$(\delta(G)+1)/n\ge\mu\ge .6929$. Then
\[
 0<D=1-|\rho_4|<.1,\qquad
 |\rho_1|^2\le .002353,\qquad
 \frac{\delta(G)+1}{n}<.6975 .
\]
\end{proposition}

All decimals here are rational numbers. Put $R=|\rho_4|$,
$r=|\rho_1|$ and $s=|\rho_2|$. We use $r<.115$, $s\le .2284$
and the exclusion of $R=1$ by the quarter-turn argument.
The first step will force $R>.6$ without choosing a preferred axis.
Once this is known we can measure all angles relative to the fourth
harmonic, retaining information about the relative phases of the
Fourier coefficients.\formalnote{%
\leanref{QuarticBounds60}{KuramotoCore.Round12.Quartic.R60.box_of_fourth},
\leanref{QuarterSupport}{KuramotoCore.QuarterSupport.synchronous_of_fourfold_synchronous},
\leanref{GaugeQuarticFourth90}{KuramotoCore.Round12.Quartic.closed_fourth_lower90},
\leanref{ConeRootBand}{KuramotoCore.Round12.orderNormSq_cap6929},
\leanref{HullEndpoint6975}{KuramotoCore.Round12.Arc.sync_closed_6975}.}

\subsection{Four independent vertices}

Let $x,y,z,w$ denote the phases at four independent uniformly chosen
vertices. The notation $A_{xy}$ means the closed adjacency indicator
of the chosen vertices, even when several vertices have the same
phase. Use the real moments
\[
 M_B(a,b,c,d)=\mathbb E\,[B_{xy}\cos(ax+by+cz+dw)],
 \qquad B=A\ \text{or}\ 1 .
\]
The frequencies are stored doubled as integers. A missing pair uses
$M_1-M_A$. All moments have absolute value at most one and
$M_1(0,0,0,0)=1$. We can exchange $x,y$, exchange $z,w$, and reverse
all signs. When $B=1$ all four positions are interchangeable.\formalnote{%
\leanref{QuarticMean}{KuramotoCore.Round12.Quartic.value},
\leanref{QuarticMean}{KuramotoCore.Round12.Quartic.value_abs},
\leanref{QuarticMean}{KuramotoCore.Round12.Quartic.value_const},
\leanref{QuarticNormalize}{KuramotoCore.Round12.Quartic.value_norm}.}

Here is the certificate calculation. For any list of functions $f_i(x)$
we obtain three positive semidefinite matrices by polarizing the
nonnegative expressions below at $f=\sum u_i f_i$.
\[
\begin{aligned}
 &\mathbb E[(A_{xy}-.6929)|f(x)|^2],\qquad
    |\mathbb E f(x)|^2,\\
 &\mathbb E[A_{xy}\cos(x-y)|f(x)-f(y)|^2].
\end{aligned}
\]
The first uses the degree bound conditional on the first vertex.
The last adds the Hessian tests for the real and imaginary parts of
$f$. For pair functions $g_i(x,y)$ one may similarly use
$\mathbb E[B_{xy}|g(x,y)|^2]$ for $B=A,1-A$.
The functions used below average over one extra vertex. Multiplying
two such averages introduces the independent vertices $z,w$, so the
matrix entries expand in the displayed moments.\formalnote{%
\leanref{QuarticDegree}{KuramotoCore.Round12.Quartic.row_density},
\leanref{QuarticPair}{KuramotoCore.Round12.Quartic.pair_positive},
\leanref{QuarticFormBridge}{KuramotoCore.Round12.Quartic.degree_gram},
\leanref{QuarticFormBridge}{KuramotoCore.Round12.Quartic.product_gram},
\leanref{QuarticFormBridge}{KuramotoCore.Round12.Quartic.hessian_gram}.}

Stationarity gives the additional equality
\[
 M_A(a+1,-1,c,d)-M_A(a-1,1,c,d)=0 .
\]
Indeed the difference is $-2\mathbb E[A_{xy}\sin(x-y)
\sin(ax+cz+dw)]$, zero on averaging over $y$. It can enter with
either sign. For a positive semidefinite matrix $K$ an integer array
of columns $v_i$ supplies the nonnegative sum
$\sum_{ij}(v_i\cdot v_j)K_{ij}$, by summing one quadratic form per
row. All coefficient collections use integer arithmetic after
clearing denominators.\formalnote{%
\leanref{QuarticDegree}{KuramotoCore.Round12.Quartic.force_zero},
\leanref{GaugeQuarticAngular}{KuramotoCore.Round12.Quartic.Gauge.force_angular4},
\leanref{QuarticFormBridge}{KuramotoCore.Round12.Quartic.gram_positive}.}

To see how the contradiction is verified, collect equal moments into
a form $F=c_0+\sum_{\nu\ne0}c_\nu M_\nu$, with $0$ denoting only the
constant moment of the unrestricted average. Write
\begin{equation}\label{eq:global-score}
 U(F)=c_0+\sum_{\nu\ne0}|c_\nu|\,b_\nu,\qquad |M_\nu|\le b_\nu .
\end{equation}
Initially take $b_\nu=1$. One can replace a long sum $F$ by a shorter
one $F'$ after checking $U(F-F')\le0$, since this proves $F\le F'$.
The final check $U(F')<0$ contradicts $F\ge0$.\formalnote{%
\leanref{QuarticAggregation}{KuramotoCore.Round12.Quartic.eval_le_upper},
\leanref{QuarticAggregationCompress}{KuramotoCore.Round12.Quartic.compress_sound},
\leanref{QuarticAggregationCompress}{KuramotoCore.Round12.Quartic.Dominates.lt_zero}.}

\subsection{Two bounds on the fourth harmonic}

Suppose first that $R\le .6$. The three powers $|\rho_j|^2$ for
$j=1,2,4$ are bounded above by $.115^2,.2284^2,.6^2$, respectively.
For other frequencies use one as the upper bound. Each difference
between a bound and its power can multiply a nonnegative test.
For instance
\[
 M_B(a,b,j,-j)=|\rho_j|^2 M_B(a,b,0,0)
\]
by independence, so the product still uses only four vertices.
For each $j=1,2,4$ the upper slack multiplies the pair test on
$e^{\mathrm i k(x-y)}$ for each of $A,1-A$. The other pair tests use
\[
 2\,\mathbb E_z \sigma\bigl(i((x+y)/2-z)\bigr)
       \,\tau\bigl(j(x-y)/2\bigr),
 \qquad \sigma,\tau\in\{\sin,\cos\},
\]
with integer indices $i,j$. The product and Hessian tests use
$f_k(x)=\mathbb E_z\exp(\mathrm i[k(x-z)+h x])$, $h=0,\ldots,9$.
The degree tests use the real and imaginary parts at $h=0$.
There are two degree blocks, six pair blocks multiplied by the
three power slacks, eight pair blocks for the four choices of
$(\sigma,\tau)$ and two masks, and ten blocks each for products and
Hessians. The 36 blocks have 423 columns in all, at most 30 per
block.\formalnote{%
\leanref{QuarticPower}{KuramotoCore.Round12.Quartic.angular_diagonal},
\leanref{QuarticSpin}{KuramotoCore.Round12.Quartic.spin},
\leanref{QuarticPair}{KuramotoCore.Round12.Quartic.pairFeature},
\leanref{QuarticFormBridge}{KuramotoCore.Round12.Quartic.loc_gram},
\leanref{QuarticGramData60}{KuramotoCore.Round12.Quartic.R60.gramBundle},
\leanref{QuarticMatrices60}{KuramotoCore.Round12.Quartic.R60.matrices_nonneg}.}

The scalar list adds one degree inequality, 30 stationarity
equalities, 15 individual power bounds and 45 products of bounds
(including lower bounds of zero). Compressing the Gram sum leaves
510 terms. Adding the 272 terms from expanding the scalar list
and collecting gives $U<0$ in \eqref{eq:global-score}. This proves
$R>.6$.\formalnote{%
\leanref{QuarticClauses60}{KuramotoCore.Round12.Quartic.R60.clauses},
\leanref{QuarticClauses60}{KuramotoCore.Round12.Quartic.R60.scalar_bound},
\leanref{QuarticGramReduced60}{KuramotoCore.Round12.Quartic.R60.gramBundle_bound},
\leanref{QuarticRemainder60}{KuramotoCore.Round12.Quartic.R60.residual_negative},
\leanref{QuarticFourth60}{KuramotoCore.Round12.Quartic.closed_fourth_lower}.}

Rotate so that $\rho_4=R$. In an independently averaged position
the frequencies $4$ and $-4$ now give the same factor. Use vertex
functions $\mathbb E_z e^{\mathrm i(ax+cz)}$ and pair functions
$\mathbb E_z e^{\mathrm i(ax+by+cz)}$. On a rectangle with
$R\in[l,u]$, additional nonnegative factors are $R-l$, $u-R$ and
$(R-l)(u-R)$, as well as the lower and upper slacks for the squared
amplitudes. Such factors are inserted where the two independent
positions are available. In the final score use a factor $r_{\max}$
for each independent frequency $\pm1$, $.2284$ for each $\pm2$,
and one otherwise. These bounds multiply by independence. For
$M_A$ only $z,w$ are independent of the mask.\formalnote{%
\leanref{GaugeQuarticRange}{KuramotoCore.Round12.Quartic.Gauge.align_phase},
\leanref{GaugeQuarticNormalize}{KuramotoCore.Round12.Quartic.Gauge.value_normKey},
\leanref{GaugeQuarticWindow}{KuramotoCore.Round12.Quartic.Gauge.Gate.nonneg},
\leanref{GaugeQuarticScale}{KuramotoCore.Round12.Quartic.Gauge.Bounds.value_le},
\leanref{GaugeQuarticAggregate}{KuramotoCore.Round12.Quartic.Gauge.checkKeys_negative}.}

The following counts refer to vertex Gram tests, packed pair Gram
tests, scalar clauses and terms of the final form, respectively.
For each row Lean checks the Gram expansions, the upper comparisons,
and the strict negativity of the final score.\formalnote{%
\leanref{GaugeQuarticCertificate}{KuramotoCore.Round12.Quartic.Gauge.safe_ticket},
\leanref{GaugeFastRender}{KuramotoCore.Round12.Quartic.Gauge.Fast.Wide.safe_render},
\leanref{GaugeQuarticLiteral}{KuramotoCore.Round12.Quartic.Gauge.feed_sound},
\leanref{GaugeQuarticWestExcluded}{KuramotoCore.Round12.Quartic.Gauge.West.excluded},
\leanref{GaugeQuarticEastExcluded}{KuramotoCore.Round12.Quartic.Gauge.East.excluded},
\leanref{GaugeQuarticBridgeExcluded}{KuramotoCore.Round12.Quartic.Gauge.Bridge.excluded},
\leanref{GaugeQuarticHighExcluded}{KuramotoCore.Round12.Quartic.Gauge.High.excluded}.}
\begin{center}
\begin{tabular}{@{}llrrrr@{}}
\toprule
$r$ & $R$ & Vertex & Pair & Scalar & Terms\\
\midrule
$[0,.045]$     & $[.60,.83]$ & 57 & 12 & 58 & 805\\
$[0,.034]$     & $[.83,.90]$ & 58 & 12 & 49 & 805\\
$[.034,.045]$  & $[.83,.90]$ & 67 & 14 & 61 & 805\\
$[.045,.115]$  & $[.60,.90]$ & 58 & 14 & 46 & 611\\
\bottomrule
\end{tabular}
\end{center}
The four closed rectangles cover $0\le r\le .115$ and
$.6\le R\le .9$, including their shared boundaries. Hence $R>.9$.\formalnote{%
\leanref{GaugeQuarticNinety}{KuramotoCore.Round12.Quartic.Gauge.cover_ninety},
\leanref{GaugeQuarticFourth90}{KuramotoCore.Round12.Quartic.closed_fourth_lower90}.}

\subsection{Projections of the first two harmonics}

Choosing one of four quarter-turn rotations and reflecting if necessary gives
$\rho_1=X+\mathrm iY$ with $0\le Y\le X$, preserving $\rho_4=R$.
Write $Z=\operatorname{Re}\rho_2$. Let $b_j(x)$ be the real Fourier
basis through degree $j$, starting with $1$ and then the cosine and
sine of each frequency, and $c_j$ the same vector without the
constant. Set $v=\mathbb E b_7(x)$. The following test turns degree,
force and Hessian information into inequalities for $v$.\formalnote{%
\leanref{ConeRootFrame}{KuramotoCore.Round12.Cone.Root.oriented6929},
\leanref{HullCoeffs}{KuramotoCore.Round12.Hull.b7},
\leanref{ConeDefs}{KuramotoCore.Round12.Cone.moments}.}

Take $W\ge0$, a real function $F$, and a positive semidefinite
$10\times10$ matrix $L$. Write $\Delta c=c_5(x)-c_5(y)$ and let
\[
 K(x,y)=W(x)+W(y)+\sin(x-y)(F(x)-F(y))
         +\cos(x-y)\Delta c^{\mathsf T}L\Delta c .
\]
If $P_0\ge0$ and $P_0\ge K$ pointwise, then at a closed degree
floor $\alpha$ we have
\begin{equation}\label{eq:global-price}
 2\alpha\,\mathbb E W(x)\le\mathbb E[A_{xy}K(x,y)]
                  \le\mathbb E P_0(x,y).
\end{equation}
Indeed the sine term averages to zero on closed edges by
stationarity. Factoring $L$ gives a sum of Hessian tests, and the two
remaining terms use the degree bound. The second inequality applies
the two pointwise bounds separately on present and missing pairs.\formalnote{%
\leanref{ConeDefs}{KuramotoCore.Round12.Cone.Cert.Valid},
\leanref{ConePhysical}{KuramotoCore.Round12.Cone.physical}.}

For the projection tests $W,F$ have degree at most seven and
$P_0=b_7(x)^{\mathsf T}T b_7(y)$. Each certificate specifies ten
linear forms $l_i(v)$, including one asserting the reverse of a
desired bound. Its coefficient identity, using $v_0=1$ and the
vanishing sine of the fourth harmonic in the mean, gives
\[
 2\alpha\,\mathbb E W-v^{\mathsf T}Tv
   =g+v^{\mathsf T}Mv+\sum_{i,j=1}^{10}\lambda_{ij}l_i(v)l_j(v).
\]
Here $g>0$, $M$ is positive semidefinite of size 15, and
$\lambda_{ij}\ge0$. Thus the ten inequalities $l_i(v)\ge0$ would
contradict \eqref{eq:global-price}.\formalnote{%
\leanref{ConeDefs}{KuramotoCore.Round12.Cone.Cert.Balanced},
\leanref{ConeBalance}{KuramotoCore.Round12.Cone.balanced_quad},
\leanref{ConeBalance}{KuramotoCore.Round12.Cone.strict_price},
\leanref{ConePhysical}{KuramotoCore.Round12.Cone.exclude}.}

At $\alpha=.6929$ the common constraints are $1\ge0$, $X\ge Y\ge0$,
$.9\le R\le1$. The first three tests append
$X\le.115$, $X+Y\le.163$, $|Z|\le.2284$ and, in turn, the reverse of
one of
\[
 X\le.048,\qquad X+.6Y+.2Z\le.0532,\qquad .6X+Y-.2Z\le.0532.
\]
The last two imply $X+Y\le.0665$. These four improved bounds serve
as inputs to the fourth test, which gives $X+Y\le.055$.
For $X\le.0275$ we have $r^2\le2(.0275)^2$. Otherwise maximize
$X^2+(.055-X)^2$ on $[.0275,.048]$, obtaining
$r^2\le.048^2+.007^2=.002353$.\formalnote{%
\leanref{ConeRootMoments}{KuramotoCore.Round12.Cone.Root.broad_support},
\leanref{ConeRootOrientation}{KuramotoCore.Round12.Cone.Root.projections6929},
\leanref{ConeRootFrame}{KuramotoCore.Round12.Cone.Root.radial6929},
\leanref{ConeRootBand}{KuramotoCore.Round12.orderNormSq_cap6929}.}

\subsection{Excluding the closed degree floor 0.6975}

Suppose now that the closed degree floor can be raised to
$\alpha=.6975$. Starting from the four bounds just proved, four
more certificates of the same type successively strengthen the
axis, the two mixed projections, and the sum. With $t=10D$ this gives
\[
\begin{aligned}
 X&\le a,\qquad X+Y\le b,\qquad
 3X+5Y-c\le Z\le c-5X-3Y,\\
 (a,b,c)&=(1-t)(.0442,.05,.24)+t(.03757,.0445,.20808).
\end{aligned}
\]
Since $0<a<b<2a$, the planar region has corners
$(0,0),(b/2,b/2),(a,0),(a,b-a)$. The two affine bounds on $Z$ are
ordered since $c>4b$. Hence $(X,Y,Z)$ is a convex combination of
eight points $p_i(t)$, each affine in $t$. Indeed, take planar
barycentric weights and split each in the same proportion between
the lower and upper bounds on $Z$.\formalnote{%
\leanref{ConeMovingProjection}{KuramotoCore.Round12.Cone.Moving.projections6975},
\leanref{Hull6975Defs}{KuramotoCore.Round12.Hull.plan6975},
\leanref{HullBridgeGeometry}{KuramotoCore.Round12.Hull.Bridge.coords}.}

For the last two tests put $u(x)=\sin(2x)$,
$e(x)=(1,\cos x,\sin x,\cos 2x,\cos 4x,\sin 4x)$ and
$m=\mathbb E e=(1,X,Y,Z,R,0)$. Use \eqref{eq:global-price}
with $W=u^2 A_0$, $A_0\ge0$, and
\[
\begin{aligned}
 P_0(x,y)={}&u(x)^2 J(x)\cdot e(y)+u(y)^2 J(y)\cdot e(x)\\
 &-2u(x)u(y)\bigl[b_5(x)^{\mathsf T}M b_5(y)-s_0\cos(2x-2y)\bigr],
\end{aligned}
\]
where $M$ is positive semidefinite of size 11 and $s_0\ge0$.
Here $A_0$ and the six components of $J$ have degree at most seven.
The force multiplier has the form $F(x)=h\sin(4x)/4+u(x)^2 H(x)$
with $H$ of degree at most seven. The term with $M$ averages to
$-2v^{\mathsf T}Mv\le0$ for $v=\mathbb E[u(x)b_5(x)]$. Since
$\mathbb E u^2=D/2$ and $\mathbb E[u(x)\cos(2x)]=0$, the cosine
term contributes $2s_0(D/2)^2$. It follows that
\begin{equation}\label{eq:global-row}
 \mathbb E[u^2 f]\le0,\qquad
 f(x)=\alpha A_0(x)-J(x)\cdot m-s_0D/2 .
\end{equation}
Reflection $x\mapsto\pi/2-x$ preserves $u^2$ and replaces
$(X,Y,Z)$ by $(Y,X,-Z)$. Thus the two tests give four functions
satisfying \eqref{eq:global-row}.\formalnote{%
\leanref{HullCoeffs}{KuramotoCore.Round12.Hull.Price.data},
\leanref{HullDefs}{KuramotoCore.Round12.Hull.Data.P},
\leanref{HullPhysical}{KuramotoCore.Round12.Hull.mean_kernel},
\leanref{HullBridgePhysical}{KuramotoCore.Round12.Hull.Bridge.safe_physical},
\leanref{HullBridgePhysical}{KuramotoCore.Round12.Hull.Bridge.safe_reflected},
\leanref{HullEndpoint6975}{KuramotoCore.Round12.Arc.validA6975},
\leanref{HullEndpoint6975}{KuramotoCore.Round12.Arc.validB6975}.}

For each of the eight points use a nonnegative combination of the
four functions, interpolating the four weights linearly between
$t=0$ and $t=1$. Let $f_{ij}$ denote combination $i$ evaluated at
moments $p_j(t)$ and $R=1-t/10$. For each $i\le j$ the three
coefficients of $f_{ij}+f_{ji}$ in the basis
$(1-t)^2,t(1-t),t^2$ are strictly positive functions of $x$.
This is $3\cdot36=108$ univariate sign checks. If $\lambda_i$ are
the convex weights above, affinity in the moments gives the combined
function at the actual moments as
$\frac12\sum_{ij}\lambda_i\lambda_j(f_{ij}+f_{ji})>0$.
Its $u^2$-weighted mean is positive since $D>0$, contradicting
\eqref{eq:global-row}.\formalnote{%
\leanref{HullBridgeVectors}{KuramotoCore.Round12.Hull.Bridge.rows_of_plane},
\leanref{Hull6975Rows}{KuramotoCore.Round12.Hull.rows6975},
\leanref{HullBridgeInterpolation}{KuramotoCore.Round12.Hull.Bridge.Rows.positive},
\leanref{HullBridgePhysical}{KuramotoCore.Round12.Hull.Bridge.exclude},
\leanref{Hull6975Orientation}{KuramotoCore.Round12.Hull.sync_closed_6975_of_projected}.}

\subsection{Checking the pointwise inequalities}

For the projection and final tests, matrix positivity follows from
integer identities
$dM=V^{\mathsf T}\operatorname{diag}(w)V$ with $d>0$ and $w_i\ge0$.
For the pointwise checks parametrize the circle by the four quarter
turns of $(1-z^2,2z)/(1+z^2)$, $0\le z\le1$. For each of the ten
unordered pairs of arcs, clear the positive denominators in $P_0$
and $P_0-K$. On a subinterval $[a,b]$ use $z=(a+bX)/(1+X)$,
$X\ge0$, and similarly for the second variable. Nonnegative
coefficients prove the sign on the box, including limiting endpoints
by continuity. Where a zero lies at a corner, the check may split a
rescaled box into triangles using $(s,sr)$ and $(sr,s)$ for
$0\le s,r\le1$, with reflections as needed.\formalnote{%
\leanref{HullPSD}{KuramotoCore.Round12.Hull.castEntries_psd},
\leanref{HullTrig}{KuramotoCore.Round12.Hull.chart},
\leanref{HullBoxes}{KuramotoCore.Round12.Hull.Box.checked},
\leanref{HullBoxes}{KuramotoCore.Round12.Hull.Radial.checked},
\leanref{ConePairs}{KuramotoCore.Round12.Cone.signs},
\leanref{HullPairs}{KuramotoCore.Round12.Hull.price_valid}.}

The four projection certificates at each floor use respectively
814 and 1,177 rectangular checks. The final two tests use 243
rectangles and 348 triangular patches.\formalnote{%
\leanref{ConeAxis6929Valid}{KuramotoCore.Round12.Cone.ConeAxis6929.valid},
\leanref{ConeUpper6929Valid}{KuramotoCore.Round12.Cone.ConeUpper6929.valid},
\leanref{ConeLower6929Valid}{KuramotoCore.Round12.Cone.ConeLower6929.valid},
\leanref{ConeSum6929Valid}{KuramotoCore.Round12.Cone.ConeSum6929.valid},
\leanref{ConeAxis6975Valid}{KuramotoCore.Round12.Cone.ConeAxis6975.valid},
\leanref{ConeUpper6975Valid}{KuramotoCore.Round12.Cone.ConeUpper6975.valid},
\leanref{ConeLower6975Valid}{KuramotoCore.Round12.Cone.ConeLower6975.valid},
\leanref{ConeSum6975Valid}{KuramotoCore.Round12.Cone.ConeSum6975.valid},
\leanref{HullEndpoint6975}{KuramotoCore.Round12.Arc.sync_closed_6975}.}
The checker separates positive and negative terms, evaluating both
at $(B,B^d)$ for an integer radix $B$. It checks that each sum of
coefficient magnitudes is less than $B$ and each first exponent is
less than $d$. Thus distinct monomials occupy distinct digits without
carries. The digit comparison uses 625 places with $d=25$ on
rectangles and 1,225 with $d=49$ on triangles. For a strict
univariate test it subtracts one from the cleared polynomial before
checking its 15 places on each subdivided arc. This completes the
proof of Proposition~\ref{prop:global-localization}.\formalnote{%
\leanref{ArcRadix}{KuramotoCore.Round12.Arc.Digits.E.check},
\leanref{ArcRadix}{KuramotoCore.Round12.Arc.Digits.E.sound},
\leanref{ConeRow}{KuramotoCore.Round12.Cone.testCircle_sound},
\leanref{Hull6985Vectors}{KuramotoCore.Round12.Hull.testCircle6985_sound}.}

\section{Sector masses and the large-deficit atlas}\label{sec:sectors}

Suppose that $(\delta(G)+1)/n\geq\mu_0$ and that a nonsynchronous
local minimum remains after localization. We have
$0<D=1-|\rho_4|<1/10$ and $|\rho_1|^2\leq .002353$.
Set $\mu=\mu_0$ and $\alpha=.6929$, so $\alpha\leq\mu\leq .6930$.
Terminating decimals in this section are exact rationals.
We will use the full degree bound to constrain the sector masses.
Once $D\geq .005$, we can exclude the resulting region using just
$\alpha$ in the final tests.\formalnote{%
\leanref{ConeRootBand}{KuramotoCore.Round12.narrowWitness_of_closed_degree},
\leanref{ExplicitCandidate}{KuramotoCore.S7Explicit.mu0_bounds},
\leanref{CurrentHardFinal}{KuramotoCore.Round12.Current.residual_of_closed},
\leanref{SectorEndpoint}{KuramotoCore.Round12.SectorTrial.critical_eq_of_sector_trials}.}

\subsection{Recording the actual counts}

The edge count between two sectors cannot exceed the product of their populations. Keeping the counts fixed as the angles vary forces the degree and torque tests to use the same populations.

Write $\mathbb E$ for the average over vertices, with independent
uniform choices for a pair. Rotate the phases so that
$\mathbb E\cos4\theta=1-D$ and $\mathbb E\sin4\theta=0$.
Assign each vertex a nearest quarter turn, writing
$\theta=k\pi/2+t\pmod{2\pi}$ with $|t|\leq\pi/4$. Either choice at
a tie is allowed. Let $p=e_k$ be the corresponding coordinate vector,
and put
\[
 m=\mathbb E p=(a,b,c,d),\qquad
 x=a-c,\quad y=b-d,\quad z=a-b+c-d .
\]
The components of $m$ sum to one. Inverting gives
\begin{equation}\label{eq:sector-inverse}
 4m=(1+2x+z,\ 1+2y-z,\ 1-2x+z,\ 1-2y-z).
\end{equation}
Reflections $\theta\mapsto j\pi/2-\theta$ preserve the alignment
and the local minimum. They allow us to make $x,y\geq0$, then
interchange $(a,c)$ with $(b,d)$ if necessary to make $c\leq d$.
Thus $c$ is a smallest mass and $z\leq x-y$.\formalnote{%
\leanref{CurrentAlignment}{KuramotoCore.Round12.Current.region_of_minimum},
\leanref{CurrentMass}{KuramotoCore.Round12.Current.total_mass},
\leanref{CurrentBootstrap}{KuramotoCore.Round12.Current.inverse_boxes},
\leanref{CurrentReflect}{KuramotoCore.Round12.Current.Feasible.abs},
\leanref{CurrentPolytope}{KuramotoCore.Round12.Current.Region.orient}.}

Let $u=\sin^2(2\theta)=\sin^2(2t)$, so $\mathbb E u=D/2$.
Since $0\leq\cos 2t\leq1$, we have $1-\cos 2t\leq u$ and
$1-\cos t\leq u/2$. Dropping $t$ changes either first-harmonic
coordinate by at most
\[
 \tfrac12|\sin 2t|+u/2\leq \tfrac1{16}+\tfrac32u .
\]
Indeed $|\sin t|(1-\cos t)\leq u/2$, and the last bound follows
by squaring $4|\sin 2t|-1$. As $|\rho_1|\leq .04851$ and
$|\mathbb E\cos 2\theta|\leq .2284$, averaging yields
\[
 0\leq x,y\leq .252,\qquad |z|\leq Z:=.2284+D/2\leq .28 .
\]
For $D\leq .005$ use $1/80+11u/2$ instead, from the square of
$20|\sin 2t|-1$. This gives $x,y\leq .075$ and $|z|\leq .234$.
The estimates allow individual vertices far from a quarter
turn.\formalnote{%
\leanref{HullMeans}{KuramotoCore.Round12.Hull.mean_u_sq},
\leanref{CurrentWide}{KuramotoCore.Round12.Current.label_caps_big},
\leanref{CurrentPolytope}{KuramotoCore.Round12.Current.Feasible.third},
\leanref{CurrentMass}{KuramotoCore.Round12.Current.label_caps}.}

\subsection{A bound on the current between sectors}

The two quantities to control are
\[
 F_0=a(\mu-a)-2cd,\qquad F_1=b(\mu-b)-2cd .
\]
The first term of $F_0$ measures the demand for neighbors outside
sector zero after allowing all possible neighbors within it. The
second term counts both orientations of the available pairs between
sectors two and three. To see how stationarity connects these
quantities we first record the averaging inequality used throughout
this section.\formalnote{%
\leanref{CurrentBootstrap}{KuramotoCore.Round12.Current.gap},
\leanref{CurrentInequality}{KuramotoCore.Round12.Current.capacity}.}

\begin{lemma}\label{lem:sector-envelope}
Let $\nu n\leq\delta(G)+1$. At a local minimum take any vertex
fields $w\geq0$, $T$ and $f$ with $f$ vector-valued, and a positive
semidefinite matrix $\Gamma$. Use primes for a second vertex and write
\begin{equation}\label{eq:sector-cost}
 \mathcal K=w+w'+\sin(\theta-\theta')(T-T')
      +\cos(\theta-\theta')\,(f-f')^{\mathsf T}\Gamma(f-f').
\end{equation}
If $P\geq0$ and $P\geq\mathcal K$ for each pair, then
$2\nu\,\mathbb E w\leq\mathbb E P$.\formalnote{%
\leanref{CurrentPhysical}{KuramotoCore.Round12.Current.lower}.}
\end{lemma}

\begin{proof}
Let $C$ be adjacency with ones on the diagonal. The closed degree
bound gives $\mathbb E[C(w+w')]\geq2\nu\,\mathbb E w$. In
$\mathbb E[C\mathcal K]$ the sine term vanishes by stationarity
and symmetry. Factoring $\Gamma$ as a Gram matrix turns the cosine
term into a sum of Hessian tests, each nonnegative. Now
$C\mathcal K\leq P$ for edges, diagonal pairs and missing edges alike.
\end{proof}

For the current estimate take $\nu=\mu$ and
$f=(\cos j\theta,\sin j\theta)_{j=1}^3$. Put $v=\sin(2\theta)(1,f)$.
The integer data include $\Lambda=10^{10}$, a scalar $h$, two
positive semidefinite matrices $\Gamma,M$ of orders six and seven,
and fields $A,H,Q,Z_0$ evaluated by trigonometric polynomials.
Here $Q$ has four components. The first three fields depend on
the sector label. Set $Z_1=\sin(2\theta)Z_0$ and use
\begin{align*}
 w&=2\Lambda p_0+2u A,\qquad
 T=2\Lambda(p_0+2p_3)+h\sin4\theta+4uH,\\
 P/2&=2\Lambda(p_0p'_0+p_2p'_3+p_3p'_2)
          +u Q\cdot p'+u'Q'\cdot p\\
 &\hspace{12mm}+\sin(4\theta)Z'_1+Z_1\sin(4\theta')-v^{\mathsf T}Mv'.
\end{align*}
The choice of the constant part of $T$ transfers the degree
constraint to the desired interface. For instance, at the quarter
centers $0$ and $\pi/2$ the sine term cancels the weight $2\Lambda$,
while at $\pi$ and $3\pi/2$ it contributes $4\Lambda$.
The finite checks below establish $w,P,P-\mathcal K\geq0$ for
all allowed offsets.\formalnote{%
\leanref{CurrentHard}{KuramotoCore.Round12.Current.hard},
\leanref{CurrentOffer}{KuramotoCore.Round12.Current.Offer.Valid},
\leanref{CurrentHardFinal}{KuramotoCore.Round12.Current.hard_valid}.}

The terms containing $Z_1$ average to zero, and the term involving
$M$ averages to $-(\mathbb E v)^{\mathsf T}M(\mathbb E v)\leq0$.
Lemma~\ref{lem:sector-envelope} therefore gives
\[
 \Lambda F_0\leq\mathbb E\big[u(Q\cdot m-\mu A)\big].
\]
Consequently a single-variable inequality, called a row below, suffices.
\begin{equation}\label{eq:sector-row}
 Q\cdot m-\mu A\leq 2\Lambda L
 \quad\text{for every labeled angle}\quad\Longrightarrow\quad F_0\leq LD .
\end{equation}
The reflection $\theta\mapsto\pi/2-\theta$ gives the same test for
$F_1$ with $(x,y,z)$ replaced by $(y,x,-z)$.\formalnote{%
\leanref{CurrentPhysical}{KuramotoCore.Round12.Current.mean_pair},
\leanref{CurrentOffer}{KuramotoCore.Round12.Current.apply_offer},
\leanref{CurrentTight}{KuramotoCore.Round12.Current.Feasible.both}.}

\paragraph{Finite checks for the current.}
The positive semidefiniteness tests in this section use identities of the form
$d_0 B=W^{\mathsf T}\operatorname{diag}(t_i)W$ with integer entries,
$d_0>0$ and $t_i\geq0$.
For angles, use eight charts
$\tan(t/2)=\pm(169/408)\xi$, $0\leq\xi\leq1$.
Clearing the positive denominators gives integer polynomials.
For the two pair inequalities symmetry leaves $2\cdot36=72$ tests.
The proofs use 119 rectangular and 140 radial terminal patches.
In local unit coordinates the latter use $(s,sq)$ or $(sq,s)$
from a corner, with the ratio $q$ restricted to a subinterval.
Map each unit parameter to $X/(1+X)$ for $X\geq0$ and clear
denominators again. Coefficientwise nonnegativity suffices, with
endpoints supplied by continuity. Lean checks the coefficients
by comparing the digits of integer encodings of the positive and
negative terms.\formalnote{%
\leanref{HullPSD}{KuramotoCore.Round12.Hull.castEntries_psd},
\leanref{CurrentChart}{KuramotoCore.Round12.Current.sector_chart},
\leanref{CurrentAllPairs}{KuramotoCore.Round12.Current.allHardP},
\leanref{CurrentAllPairs}{KuramotoCore.Round12.Current.allHardK},
\leanref{HullBoxes}{KuramotoCore.Round12.Hull.Radial.checked},
\leanref{ArcRadix}{KuramotoCore.Round12.Arc.Digits.E.sound}.}

The row is affine in $(x,y,z,\mu)$. Each column below records a
box $[0,b_1]^2\times[-b_2,b_2]$ and a valid $L$.
Checking its eight corners at both degree endpoints on eight charts
costs 128 line tests per column, plus eight tests for $w$ shared by
all columns. A line test covers the two half intervals and the
right endpoint explicitly.\formalnote{%
\leanref{CurrentLine}{KuramotoCore.Round12.Current.line_nonneg},
\leanref{CurrentBoxes}{KuramotoCore.Round12.Current.row_of_corners},
\leanref{CurrentHardRows}{KuramotoCore.Round12.Current.hard_degree},
\leanref{CurrentTight}{KuramotoCore.Round12.Current.Feasible.wide},
\leanref{CurrentTight}{KuramotoCore.Round12.Current.Feasible.near}.}
\[
\begin{array}{c|ccc|cc}
 &\multicolumn{3}{c|}{D\leq .1}&\multicolumn{2}{c}{D\leq .005}\\
 b_1&.252&.120&.090&.075&.055\\
 b_2&.280&.280&.280&.234&.234\\
 L  &.225&.140&.122&.140&.097
\end{array}
\]
To move between successive columns, decrease $\mu$ to $\alpha$ in
$F_0$. Expanding \eqref{eq:sector-inverse}, dropping the nonnegative
term $16cy$ and completing the square in $z$ gives
\[
 16F_0\geq 4\alpha-3+8\alpha x-4x^2-(4\alpha-2-8x)^2/4 .
\]
This concave quadratic exceeds $16LD_{\max}$ at both ends of
$[.120,.252]$, $[.090,.120]$ and $[.055,.075]$ for the respective
starting columns. Apply the reflected estimate to $y$ as well.
Thus $x,y\leq .09$ and $F_0,F_1\leq .122D$ throughout. For
$D\leq .005$ we also have $x,y\leq .055$ and $F_0,F_1\leq .097D$.
In this last case put $q=x+y$, $v_0=x-y+z$. Then
\begin{align*}
 16\max(F_0,F_1)&\geq 4\alpha-3+(4\alpha+2)q-3q^2\\
 &\quad+2(x-y-z)^2+|v_0|\big(2(2\alpha-1-q)-|v_0|\big).
\end{align*}
The second line is nonnegative since $q\leq .11$ and $|v_0|\leq .289$.
On $[.052,.11]$ the first line exceeds $16(.097)(.005)$ already
at both ends. Hence $x+y\leq .052$.\formalnote{%
\leanref{CurrentTight}{KuramotoCore.Round12.Current.tighten252},
\leanref{CurrentTight}{KuramotoCore.Round12.Current.tighten120},
\leanref{CurrentBootstrap}{KuramotoCore.Round12.Current.tighten},
\leanref{CurrentBootstrap}{KuramotoCore.Round12.Current.sharp_sum}.}

\subsection{From the current to five tetrahedra}

The mass constraints admit a convenient description by two triangles.
Define
\[
 X=.04942+.350D,\qquad Y=.03881+.355D .
\]
Use the following variables, choosing either line at equality.
\begin{equation}\label{eq:sector-vars}
\begin{array}{c|cccc}
 & A & T & K & s\\ \hline
 a\geq d & |a-b| & x+y-|a-b| & d-c &0\\
 d\geq a & y & x & x & 2(d-a)
\end{array}
\end{equation}
In both cases $A,s\geq0$, $0\leq K\leq T$,
$A+T=x+y\leq .18$ and $1+3A+T+s=4\max(a,b)\leq1.46$.
For instance in the first case $T-K=2(\min(a,b)-d)\geq0$.
We can now constrain $(A,T)$ irrespective of the offsets.\formalnote{%
\leanref{CurrentPolytope}{KuramotoCore.Round12.Current.Region.face},
\leanref{CurrentReduced}{KuramotoCore.Round12.Current.Region.refined}.}

\begin{lemma}\label{lem:sector-face}
With the choices in \eqref{eq:sector-vars}, $A/Y+T/X<1$.\formalnote{%
\leanref{CurrentHardFinal}{KuramotoCore.Round12.Current.residual_refined}.}
\end{lemma}

\begin{proof}
Write $F$ for the gap of the larger of $a,b$. Define
\[
 g(A,T,s)=4\alpha(1+3A+T+s)-(1+3A+T+s)^2
              -2(1-A-T)^2+2s^2 .
\]
In the first case $16cd=(1-A-T)^2-4K^2$. In the second case
$16cd=(1-A-T)^2-(2T+s)^2$. Thus in both cases
\begin{equation}\label{eq:sector-g}
 g(A,T,s)+8K^2+8Ks\leq16F\leq16(.122)D .
\end{equation}
First use the larger radii
$X_0=.04942+.451D$ and $Y_0=.03881+.389D$.
The function $g$ increases with $A,T$ in the stated range.
Indeed $4\alpha-2(1+3A+T+s)\geq-.15$ and
$4(1-A-T)\geq3.28$. If $A/Y_0+T/X_0\geq1$, scale $A,T$
down to equality, keeping $s$ fixed. On that segment
$g(A,T,s)\geq g(A,T,0)$ since $3A+T\leq1/4$.
Concavity in $(A,T)$ reduces the lower bound to the two endpoints.
Both $g(Y_0,0,0)$ and $g(0,X_0,0)$ exceed $16(.122)D$ by
substitution at $D=0,.1$ and concavity in $D$. This contradicts
\eqref{eq:sector-g}.\formalnote{%
\leanref{CurrentSimplex}{KuramotoCore.Round12.Current.simplex},
\leanref{CurrentSimplex}{KuramotoCore.Round12.Current.g_face}.}

It follows that $A/.0778+T/.0946\leq1$. We can now use an
affine choice in \eqref{eq:sector-row},
\[
 L=.090+.270A+.330K+.060s .
\]
Here are the details of the extra 128 line tests. Reflect if
necessary so the tested mass is first. In the first case the new
coordinates are $(A+(T+k)/2,(T-k)/2,A-k)$ with $k=K$ or $-K$.
For either sign, $0\leq K\leq T$ and the preceding triangle give a
tetrahedron. The two tetrahedra share $(0,0,0)$, $(.0778,0,.0778)$
and $(.0473,.0473,0)$. Their remaining vertices are
$(.0946,0,-.0946)$ and $(0,.0946,.0946)$.
In the second case the coordinates are $(A,T,A+T+s)$.
The face $s=0$ is already covered. At height $.28$ add the three
vertices over $(0,0),(.0778,0),(0,.0946)$. At all eight vertices
the row bound holds on eight charts and at both degree endpoints,
with $L$ rounded down to four decimal places. Affine interpolation
on each piece gives $F\leq LD$.\formalnote{%
\leanref{CurrentAffineRows}{KuramotoCore.Round12.Current.tested},
\leanref{CurrentAffine}{KuramotoCore.Round12.Current.Affine.Tested.center},
\leanref{CurrentAffine}{KuramotoCore.Round12.Current.Affine.Tested.outer},
\leanref{CurrentAffine}{KuramotoCore.Round12.Current.Feasible.affine}.}

Combining this estimate with the lower bound in \eqref{eq:sector-g}
gives
\[
 J=g(A,T,0)+8K^2-16D(.090+.270A+.330K)\leq0 .
\]
Indeed the second case has an additional term on the left,
$s(4\alpha-2-6A+6T-.96D)+s^2\geq0$, since $A=y\leq .09$.
Along the segment from zero to $(A,T,K)$, $J$ is nondecreasing.
The $A,T$ partial derivatives exceed $.528$, the $K$ derivative is
at least $-.528$ and $K\leq T$. It therefore suffices to show $J>0$
when $A/Y+T/X=1$.\formalnote{%
\leanref{CurrentReduced}{KuramotoCore.Round12.Current.Region.central},
\leanref{CurrentReduced}{KuramotoCore.Round12.Current.Region.side},
\leanref{CurrentShrink}{KuramotoCore.Round12.Current.J_mono}.}

On this face write $(A,T,K)=(pY,(q+r)X,rX)$ with
$p,q,r\geq0$, $p+q+r=1$. For fixed weights $J$ is concave in $D$.
In particular the positive quadratic coefficient $8(.350r)^2$
is absorbed by $-16(.330)(.350r)$.
At zero the previous face bound applies. At $D=.1$ homogenize
to degree two using $p+q+r=1$ and subtract
$.0214(r-.285p-.62q)^2$. All six coefficients are positive,
the smallest being $.0000387656$ on $qr$. This proves strict
positivity on the face and gives the result.\formalnote{%
\leanref{CurrentQuadratic}{KuramotoCore.Round12.Current.edge_tenth},
\leanref{CurrentQuadratic}{KuramotoCore.Round12.Current.edge_pos},
\leanref{CurrentShrink}{KuramotoCore.Round12.Current.shrink}.}
\end{proof}

In $(x,y,z)$ coordinates define
\begin{align*}
 B&=(0,0,0), & H_1&=(0,Y,-Y), & H_2&=(Y,0,Y),\\
 M&=(X/2,X/2,0), & E&=(X,0,-X), & P&=(0,0,-Z),\\
 U&=(0,Y,-Z), & V&=(X,0,-Z).
\end{align*}
We denote a convex hull by listing its vertices. When $a\geq d$,
the point lies in $BH_iME$, using $i=2$ if $a\geq b$ and $i=1$
otherwise. The weights at $H_i,M,E$ are respectively $A/Y$,
$(T-K)/X$ and $K/X$, with the remainder at $B$. When $d\geq a$
we have $x/X+y/Y<1$ and $-Z\leq z\leq-x-y$. Start at
$(x,y,-x-y)$ in $BH_1E$ and transfer weight successively from
$B$ to $P$, $H_1$ to $U$ and $E$ to $V$, stopping at the prescribed
$z$. These moves keep $x,y$ fixed and can reach $-Z$. The three
possible stopping stages yield $BH_1EP$, $H_1EPU$ and $EPUV$.
This proves the five-tetrahedron cover.\formalnote{%
\leanref{SectorCells}{KuramotoCore.Round12.SectorTrial.central_cells},
\leanref{SectorCover}{KuramotoCore.Round12.SectorTrial.side_cells},
\leanref{SectorCover}{KuramotoCore.Round12.SectorTrial.cells_of_refined}.}

\subsection{A trial whose score can be averaged}

We must still exclude a local minimum for every distribution of
offsets with the allowed masses. The useful weight is
$h=\sin^2(2\theta)/4$, with $\mathbb E h=D/8$. Its positive mean
will convert strict pointwise inequalities into a contradiction.
A \emph{profile} specifies fields $A,T,J,L,f,v$ on labeled angles,
with $J$ four-dimensional, together with fixed matrices
$\Gamma,Q,\mathbf P$, a four-vector $\mathbf a$ and a scalar $\lambda$.
We reuse the notation of Lemma~\ref{lem:sector-envelope}, now with
\begin{align*}
 w&=hA+\tfrac{\lambda}{8}\mathbf a\cdot p,\\
 P&=hJ\cdot p'+h'J'\cdot p-2v^{\mathsf T}Qv'
       +hh'(L+L')+\tfrac{\lambda}{8}p^{\mathsf T}\mathbf Pp'.
\end{align*}
Require $\Gamma\succeq0$, $w\geq0$, $P\geq0$, $P\geq\mathcal K$,
and $(\mathbb E v)^{\mathsf T}Q(\mathbb E v)\geq0$. The last
condition only needs to hold under the alignment constraint.
Define the score at a labeled angle by
\begin{equation}\label{eq:sector-score}
 \mathcal S
 =D\big(\alpha A-J\cdot m-\tfrac D8 L\big)
  +\lambda\big(\alpha\mathbf a\cdot m-\tfrac12 m^{\mathsf T}\mathbf Pm\big).
\end{equation}
These definitions separate the data used in the pair tests from
the quantities that survive averaging.\formalnote{%
\leanref{SectorTrial}{KuramotoCore.Round12.SectorTrial.density_average},
\leanref{SectorTrial}{KuramotoCore.Round12.SectorTrial.Trial.Valid},
\leanref{SectorProfile}{KuramotoCore.Round12.SectorTrial.Profile.score}.}

\begin{lemma}\label{lem:sector-mixture}
At a local minimum as above, $\mathbb E[h\mathcal S]\leq0$.
Consequently no nonnegative combination of valid profiles can have
strictly positive combined score at every labeled angle.\formalnote{%
\leanref{SectorTrial}{KuramotoCore.Round12.SectorTrial.joint_mean},
\leanref{SectorTrial}{KuramotoCore.Round12.SectorTrial.score_nonpos},
\leanref{SectorMixture}{KuramotoCore.Round12.SectorTrial.mixture_exclude}.}
\end{lemma}

\begin{proof}
Apply Lemma~\ref{lem:sector-envelope} with $\nu=\alpha$ and divide
by two. Independence gives
\[
 \alpha\big(\mathbb E[hA]+\tfrac{\lambda}{8}\mathbf a\cdot m\big)
 \leq \mathbb E[hJ]\cdot m+\tfrac D8\mathbb E[hL]
       +\tfrac{\lambda}{16}m^{\mathsf T}\mathbf Pm ,
\]
after dropping the nonpositive term involving $Q$. Multiply by
$D$ and use $\mathbb E h=D/8$ in the constant terms to obtain the
first assertion. For the second, the coefficients of the combination
may depend on $(m,D)$ but are the same at every vertex. A strictly
positive combined score would have positive $h$-weighted average,
since $h\geq0$ and $\mathbb E h>0$.
\end{proof}

\subsection{The angular part of the certificate}

For each of the eight signed half sectors let $\ell$ denote its
index, let $C=\cos t$, $S=\sin t$, and put $\epsilon=1$ for
$S\geq0$ and $-1$ otherwise. Use
\[
 r=\frac{|S|}{1+C},\qquad
 \zeta=\frac{3|S|}{C+2|S|}=\frac{6r}{1-r^2+4r}.
\]
Then $0\leq\zeta\leq1$ since $|S|\leq C$, and $h=(SC)^2$.
For each $\ell$ a table contains four rows of seven integers.
Interpolate these rows using the cubic Bernstein weights
$\binom3j\zeta^j(1-\zeta)^{3-j}$, $0\leq j\leq3$, to get
$(A,T_0,J_0,J_1,J_2,J_3,L)$. Take
$T=\Gamma_{00}SC+hT_0+\lambda\mathbf b_k/8$ with $\mathbf b$
a fixed four-vector. The two vector fields, written in blocks,
are\formalnote{%
\leanref{SectorBernstein}{KuramotoCore.Round12.SectorTrial.Arg.unit},
\leanref{SectorChart}{KuramotoCore.Round12.SectorTrial.Arg.parameter},
\leanref{SectorData}{KuramotoCore.Round12.SectorTrial.Sheet.profile},
\leanref{RaysForm}{KuramotoCore.Round12.Rays.Raw.sheet}.}
\begin{align*}
 f&=\big((p_1,p_2,p_3),\ SCp,\ S^2p,\ \epsilon hp\big)\in\mathbb R^{15},\\
 v&=\big(\tfrac14\sin(4\theta)p,\ he_\ell,\ \epsilon\zeta hp\big)
       \in\mathbb R^{16}.
\end{align*}
Here $e_\ell$ has eight components. The first four coordinates of
$\mathbb E v$ sum to zero, so the certificate eliminates the fourth
coordinate as minus the sum of the first three. It checks two Gram
identities of order 15, for $\Gamma$ and for $Q$ restricted to this
subspace. It also checks symmetry of $Q,\mathbf P$ and
nonnegativity of $\lambda,\mathbf a$ and the first column of each
table. This proves the matrix and weight conditions.\formalnote{%
\leanref{SectorSubspace}{KuramotoCore.Round12.SectorTrial.profile_subspace},
\leanref{RaysRestriction}{KuramotoCore.Round12.Rays.project_psd},
\leanref{RaysPhysical}{KuramotoCore.Round12.Rays.rational_tests},
\leanref{SectorData}{KuramotoCore.Round12.SectorTrial.Sheet.valid}.}

For $P$ and $P-\mathcal K$ substitute
$C=(1-r^2)/(1+r^2)$ and $S=2\epsilon r/(1+r^2)$.
The tests cover $[0,20711/50000]^2$ in $(r,r')$, slightly larger
than required. For each expression Lean verifies its polynomial
form after multiplying by $8\cdot10^8 B(r)B(r')$, where
$B(r)=(1+r^2)^9(1-r^2+4r)^3>0$.
The two signs on each of 36 unordered chart pairs give 72 tests
per profile.\formalnote{%
\leanref{SectorChart}{KuramotoCore.Round12.SectorTrial.Arg.range},
\leanref{RaysPressure}{KuramotoCore.Round12.Rays.ev_form},
\leanref{RaysChecklist}{KuramotoCore.Round12.Rays.checked_of_pass},
\leanref{SectorPair}{KuramotoCore.Round12.SectorTrial.Sheet.tests_of_rational}.}

The sign checker bounds the degree by 24 in each variable.
It uses separate arrays of positive and negative contributions,
each packed into $25^2$ digits of radix $2^{240}$. To understand
the test, homogenize each variable to degree 24 and substitute
$(20711u,50000(u+v))$ for its numerator and denominator,
where $u,v\geq0$. Coefficientwise dominance of the positive
array now proves the sign on the whole square. Where the test is
too weak, the certificate bisects one coordinate. In homogeneous
coordinates the children substitute $(u,2v+u)$ and $(2u+v,v)$.
Their ratios $u/(u+v)$ after substitution cover the two halves.
During rescaling the checker rounds positive contributions down
and negative contributions up. Bounds checked on the packed digits
prevent interference between adjacent coefficients. Induction up
the subdivision tree therefore proves the sign on the closed
square.\formalnote{%
\leanref{RaySignCore}{KuramotoCore.Round12.RaySign.check},
\leanref{RaySignWalk}{KuramotoCore.Round12.RaySign.walk_good},
\leanref{RaySignSound}{KuramotoCore.Round12.RaySign.sound}.}

\subsection{Interpolation in the masses and the deficit}

Split each $BH_iME$ along the point $R=(.0247,.0247,0)$ of $BM$
and $BH_1EP$ along $S=(.04568,0,-.04568)$ of $BE$.
These splits are valid for all $D\geq0$. The table lists the
resulting eight tetrahedra and the 24 closed intervals used with
them. Consecutive breakpoints specify one interval. The degree pairs
in the last column refer to the mass and endpoint weights,
respectively, in the same order as the intervals.\formalnote{%
\leanref{SectorEight}{KuramotoCore.Round12.SectorTrial.eight_of_cells},
\leanref{SectorAssembly}{KuramotoCore.Round12.SectorTrial.atlas},
\leanref{RayRowAtlas}{KuramotoCore.Round12.Rays.covers_atlas}.
Each interval has one module of the form \texttt{RayCellNNRows}.
For the two ends of the numbering see
\leanref{RayCell00Rows}{KuramotoCore.Round12.Rays.Cell00.covers} and
\leanref{RayCell23Rows}{KuramotoCore.Round12.Rays.Cell23.covers}.}
\begin{center}
\small
\begin{tabular}{@{}clll@{}}
\toprule
Index & Vertices & Breakpoints for $1000D$ & Degrees\\
\midrule
0 & $BH_1RE$ & $5,15,40,70,100$ & $(3,4),(3,4),(3,4),(3,4)$\\
1 & $RH_1ME$ & $5,15,40,100$ & $(3,4),(3,4),(3,3)$\\
2 & $BH_2RE$ & $5,9,15,40,100$ & $(3,4),(3,4),(3,4),(4,4)$\\
3 & $RH_2ME$ & $5,15,40,100$ & $(3,3),(3,4),(3,3)$\\
4 & $BH_1SP$ & $5,12,40,100$ & $(3,4),(3,4),(4,5)$\\
5 & $SH_1EP$ & $5,12,40,100$ & $(3,4),(3,3),(4,5)$\\
6 & $H_1EPU$ & $5,40,100$ & $(3,3),(3,3)$\\
7 & $EPUV$   & $5,40,100$ & $(3,3),(3,3)$\\
\bottomrule
\end{tabular}
\end{center}

Fix one interval and one tetrahedron. Let $w$ be the four
barycentric weights of the point at its own $D$, and $v$ the two
weights expressing $D$ between the interval endpoints. Each vertex
is affine in $D$, as is its mass vector by \eqref{eq:sector-inverse}.
Thus the eight endpoint data $(m_i^*,D_i)$, indexed by a vertex
and an endpoint, recover $(m,D)$ with weights $\beta_i=w_jv_e$
for $i=(j,e)$. Use one valid profile per index, with these very
weights in Lemma~\ref{lem:sector-mixture}.\formalnote{%
\leanref{SectorAssembly}{KuramotoCore.Round12.SectorTrial.affine_atlas},
\leanref{SectorCoverage}{KuramotoCore.Round12.SectorTrial.tetra_of_grid},
\leanref{RayRowCost}{KuramotoCore.Round12.Rays.RowCheck.unit}.}

Fix a half sector and one of its four Bernstein rows. With the
subscript $i$ denoting the profile, form
\[
 C_{ijk}=D_k\big(\alpha A_i-J_i\cdot m_j^*-\tfrac18 D_j L_i\big)
  +\lambda_i\big(\alpha\mathbf a_i\cdot m_j^*
    -\tfrac12(m_j^*)^{\mathsf T}\mathbf P_i m_k^*\big).
\]
The mixed score for this row is exactly
$\sum_{ijk}\beta_i\beta_j\beta_k C_{ijk}$, by expanding
\eqref{eq:sector-score} and using $\sum_i\beta_i=1$.
The Bernstein weights are common to all profiles, so strict
positivity of these $8\cdot4$ row polynomials suffices for every
angle.\formalnote{%
\leanref{SectorScores}{KuramotoCore.Round12.SectorTrial.score_identity},
\leanref{SectorGrid}{KuramotoCore.Round12.SectorTrial.mix_grid},
\leanref{SectorBernstein}{KuramotoCore.Round12.SectorTrial.covers_of_rows}.}

The row polynomial has bidegree $(3,3)$ in $(w,v)$. To reach a
listed degree $(3+i,3+j)$, multiply by
$(\sum w)^i(\sum v)^j=1$ and collect equal monomials. Strictly
positive coefficients suffice, including on the boundary since
some $w$ and some $v$ component are positive. Equivalently, sum
over independent permutations of the mass and endpoint indices.
Repeated labels give each ordered assignment in its class the
same multiplicity. This is why the test can succeed even with
some negative $C_{ijk}$.\formalnote{%
\leanref{SectorProduct}{KuramotoCore.Round12.SectorTrial.product_test},
\leanref{RayRowClasses}{KuramotoCore.Round12.Rays.RowCheck.sym_pos}.}

For precision, the integer check scales each $C_{ijk}$ by
$(4\cdot10^8)^2\,10^4\,10^8$ and subtracts one \emph{before}
grouping. Thus nonnegative adjusted sums imply strict positivity
in every nonempty class. If $n_i$ counts mass label $i$ and $b$
counts upper endpoints, the digit index is
$n_1+5n_2+25n_3+101b$. This records both multisets uniquely at
the listed degrees. The adjusted entries have absolute value at most
$2^{200}$ and there are at most $4^4 2^5$ ordered assignments.
Adding $2^{239}$ to each grouped coefficient therefore puts it in
a single radix-$2^{240}$ digit. Its top bit tests the desired
sign.\formalnote{%
\leanref{RayRowCost}{KuramotoCore.Round12.Rays.RowCheck.term_cast},
\leanref{RayRowMark}{KuramotoCore.Round12.Rays.RowCheck.key_eq},
\leanref{RayRowSize}{KuramotoCore.Round12.Rays.RowCheck.term_bound},
\leanref{RayRowBins}{KuramotoCore.Round12.Rays.RowCheck.test_sym},
\leanref{RayRowWord}{KuramotoCore.Round12.Rays.RowCheck.zword_nonneg}.}

Across the 24 pieces there are 192 profiles and hence 13,824
angular sign tests. The Lean subdivision trees contain 129,933
terminal nodes. A piece of bidegree $(d,e)$ has
$\binom{d+3}{3}(e+1)$ nonempty classes per row. The table gives
2,535 classes summed over pieces for a fixed row, or 81,120
grouped inequalities over all 32 rows. These counts refer to the
Lean certificates.\formalnote{%
\leanref{RaysCertified}{KuramotoCore.Round12.Rays.eight_profiles},
\leanref{RayRowPackedCover}{KuramotoCore.Round12.Rays.RowCheck.packed_covers}.
Tree sizes count \texttt{.leaf} constructors in the
\texttt{RayCellNNChecks} modules used by the 24 profile proofs,
for example \leanref{RayCell00Profiles}{KuramotoCore.Round12.Rays.Cell00.profiles}.}

\begin{proposition}\label{prop:large-atlas}
The eight regions admit strictly positive mixed scores throughout
$.005\leq D\leq .1$. Thus a residual nonsynchronous minimum in
this range is impossible.\formalnote{%
\leanref{RayRowAtlas}{KuramotoCore.Round12.Rays.covers_atlas},
\leanref{SectorMixture}{KuramotoCore.Round12.SectorTrial.Represents.excludes},
\leanref{SectorAssembly}{KuramotoCore.Round12.SectorTrial.critical_eq_of_atlas}.}
\end{proposition}

\begin{proof}
The row checks give the required mixtures on each closed interval.
Join at the listed breakpoints and apply
Lemma~\ref{lem:sector-mixture} to the actual labels of the minimum.
\end{proof}

For the remaining branch we retain the full degree bound $\mu_0$,
the aligned phases with their labels and the sharper current estimates
for $0<D\leq .005$. Both branches include the common endpoint.\formalnote{%
\leanref{SmallArcReduction}{KuramotoCore.Round12.SmallArc.critical_eq_of_twelve}.}

\section{Small deficits and the singular direction}\label{sec:small}

Suppose a residual configuration has $0<D=1-|\rho_4|\leq .005$.
The test below gives a positive margin proportional to the square of
an angular moment. It can therefore detect a contradiction even as
$D$ tends to zero. One difficulty remains after factoring out the
angular radius. At a particular mass vector the quadratic term for a
pair of adjacent sectors vanishes along one direction. We retain an
exact square to handle this direction.\formalnote{%
\leanref{SmallArcPayment}{KuramotoCore.Round12.SmallArc.Trial.debit_bound},
\leanref{SmallJetStar}{KuramotoCore.Round12.SmallArc.Jet.starLead_eq}.}

\subsection{A cover adapted to the critical mass}

The four masses have fixed sum, so three coordinates suffice. Each vertex of a tetrahedron supplies a different test. We evaluate all four at the actual masses because the inequalities are nonlinear.

Keep $m_i$ normalized to sum to one. For the trial calculations assign
each graph vertex mass $N/n$, so that the sector masses become
$M_i=Nm_i$. Write
\[
 d_*=(1+q_*)/2,\qquad N=3+d_*,\qquad L=1+2d_*=\mu_0N.
\]
As before, all terminating decimals are exact. We have
$3.8252\leq N\leq3.8253$. In the coordinates $(x,y,z)$ of
\eqref{eq:sector-inverse}, the point $S_*=(\sigma,0,-\sigma)$ with
$\sigma=(1-d_*)/N$ gives $M_*=(1,1,d_*,1)$.\formalnote{%
\leanref{S7CriticalDual}{KuramotoCore.QuarterKernel.criticalD},
\leanref{SmallArcCells}{KuramotoCore.Round12.SmallArc.N_bounds},
\leanref{SmallArcIntegral}{KuramotoCore.Round12.SmallArc.mu_scale},
\leanref{SmallArcReduction}{KuramotoCore.Round12.SmallArc.star_mass}.}

Here is the tighter enclosure used for this range. Put
$v=x+y$, $A=|x-y+z|/2$, $T=v-A$ and $s=-z-v$. Using the bounds
$F_0,F_1\leq .097D$ of Section~\ref{sec:sectors}, we obtain
\begin{equation}\label{eq:small-caps}
 \begin{cases}
 v/.049+s/.255<1 &\text{if }z\leq-v,\\
 A/.0403+T/.0513<1 &\text{if }z\geq-v.
 \end{cases}
\end{equation}
To see this, homogenize the two current bounds using
\[
 \mathcal H(p)=4(.6929)p(p+u)-(p+u)^2-2(p-v)^2+2b^2-16(.097)(.005)p^2 .
\]
For $z\leq -v$ take $(u,b)=(x+3y+s,2x+s)$ from the bound on $F_1$.
For $z\geq-v$ take $(u,b)=(3A+T,0)$. Indeed
$u=\max(2x+z,2y-z)$ in the second case,
and we may discard the nonnegative term $2(x-y-z)^2$ in the
corresponding bound after multiplying it by $16$. In both cases
$\mathcal H(1)\leq0$, $0\leq u\leq .35$,
$0\leq v\leq .052$, and for $p\geq1$,
\[
 p\mathcal H(1)-\mathcal H(p)=(p-1)(.23616p-u^2-2v^2+2b^2)\geq0.
\]
For $p$ equal to the proposed left side of \eqref{eq:small-caps},
$\mathcal H(p)>0$ unless all summands of $p$ vanish. In the second case
$10^8\mathcal H(p)$ in $(A/.0403,T/.0513)$ has coefficients
$46145,627562,72801$ in descending order. In the first case, writing
$(X,Y,Z)=(x/.049,y/.049,s/.255)$, the sole negative term is
$-4110680YZ$, absorbed by $4685420Y^2+2562300Z^2$.
The $X^2$ coefficient is $965340$ and both remaining products have
positive coefficients. This proves the two bounds.\formalnote{%
\leanref{CurrentBootstrap}{KuramotoCore.Round12.Current.gap_floor},
\leanref{SmallArcCone}{KuramotoCore.Round12.SmallArc.enclosures_of_small}.}

Write $B=(0,0,0)$, $E(t)=(t,0,-t)$, $H(t)=(0,t,-t)$. With
$r_0=5(1-d_*)/6+2/75$ set
\[
 h_0=.896r_0/N,\quad l_0=1.14r_0/N,\quad
 j_0=.188/N,\quad b_0=.98/N .
\]
These numbers dominate $.0403,.0513,.049,.255$, respectively.
Put $Y_*=(l_0/2,l_0/2,0)$, $P_*=(h_0,0,h_0)$,
$U_*=(Y_*+S_*)/2$ and $V_*=(P_*+S_*)/2$.
In the first case the three weights $y/j_0,s/b_0,x/j_0$ on
$H(j_0),(0,0,-b_0),E(j_0)$ leave a nonnegative balance at $B$.
In the second put $K=(x-y-z)/2$. We have $0\leq K\leq T$, since
$z\leq x-y$ and $T-K$ is either $2y$ or $v+z$.
Use weights $A/h_0,(T-K)/l_0,K/l_0$ on the first three vertices
below and the balance at $B$. The sign of $x-y+z$ selects the row,
with $P_*$ used for the positive sign.\formalnote{%
\leanref{SmallArcCells}{KuramotoCore.Round12.SmallArc.cells},
\leanref{SmallArcGeometry}{KuramotoCore.Round12.SmallArc.in_nodes}.}
\begin{center}
\begin{tabular}{@{}lll@{}}
\toprule
Initial tetrahedron & Subdivision points & Final cells\\
\midrule
$H(j_0),(0,0,-b_0),E(j_0),B$ & $S_*$ & $00,01$\\
$H(h_0),Y_*,E(l_0),B$ & $S_*,U_*$ & $10,11,12,13$\\
$P_*,Y_*,E(l_0),B$ & $S_*,U_*,V_*$ & $21,23,24,25,26,27$\\
\bottomrule
\end{tabular}
\end{center}
Each cut splits every current tetrahedron containing the indicated
edge. First cut $BE$ at $S_*$, possible since $0<\sigma<.046$,
then use the listed midpoints in order. Affine conversion to masses
gives $M=\sum_v t_v C_v$ for the four rescaled corners $C_v$ of one
cell, with $t_v\geq0$ and $\sum_v t_v=1$.\formalnote{%
\leanref{SmallArcCells}{KuramotoCore.Round12.SmallArc.rho_bounds},
\leanref{SmallArcGeometry}{KuramotoCore.Round12.SmallArc.nodes},
\leanref{SmallArcReduction}{KuramotoCore.Round12.SmallArc.small_weights}.}

\subsection{A trial at one corner}

All integrals below use mass $N/n$ per vertex and product mass on
ordered pairs. For a point $X$ in sector $i$ with offset $t$ set
$U=\cos t$, $\xi=\sin t$ and
\[
 \zeta=\xi/U,\quad h=|\zeta|,
 \quad \omega=U\xi^2,\quad \nu=\frac{1}{U(1+U)},\quad
 \phi=\zeta\left(2U+\frac{1}{1+U}\right).
\]
The identities $8U\omega=1-\cos4t$, $\omega\phi=\xi-\sin(4t)/4$
and $\omega\nu=1-U$ explain the choice of $\omega$. With
$S_i=\int_i\xi$, $T_i=\int_i(1-U)$, the alignment and $U\geq .7071$
give\formalnote{%
\leanref{SmallArcMoments}{KuramotoCore.Round12.SmallArc.points_of_sectors},
\leanref{SmallArcMoments}{KuramotoCore.Round12.SmallArc.Aligned.loss_le}.}
\begin{equation}\label{eq:small-mom}
 \begin{aligned}
 &\int U\omega=ND/8\leq v_0=.002391,\qquad
 0<V=\int\omega\leq .003382,\\
 &\sum_i S_i=\int\omega\phi,\qquad \sum_i T_i\leq .83V .
 \end{aligned}
\end{equation}

A trial uses four vectors $k_i$ in the plane and a diagonal bilinear
form with nonnegative weights summing to two. Write $P_i$ for the
unit coordinate vectors at angles $i\pi/2$ in the ordinary plane,
$W_i=P_i\cdot P_i$ in the weighted product, and $e_i=P_{i+1}-P_i$.
Take indices modulo four. Define
\[
 a_i=2+|k_i|^2,\qquad g_i^+=e_i\cdot k_i,\qquad
 g_i^-=e_{i-1}\cdot k_i,\qquad G_i=g_i^++g_{i+1}^- .
\]
The trial specifies two functions $R,\ell$ of the sector, sign and
$h$. Suppressing $X$ in their arguments, put
\[
 \begin{aligned}
 b&=(\ell-R)/2,& p&=g_i^++g_i^-+(R+\ell)/2,\\
 Q&=a_i+W_{i+1}\zeta^2+b\zeta,&
 I&=2W_i\zeta-b-2P_i\cdot k_i,\\
 r&=P_i+\zeta k_i,& T&=k_i-\zeta P_i .
 \end{aligned}
\]
Here $T$ is a planar vector and $T_i$ is a scalar moment.
Use the two components of $f=U^2r$ in the Hessian, price $p\omega\geq0$
in the degree bound, and multiplier
$J=2\zeta-\xi^2 I+\zeta|f-P_i|^2$ in stationarity. Denoting values at
a second point $X'$ of label $j$ by primes, the resulting pair kernel
is\formalnote{%
\leanref{SmallArcTrial}{KuramotoCore.Round12.SmallArc.Trial.field},
\leanref{SmallArcSolo}{KuramotoCore.Round12.SmallArc.Trial.force_eq},
\leanref{SmallArcPhysical}{KuramotoCore.Round12.SmallArc.Trial.valid_field},
\leanref{SmallArcOverlay}{KuramotoCore.Round12.SmallArc.Field.raw}.}
\[
 K=p\omega+p'\omega'+\cos(\theta-\theta')|f-f'|^2+
                      \sin(\theta-\theta')(J-J').
\]

We expand first on the ideal adjacency $A^0_{ij}=\mathbf 1_{j\ne i+2}$.
The point of $J$ is that for $d_f=f-P_i=U\xi T$,
\[
 U|d_f|^2+\xi J=\omega Q,\qquad
 \xi|d_f|^2-UJ=\omega I-2\xi .
\]
Indeed substitute $J$ and use $Q+\zeta I=2(1+\zeta^2)+|T|^2$.
The mixed terms simplify by $\xi d_f=\omega T$ and
$Ud_f=\xi k_i-\omega r$.\formalnote{%
\leanref{SmallArcSolo}{KuramotoCore.Round12.SmallArc.Trial.cancel_Q},
\leanref{SmallArcSolo}{KuramotoCore.Round12.SmallArc.Trial.cancel_I},
\leanref{SmallArcSolo}{KuramotoCore.Round12.SmallArc.Trial.x_disp},
\leanref{SmallArcSolo}{KuramotoCore.Round12.SmallArc.Trial.u_disp}.}

To separate the sector sums, let $\mathsf H$ be
symmetric with diagonal $a_i$, adjacent entries $-G_i$ on $(i,i+1)$
and opposite entries zero. In the order $i,i+1,i+2,i-1$ set
\[
 \begin{aligned}
 c&=(Q+p,R,0,\ell),\\
 v&=(I+2k_i\cdot r,\ -Q-2e_i\cdot r-2k_{i+1}\cdot T,\ 0,\\
   &\qquad\qquad Q-2e_{i-1}\cdot r+2k_{i-1}\cdot T).
 \end{aligned}
\]
For the terms with a factor $\omega\omega'$ put
\[
 D_0(X,X')=
 \begin{cases}
 -\nu Q'-r\cdot r'-T\cdot T' & j=i,\\
 -I\nu'+2e_i\cdot(\nu'T+\nu T')+2(T\cdot r'-r\cdot T') & j=i+1,\\
 0 & j=i+2,\\
 I\nu' & j=i-1 .
 \end{cases}
\]
Then $A^0_{ij}K$ is the sum of
$\omega c_j+\omega\omega'D_0(X,X')+\omega\xi'v_j-\xi\xi'\mathsf H_{ij}$
and its transpose. To verify, expand $|P_i-P_j+d_f-d'_f|^2$ using
the preceding identities. Within a sector the mixed displacement
term gives $-2[(Ud_f)\cdot(U'd'_f)+(\xi d_f)\cdot(\xi'd'_f)]$.
Across $i,i+1$, the cosine and sine factors are respectively
$\xi U'-U\xi'$ and $-UU'-\xi\xi'$. The terms involving only one
offset reduce to $\omega R$ and $\omega'\ell'$, and replacing
$1-U$ by $\omega\nu$ gives the two directed remainders above.
Thus with $C(M)=c\cdot M-Lp$ and $Z=\int\omega v$,
\begin{equation}\label{eq:small-ideal}
 \begin{aligned}
 &\tfrac12\iint [A^0_{ij}K-\mu_0(p\omega+p'\omega')]\\
 &\qquad=\int\omega C(M)+\iint\omega\omega'D_0
                     +S\cdot Z-S^\top\mathsf H S .
 \end{aligned}
\end{equation}
The last two products are ordinary four-dimensional ones.\formalnote{%
\leanref{SmallArcIdeal}{KuramotoCore.Round12.SmallArc.Trial.ideal_raw},
\leanref{SmallArcBody}{KuramotoCore.Round12.SmallArc.Trial.ideal_total}.}

\subsection{Current constraints and the two pair inequalities}

For a sector $a$ and interface $(e,e+1)$ use the gap
$F_{ae}=M_eM_{e+1}-M_a(L-M_a)/2$. To add it to
\eqref{eq:small-ideal}, take a second degree price
$l_i=\mathbf 1_{i=a}/2$ and a sector multiplier $b_i$ with
$b_i-b_{i+1}=l_i+l_{i+1}-\mathbf 1_{i=e}$. Such a multiplier exists
because the four jumps sum to zero. Its kernel
$K_{ae}=l_i+l_j+\sin(\theta-\theta')(b_i-b_j)$ equals
\[
 (l_i+l_{i+1})(1-\cos(t-t'))+\mathbf 1_{i=e}\cos(t-t')
\]
on $(i,i+1)$. It is nonnegative there and within sectors. On opposite
pairs $K_{ae}\leq2$ since the sum of any two consecutive jumps has
absolute value at most one.\formalnote{%
\leanref{SmallArcStatic}{KuramotoCore.Round12.SmallArc.bias_jump},
\leanref{SmallArcStatic}{KuramotoCore.Round12.SmallArc.static_pos},
\leanref{SmallArcStatic}{KuramotoCore.Round12.SmallArc.static_opp}.}

Choose nonnegative functions $\eta_{ae}(X)$ with $\sum_{ae}\eta_{ae}\leq11$.
Add $\sum_{ae}\lambda_{ae}K_{ae}$ to $K$, with
$\lambda_{ae}=\int\omega\eta_{ae}$. The corresponding contribution to
the ideal half-integral, including its degree subtraction, is
\[
 \begin{gathered}
 \sum_{ae}\lambda_{ae}\left(F_{ae}+
           (\mathcal L_a+\mathcal L_{a-1})/2-\mathcal L_e\right),\\
 \mathcal L_i=M_iT_{i+1}+M_{i+1}T_i-T_iT_{i+1}-S_iS_{i+1}.
 \end{gathered}
\]
Indeed $\mathcal L_i$ integrates $1-\cos(t-t')$ across the full
interface. Denote the coefficient of $T_j$ in the linear part of
$(\mathcal L_a+\mathcal L_{a-1})/2-\mathcal L_e$ by $X_{ae,j}(M)$.
Choose a bound $H_j(X)\geq\sum_{ae}\eta_{ae}(X)X_{ae,j}(M)$.
The linear part after summation is at most
$\iint\omega\omega'H_j(X)\nu'$. By $|S_iS_{i+1}|\leq |S|^2/2$ and
\eqref{eq:small-mom}, the remaining error is at most
\[
 11V\bigl(|S|^2+(.83V)^2/4\bigr)
   \leq .04|S|^2+.0065V^2 .
\]
These bounds retain the linear losses even when a sector contains
very few vertices away from its axis.\formalnote{%
\leanref{SmallArcOverlay}{KuramotoCore.Round12.SmallArc.avg_extra},
\leanref{SmallArcFlow}{KuramotoCore.Round12.SmallArc.flow_bound},
\leanref{SmallArcPrices}{KuramotoCore.Round12.SmallArc.flow_total}.}

To absorb the $S$ terms, each trial supplies a symmetric matrix $\Pi$,
a vector $q$ and a scalar $\gamma$ satisfying, with $s_0=\sum_i S_i$,
\begin{equation}\label{eq:small-schur}
 S\cdot Z-S^\top\mathsf H S+.04|S|^2
 \ \leq\ Z^\top\Pi Z/4+s_0 q\cdot Z-\gamma s_0^2 .
\end{equation}
The certificate gives a rational symmetric matrix $R_*$ such that
$\mathsf H-.04\,\mathrm{Id}-R_*$ has diagonal at least $3\epsilon$
and off-diagonal entries of absolute value at most $\epsilon\geq0$.
It is positive semidefinite by $2|S_iS_j|\leq S_i^2+S_j^2$.
Replacing $\mathsf H-.04\,\mathrm{Id}$ by $R_*$ leaves the difference
between right and left as three squares
$\sum_{k=1}^3 w_k(u_k\cdot S+v_k\cdot Z/2)^2$.
Lean checks the three coefficient matrices and $w_k\geq0$ after
clearing denominators.\formalnote{%
\leanref{SmallSchurBand}{KuramotoCore.Round12.SmallArc.schur_ready},
\leanref{SmallSchurFactor}{KuramotoCore.Round12.SmallArc.SchurData.estimate},
\leanref{SmallSchurStar}{KuramotoCore.Round12.SmallArc.goodStar}.}

By $s_0=\int\omega\phi$, twice the right side of
\eqref{eq:small-schur} equals $\iint\omega\omega'\mathcal Q$ for
\[
 \mathcal Q=v^\top\Pi v'/2+\phi\,q\cdot v'+\phi'\,q\cdot v
                -2\gamma\phi\phi' .
\]
Write $J_0(X,X')=D_0(X,X')+H_j(X)\nu'$ and use nonnegative functions
$B_1,E_1$ and numbers $\beta_1,\beta_2\geq0$. Put
$b^{(1)}=(1,-1,0,-1)$, $b^{(2)}=(0,1,0,-1)$ and define
\[
 \begin{aligned}
 \mathcal P={}&\frac{\omega B_1+\omega' B_1'}{3.8253}
           +\omega\omega'\frac{E_1U'+UE_1'}{v_0}\\
 &-\omega\omega'\left(J_0(X,X')+J_0(X',X)+\mathcal Q+
                 \sum_{k=1}^2\beta_k b^{(k)}_i b^{(k)}_j\right).
 \end{aligned}
\]
The first line integrates to at most $2\int\omega(B_1+E_1)$ by
\eqref{eq:small-mom}. Each mode in the last sum integrates against
$\omega\omega'$ to a nonnegative square times its weight.\formalnote{%
\leanref{SmallArcCorrection}{KuramotoCore.Round12.SmallArc.Trial.correction_bound},
\leanref{SmallArcPayment}{KuramotoCore.Round12.SmallArc.Trial.payment_bound}.}

\begin{lemma}\label{lem:small-pair}
Let $\varepsilon_{ij}=2A^0_{ij}-1$. Suppose the trial above satisfies
the following two inequalities for every pair of sector points,
\begin{equation}\label{eq:small-pair}
 \mathcal P\geq .035\omega\omega',\qquad
 \mathcal P+\varepsilon_{ij} K\geq .035\omega\omega'+.079(1-A^0_{ij}).
\end{equation}
At any local minimum with $\delta(G)+1\geq\mu_0 n$ in this range,
\begin{equation}\label{eq:small-debit}
 .011 V^2\leq \int\omega\,\mathcal C(M),\qquad
 \mathcal C(M)=C(M)+B_1+E_1+\sum_{ae}\eta_{ae}F_{ae}.
\end{equation}
\end{lemma}
\begin{proof}
Let $\widetilde K=K+\sum_{ae}\lambda_{ae}K_{ae}$.
The added term is nonnegative on the ideal adjacency, and at most
$22V\leq .079$ off it. Thus \eqref{eq:small-pair} gives
\[
 \max(\widetilde K,0)\leq A^0_{ij}\widetilde K+\mathcal P-.035\omega\omega' .
\]
The first bound covers pairs with unchanged adjacency. The second
covers both removing an ideal edge and adding an opposite edge.
After the degree subtraction the left side has
nonnegative integral by Lemma~\ref{lem:sector-envelope}.
Integrate the right side and divide by two. Substituting
\eqref{eq:small-ideal}, the current estimates and \eqref{eq:small-schur}
cancels the directed terms and leaves
$0\leq\int\omega\mathcal C(M)+(.0065-.035/2)V^2$, as claimed.\formalnote{%
\leanref{SmallArcOverlay}{KuramotoCore.Round12.SmallArc.clip_le},
\leanref{SmallArcPhysical}{KuramotoCore.Round12.SmallArc.physical_le},
\leanref{SmallArcPayment}{KuramotoCore.Round12.SmallArc.Trial.debit_bound}.}
\end{proof}

\subsection{Interpolating the trials}

Each cell has four trials, one for each corner $C_v$, and four
positive scales $\alpha_v$. The quantity we interpolate is the
inequality \eqref{eq:small-debit}, evaluated each time at the
\emph{actual} mass vector. It suffices to prove pointwise that
\begin{equation}\label{eq:small-mix}
 \sum_v t_v\alpha_v\mathcal C_v(M)\leq0 .
\end{equation}
Indeed, multiplying by $\omega$ and integrating gives
$.011 V^2\sum_v t_v\alpha_v\leq0$, contradicting $V>0$.\formalnote{%
\leanref{SmallArcMix}{KuramotoCore.Round12.SmallArc.exclude_blend}.}

For each of eight signed labels the variable is
$\tau=5h/(1+4h)\in[0,1]$. The functions $R,\ell$ are Bernstein
polynomials of degree four in $\tau$. The function $B_1$ is $h$ times
such a polynomial whose first control is zero. The function $E_1$ is
a quartic in $\tau$, multiplied by $h$ on the designated sectors.
The four allowed rates, in order $(0,2),(1,2),(1,1),(3,2)$,
are $\eta_0,\eta_1,A_1/M_1,A_3/M_3$, with the first two affine in
$\tau$ and $A_1,A_3$ constant for the signed label. Control values
certify nonnegativity and the rate budget. Bounds for $1/M_a$ and
$X_{ae,j}(M)/M_a$ reduce after multiplication by $M_a>0$ to affine
inequalities, so checking the corners suffices to construct the
bounds $H_j$ throughout the cell.\formalnote{%
\leanref{SmallModel}{KuramotoCore.Round12.SmallArc.Model.trial},
\leanref{SmallModelSane}{KuramotoCore.Round12.SmallArc.Model.sane},
\leanref{SmallModelCaps}{KuramotoCore.Round12.SmallArc.Bounds.blend_holds},
\leanref{SmallModelFinance}{KuramotoCore.Round12.SmallArc.Curve.rates_valid}.}

The last two rates contribute exactly
$\sum_{a\in\{1,3\}}A_a(M_2-(L-M_a)/2)$, which is affine in $M$.
The first two multiply quadratic gaps. Define $P_v(M',M'')$ from
$\alpha_v\mathcal C_v$ by evaluating all affine terms at $M''$ and
replacing each remaining gap by
$M'_2M''_3-M'_a(L-M''_a)/2$. By affinity in each argument,
\eqref{eq:small-mix} has left side
$\sum_{v,u,j}t_vt_ut_j P_v(C_u,C_j)$. For every sorted triple we
therefore check that the sum over all six permutations, with
multiplicity, is nonpositive.\formalnote{%
\leanref{SmallArcRule}{KuramotoCore.Round12.SmallArc.Rule.cross_diag},
\leanref{SmallArcRule}{KuramotoCore.Round12.SmallArc.Rule.avg_cross},
\leanref{SmallArcRule}{KuramotoCore.Round12.SmallArc.exclude_cubic}.}

After multiplication by $(1+4h)^4$, each sum is a homogeneous sextic
in $(u,h)=(1-h,h)$. Indeed a Bernstein control of index $k$ contributes
$\binom4k(5h)^ku^{4-k}$ before the extra factors of degree at most two,
and we homogenize using $u+h=1$. Lean bounds all seven coefficients
from above on a grid of spacing $10^{-24}$. If the resulting signs
do not suffice, the substitutions $(u,h)\mapsto(2u+h,h)$ and
$(u,h)\mapsto(h,2u+h)$ cover the two halves of the positive quadrant.
The depth limit is ten. There are $12\cdot8=96$ rows of
$\binom63=20$ sorted triples, hence $1,920$ sextics.\formalnote{%
\leanref{SmallArcSoloCheck}{KuramotoCore.Round12.SmallArc.Scalar.solo_eq},
\leanref{SmallArcCubicCheck}{KuramotoCore.Round12.SmallArc.Scalar.test_sound},
\leanref{SmallArcSextic}{KuramotoCore.Round12.SmallArc.Sextic.upper_sound},
\leanref{SmallArcScalarGate}{KuramotoCore.Round12.SmallArc.Scalar.cubic_of_rows},
\leanref{SmallArcRow00}{KuramotoCore.Round12.SmallArc.cubic00}.}

\subsection{Two exact cancellations at the critical corner}

The first cancellation concerns the constant coefficient of the
sextic when all three corners equal $M_*$. Return to $w_*=W(q_*)$
and the polynomials $f,e$ of Section~\ref{sec:lower}. Write $w=w_*$
and evaluate their $w$-slopes at $(q_*,w_*)$. Set
$A=-(f_w+e_w)/(f_w-e_w)$, $\lambda=2/(A+1)$ and
\[
 K_0=2\left(d_*-\frac{1-d_*}{w}\right),\quad K_1=(1-d_*)w,\quad
 K_c=2d_*-K_1 .
\]
The critical trial uses axis weights $\lambda(A,1)$ and
\[
 (k_0,k_1,k_2,k_3)=
 \bigl((0,K_0),(-K_c,-K_1),(0,-6/5),(K_c,-K_1)\bigr).
\]
Then $G_0=G_3=\lambda g$ where $g=K_0+AK_c-K_1>0$.
For either sign its endpoint controls obey
\begin{equation}\label{eq:small-special}
 R_0(0)=\ell_0(0)=G_0/w,\qquad
 \ell_1(0)=R_3(0)=G_0w .
\end{equation}
These values are algebraic inputs.\formalnote{%
\leanref{QuarterS7Dual}{KuramotoCore.QuarterKernel.root_dual_positive},
\leanref{S7CriticalDual}{KuramotoCore.QuarterKernel.critical_probe_positive},
\leanref{SmallModelAxes}{KuramotoCore.Round12.SmallArc.aCoeff},
\leanref{SmallModelReady}{KuramotoCore.Round12.SmallArc.pack_star},
\leanref{SmallArcScalarZero}{KuramotoCore.Round12.SmallArc.Scalar.scaled_starG}.}

At $M_*$ the four gaps vanish. On labels $0,1,3$ both $B_1$ and $E_1$
vanish at $h=0$. Dividing the three remaining values of $C$ by
$\lambda$ and substituting \eqref{eq:small-special} gives
\[
 \begin{aligned}
 c_0&=A+1+K_0^2-4d_*K_0+2(1-d_*)g/w,\\
 c_1=c_3&=A+1+AK_c^2+K_1^2-4d_*AK_c+(1-d_*)gw .
 \end{aligned}
\]
Substituting $f_w=4-4q_*^2(1+w)$ and $e_w=-2(1+q_*)^2w$
gives $c_0=0$ after clearing denominators. To see why the
second also vanishes, expand
\[
 \begin{aligned}
 w^2c_0+2c_1&=(A+1)(w^2+2)-w^2K_0^2-2K_1^2-2AK_c^2\\
             &=\tfrac12\bigl[(f+e)+A(f-e)\bigr]=0
 \end{aligned}
\]
using the simultaneous zero from the lower bound. This proves the
exact substitution of zero for the constant coefficient in these
cases. Sector $2$ uses the ordinary interval test.\formalnote{%
\leanref{QuarterS7Response}{KuramotoCore.QuarterKernel.s7_budget_identities},
\leanref{S7CriticalDual}{KuramotoCore.QuarterKernel.critical_coefficient_zero},
\leanref{S7CriticalDual}{KuramotoCore.QuarterKernel.critical_coefficient_one},
\leanref{SmallArcScalarGate}{KuramotoCore.Round12.SmallArc.Scalar.trio_origin}.}

The second cancellation is a statement about \eqref{eq:small-pair}.
For each signed label put $a=|\xi|/(1+U)=\kappa y$ with
$\kappa=.41422$. Then $0\leq y\leq1$ and
\[
 p_0=1-a^2,\qquad q_0=1+a^2,\qquad g_0=p_0+8a,\qquad
 U=p_0/q_0,\quad h=2a/p_0,\quad \tau=10a/g_0 .
\]
Divide each residual (left minus right) by $(UU')^3$, then multiply
by $p_0^4q_0g_0^4$ at each point. These factors are positive and
equal one at the origin. Expanding into products of univariate
functions gives a polynomial of degree at most 20 in each of $y,y'$.
Use $(y,y')=(r,rs)$ and $(rs,r)$ on the unit square in $r,s$.
The degrees now are at most $(40,20)$. For the second inequality on
opposite sectors use $(y,y')$ directly.\formalnote{%
\leanref{SmallArcNodeChart}{KuramotoCore.Round12.SmallArc.coord_bounds},
\leanref{SmallArcNodeChart}{KuramotoCore.Round12.SmallArc.coord_spot},
\leanref{SmallArcPairGate}{KuramotoCore.Round12.SmallArc.Model.paid_of_pairs},
\leanref{SmallSignClear}{KuramotoCore.Round12.SmallSign.total_pos},
\leanref{SmallSignFastGrid}{KuramotoCore.Round12.SmallSign.Fast.coeffs_eval}.}

For fixed $s$ the first residual is $O(r^4)$ because
$\omega=O(r^2)$ and $B_1=O(r^2)$. For the second on equal sectors
the trial difference and the sine factor are $O(r)$, as is the
multiplier difference. On adjacent sectors the term linear in
$\zeta-\zeta'$ from $|P_i-P_j|^2=2$ cancels that from $J-J'$.
Thus the second residual is $O(r^2)$ on all nonopposite sectors.
The formal argument factors the specified power of $r$ with a
continuous remainder. Taking right limits then identifies the
vanishing polynomial coefficients independently of interval bounds.\formalnote{%
\leanref{SmallJetTrim}{KuramotoCore.Round12.SmallArc.Jet.lower_order},
\leanref{SmallJetTrim}{KuramotoCore.Round12.SmallArc.Jet.upper_order},
\leanref{SmallSignFastLeading}{KuramotoCore.Round12.SmallSign.Fast.ordinary_trim}.}

In the critical trial take $i=0$ and $j=1$ or $3$ with opposite
offset signs. In the chart $(r,rs)$ write the leading slopes of
$\zeta,\zeta'$ as $u=\pm2\kappa$ and $v=-us$. Put $d_P=P_0-P_j$
and let $\chi$ be $1$ for $j=1$, $-1$ for $j=3$. Expanding the
kernel to second order gives the coefficient of $r^2$ as
\[
 u^2p(0)+v^2p'(0)+\chi\left[
 u^2I(0)-v^2I'(0)+2(u-v)d_P\cdot(uk_0-vk_j)\right] .
\]
In fact $f=P_i+\zeta k_i+O(r^2)$ and
$J=2\zeta-\zeta^2 I(0)+O(r^3)$, and the clearing factors preserve
the quadratic coefficient. For $j=1$ the diagonal coefficients
simplify to $R_0(0),\ell_1(0)$, for $j=3$ to $\ell_0(0),R_3(0)$.
The mixed term in either case is $2G_0uv$. By
\eqref{eq:small-special} the result is the exact square\formalnote{%
\leanref{SmallJetStar}{KuramotoCore.Round12.SmallArc.Jet.starLead_eq},
\leanref{SmallJetTrim}{KuramotoCore.Round12.SmallArc.Jet.critical_order},
\leanref{SmallSignFastLeading}{KuramotoCore.Round12.SmallSign.Fast.critical_trim}.}
\begin{equation}\label{eq:small-square}
 \frac{G_0}{w}u^2+2G_0uv+G_0wv^2
       =(2\kappa)^2G_0w\,(s-1/w)^2 .
\end{equation}

The zero lies inside the slope interval. Bounding the three
coefficients independently would lose the equality at this zero.
Instead put $m_\circ=.71516529$, $\epsilon=3\cdot10^{-8}$, so that
$|1/w-m_\circ|\leq\epsilon$. For $0\leq a_\circ\leq(2\kappa)^2G_0w$ the
right side of \eqref{eq:small-square} dominates both zero and
\[
 a_\circ\bigl(.999(s-m_\circ)^2-1000\epsilon^2\bigr).
\]
This follows by bounding the cross term in
$((s-m_\circ)-(1/w-m_\circ))^2$ by Young's inequality. The checker encloses
all radial rows of order at least three and tests the same remainder
with either lower bound for the quadratic row. Different leaves can
use different bounds.\formalnote{%
\leanref{SmallModelRoot}{KuramotoCore.Round12.SmallArc.iwCoeff},
\leanref{SmallSignSquare}{KuramotoCore.Round12.SmallSign.minor_le},
\leanref{SmallSignFastSound}{KuramotoCore.Round12.SmallSign.Fast.critical}.}

\subsection{Finite verification and the endpoint}

The pair checker converts coefficient enclosures at scale $10^{24}$
to outward bounds at scale $2^{90}$. It keeps positive and negative
contributions separately, packing the 21 univariate coefficients in
radix $2^{400}$. Bounds on sums of coefficients exclude carries.
Products of the two factors give coefficient lower bounds at scale
$2^{180}$. Each chart is homogenized in complementary coordinates
$(r,1-r),(s,1-s)$ and bisected along either axis. At each leaf the
checker requires all lower coefficients to be nonnegative for one
admissible bound. Each split covers its parent, including the common
boundary.\formalnote{%
\leanref{SmallSignFastDefs}{KuramotoCore.Round12.SmallSign.Fast.Blk.mul},
\leanref{SmallSignFastWitness}{KuramotoCore.Round12.SmallSign.Fast.witness},
\leanref{SmallSignFastGrid}{KuramotoCore.Round12.SmallSign.Fast.coeffs_le},
\leanref{SmallSignWalk}{KuramotoCore.Round12.SmallSign.walk_two_good},
\leanref{SmallSignFastSound}{KuramotoCore.Round12.SmallSign.Fast.regular}.}

The $48$ corner trials each have $\binom92=36$ unordered pairs of
signed labels, including repetitions. Of the $1,728$ pairs, $384$
use a single chart for the second test, $1,320$ use two ordinary
charts and $24$ use the square on one of the two charts. Including
two charts per first test gives $6,528$ trees with $12,155$ leaves.
These counts can be read from the ticket declarations by counting
the three alternatives and their leaf constructors. The Lean kernel
checks the tickets in groups of two and combines them with the scalar
rows and the trial bounds for each cell.\formalnote{%
\leanref{SmallSignFastTicket}{KuramotoCore.Round12.SmallSign.Fast.run_pair},
\leanref{SmallSignFastPairs00K2A}{KuramotoCore.Round12.SmallSign.Fast.signed00_2_1},
\leanref{SmallSignFastAtlas00}{KuramotoCore.Round12.SmallSign.Fast.atlas00},
\leanref{SmallJetFastBridge}{KuramotoCore.Round12.SmallArc.Jet.Accelerated.exclusion},
\leanref{SmallSeal00}{KuramotoCore.Round12.SmallArc.excludes00}.}

Consequently \eqref{eq:small-mix} and Lemma~\ref{lem:small-pair}
exclude all twelve cells. This is the assertion
\texttt{all\_excluded}. Together with the eight large-deficit regions,
including the shared boundary $D=.005$, it leaves no residual
configuration. In particular $\delta(G)\geq\mu_0(n-1)$ implies
$\delta(G)+1>\mu_0 n$ since $\mu_0<1$, so the upper bound includes
the endpoint. The theorem \texttt{critical\_eq\_of\_twelve} combines
these exclusions with the lower bound of Section~\ref{sec:lower}.
We conclude part~(a) of Theorem~\ref{thm:main}\formalnote{%
\leanref{SmallAllExcluded}{KuramotoCore.Round12.SmallArc.all_excluded},
\leanref{RayRowAtlas}{KuramotoCore.Round12.Rays.covers_atlas},
\leanref{ClosedCriticalDensity}{KuramotoCore.Round12.closed_endpoint_iff},
\leanref{SmallArcReduction}{KuramotoCore.Round12.SmallArc.critical_eq_of_twelve},
\leanref{Round12Exact}{criticalConnectivity_eq}.}
\[
 \boxed{\displaystyle \mu_c=\mu_0=\frac{4+2q_*}{7+q_*}} .
\]

\clearpage
\part{Almost-everywhere synchronization}\label{part:dynamics}
\section{The flow and convergence on the real lift}\label{sec:analysis}

Throughout Part~\ref{part:dynamics} write $V=E_G$ for the energy
in \eqref{eq:energy} and $b=b(G)$ for the closed degree fraction.
Dissipation controls the integral of the squared speed. To control path length on the real lift we use the gradient inequality. The limiting-secant theorem supplies the direction of approach needed in Section~\ref{sec:comparison}. Section~\ref{sec:inputs} states both results.

Write $\bar\theta=n^{-1}\sum_i\theta_i$ and
$P\theta=\theta-\bar\theta\one$ for the orthogonal projection onto
$H=\one^\perp\subset\R^n$. We use the Euclidean metric on $H$.
Let $f=V|_H$ for the periodic lift of the energy, and put
\[
 F_i(x)=\sum_{j\sim i}\sin(x_j-x_i),\qquad x\in H .
\]
The contributions of an edge to the two endpoint velocities cancel,
so $F(x)\in H$. Differentiating the finite sum for $f$ gives
$Df(x)h=-\ip{F(x)}h$ for $h\in H$. Thus $f$ is real analytic with
$F=-\nabla f$. The Jacobian $J(x)=DF(x)$ is symmetric by equality of
mixed derivatives. Differentiating this symmetry in any direction $e$
shows that $DJ(x)[e]$ is also symmetric.

\paragraph{Existence, uniqueness and null sets.}
Each velocity component is bounded by $n$, and the $1$-Lipschitz
bound for sine gives $\norm{F(x)-F(y)}_\infty\le 2n\norm{x-y}_\infty$.
Hence $F$ is bounded and globally Lipschitz in the Euclidean norm,
with bounds $M$ and $L$, respectively. On any interval $[-T,T]$ the
ball of radius $MT$ about the initial point gives a Picard--Lindel\"of
existence box. Uniqueness on overlaps gives a solution $\Phi_t(x)$
for all real $t$, smooth in time, with
$\Phi_s(\Phi_t(x))=\Phi_{s+t}(x)$. Applying Gr\"onwall's inequality
to the field $-F$ gives
\[
 \norm{\Phi_{-t}(x)-\Phi_{-t}(y)}\le e^{Lt}\norm{x-y}\qquad(t\ge0).
\]
For a null set $A\subset H$, the preimage $\Phi_t^{-1}(A)$ is the
image $\Phi_{-t}(A)$ and is null. Indeed a Lipschitz map preserves
sets of zero $(n-1)$-dimensional Hausdorff measure, which are exactly
the Lebesgue null sets in $H$.

In the original coordinates, the unique forward solution starting at
$\theta$ is $\Phi_t(P\theta)+\bar\theta\one$, since a common shift
preserves all phase differences. A null exceptional set in $H$ pulls
back under $P$ to a null set in $\R^n$ by the product decomposition
$\R^n=H\oplus\R\one$. Restricting to a fundamental cube gives the
corresponding almost-everywhere statement on $\T^n$.

\begin{proposition}\label{prop:convergence}
For every initial point in $H$, the trajectory converges in $H$ to a
critical point of $f$. The graph need not be connected.
\end{proposition}
\begin{proof}
Let $X(t)=\Phi_t(x)$ and $g=\nabla f$. Although $H$ is unbounded,
the compact set $Q=P([0,2\pi]^n)$ contains a representative $y$ of
each $z\in H$ with $f(y)=f(z)$ and $g(y)=g(z)$. Reduce each coordinate
of $z$ modulo $2\pi$ into $[0,2\pi)$ and apply $P$. Each pairwise
difference changes by an integer multiple of $2\pi$. We use these
representatives only for pointwise estimates.

The identity $(f\circ X)'=-\norm{\dot X}^2$ and the lower bound
$\min_Q f$ give a limit $\ell=\lim_{t\to\infty}f(X(t))$.
We claim that some $0<\eta<1$ satisfies
\begin{equation}\label{eq:uniform-gradient}
 y\in Q,\quad 0<d=f(y)-\ell<\eta
 \quad\Longrightarrow\quad
 \eta d^{1-\eta}\le\norm{g(y)} .
\end{equation}
At a critical point $p$ of level $\ell$, the \L{}ojasiewicz gradient
inequality (Theorem~0.2 in~\cite{Haraux}) gives
$c|f(y)-f(p)|^{1-a}\le\norm{g(y)}$ near $p$, with $0<a<1$ and $c>0$.
Take $\eta=\min(a,c)$ there. At a regular point of this level choose
a neighbourhood on which $\norm g$ exceeds some $\eta\in(0,1)$.
Off the level choose a neighbourhood on which $|f-\ell|>\eta$.
These choices give local versions of~\eqref{eq:uniform-gradient}.
Decreasing $\eta$ preserves the estimate because $0<d<1$.
Take the minimum over a finite subcover of $Q$.

Set $W(t)=f(X(t))-\ell$. For all sufficiently late $s$ and all $u\ge s$,
\begin{equation}\label{eq:tail}
 \norm{X(u)-X(s)}
 \le \frac{W(s)^\eta-W(u)^\eta}{\eta^2}.
\end{equation}
Indeed, choose $s$ with $W(s)<\eta$. Wherever $W(t)>0$ for $t\ge s$,
applying~\eqref{eq:uniform-gradient} to a representative of $X(t)$ gives
\[
 \frac{d}{dt}\frac{W(s)^\eta-W(t)^\eta}{\eta^2}
 =\frac{\norm{\dot X(t)}^2}{\eta W(t)^{1-\eta}}
 \ge \norm{\dot X(t)} .
\]
If $W(t)=0$, monotonicity and nonnegativity make $W$ identically
zero from $t$ onward. The comparison function then has right derivative
zero, and the dissipation identity gives $\dot X(t)=0$. Thus the
mean-value bound with right derivatives yields~\eqref{eq:tail} even
across a first zero of $W$.

Since $W(s)\to0$, the trajectory is Cauchy in $H$. Summing
\eqref{eq:tail} over partitions also bounds the length after time $s$
by $W(s)^\eta/\eta^2$. The limit $p$ of $X$
satisfies $F(p)=0$, for otherwise
$\frac{d}{dt}\ip{X(t)}{F(p)}\to\norm{F(p)}^2>0$, contradicting
convergence.
\end{proof}

\begin{corollary}\label{cor:secants}
If $X(t)\to p$ and $X(0)\ne p$, the secants
$(X(t)-p)/\norm{X(t)-p}$ converge to a unit vector in $H$.
\end{corollary}
\begin{proof}
Translate by $p$ and write $z(t)=X(t)-p$ and $f_p(y)=f(p+y)$.
Then $f_p$ is analytic, $\nabla f_p(y)=\nabla f(p+y)$,
$\nabla f_p(0)=0$, and $\dot z=-\nabla f_p(z)$. By uniqueness in both
time directions, a trajectory meeting any critical point in finite time
would be constant. Thus $s(t)=\int_0^t\norm{\dot z(u)}\,du$ is strictly
increasing, with a finite endpoint by \eqref{eq:tail}.
Apply Theorem~7.1 of Kurdyka, Mostowski and Parusi\'nski~\cite{KMP}
to the ascending gradient trajectory of $f(p)-f_p$ parametrized by $s$.
Its radial projection has finite length and therefore converges
on the unit sphere. This limit is unchanged by the time parametrization.
\end{proof}

\section{Comparing converging trajectories}\label{sec:comparison}

We compare two trajectories to show that the closure of the allowed initial states meets each line parallel to a chosen direction at most once. Fubini's theorem then gives measure zero.

Let $F=-\nabla f$ on a Euclidean space, with $f$ analytic. Write
$J=DF$. For a fixed symmetric operator $R$ define $L_R(d)=\ip{Rd}d$.

\begin{lemma}\label{lem:chord}
Suppose $L_R(u)>0$ for some $u$ and a convex set $B$ and a real
number $c$ satisfy
\begin{equation}\label{eq:shift}
 z\in B,\quad L_R(d)>0\quad\Longrightarrow\quad
 \ip{Rd}{J(z)d}\ge cL_R(d).
\end{equation}
For fixed $p$, the initial points of trajectories staying in $B$
for all forward time and satisfying $e^{-ct}(X(t)-p)\to0$ form
a null set.
\end{lemma}
\begin{proof}
Take two such trajectories $X,Y$ and set $d=X-Y$. At each time
apply the scalar mean value theorem along the chord from $Y$ to $X$
to $z\mapsto\ip{Rd}{F(z)}$, keeping $d$ fixed. Some point $z$
on the chord satisfies
\[
 \tfrac12\frac{d}{dt}L_R(d)=\ip{Rd}{F(X)-F(Y)}=\ip{Rd}{J(z)d}.
\]
Consequently $e^{-2ct}L_R(d)$ is nondecreasing whenever positive.
If positive initially it cannot reach zero or tend to zero, whereas
$e^{-ct}d\to0$. Hence $L_R(x-y)\le0$ for all pairs of initial
points in the set. This inequality extends to its closure $A$.
Every line parallel to $u$ meets $A$ at most once. By Tonelli,
integrating $\mathbf 1_A(x+tu)$ over $x$ and $0\le t\le1$
gives zero by the line sections, and gives the measure of $A$
by translation invariance in the other order.
\end{proof}

\paragraph{A shifted Jacobian.}
At a point $p$ choose $c$ outside the spectrum of $J(p)$ and below a
Rayleigh quotient of $J(p)$. Set $R=J(p)-cI$. Then $L_R$ takes
a positive value and
\[
 \ip{Rd}{J(p)d}-cL_R(d)=\norm{Rd}^2>0 \quad(d\ne0).
\]
Compactness of the unit sphere gives \eqref{eq:shift} on a ball
about $p$. This works for either sign of $c$.

\begin{lemma}\label{lem:ordinary}
If $D^2 f(p)$ has a negative direction, some open ball about $p$
has a null set of initial points staying in it for all forward time.
\end{lemma}
\begin{proof}
Choose $c>0$ in the preceding construction. Every trajectory in the
ball satisfies the weighted convergence condition of Lemma~\ref{lem:chord}.
\end{proof}

\begin{lemma}\label{lem:cone}
Suppose $F(0)=0$, $A=J(0)\preceq0$ and $K=\ker A\ne0$.
Assume that for each nonzero $e\in K$ there is $h\in K$ with
\begin{equation}\label{eq:criterion}
 D^3 f(0)[e,h,h]<0.
\end{equation}
If every nonconstant trajectory tending to zero has a limiting
unit secant, and finite-time preimages of null sets are null,
then the basin of zero is null.
\end{lemma}
\begin{proof}
The constant trajectory contributes just one point. Write $e$ for
the limiting unit secant of any other trajectory $X$.

\paragraph{Directions outside the kernel.}
In this case $\ip{e}{Ae}<0$ by symmetry and semidefiniteness.
Linearization and convergence of the secants give
\[
 \frac{\ip{X(t)}{F(X(t))}}{\norm{X(t)}^2}\longrightarrow\ip{e}{Ae}.
\]
With $a=-\ip e{Ae}/4$, the function $e^{4at}\norm{X(t)}^2$
is eventually nonincreasing. In particular $e^{at}X(t)\to0$.
For each $a>0$ we may choose $-a<c<-a/2$ outside the spectrum of
$A$. A nonzero kernel vector has Rayleigh quotient zero. The shifted
Jacobian argument and Lemma~\ref{lem:chord} give a null trapped set
that contains the sufficiently late tails of all trajectories with
$e^{lt}X(t)\to0$ for any $l>-c$. These open intervals $(-c,\infty)$
cover the positive rates. Select a countable subcover and take
preimages at integer times. This proves nullity for all these directions.

\paragraph{Directions in the kernel.}
Fix a unit $e\in K$. Set $B=DJ(0)[e]$, and let $P_K$ denote orthogonal
projection onto $K$. By \eqref{eq:criterion} the symmetric operator
$C=P_KBP_K$ has a positive Rayleigh quotient.
Choose $\varepsilon>0$ below that quotient and outside the spectrum
of $C$. Put $R=C-\varepsilon I$, so $L_R$ takes a positive value.
As $AC=0$, for all $d$,
\[
 \ip{Rd}{Ad}=-\varepsilon\ip d{Ad}\ge0 .
\]
Equality implies $d\in K$, hence $Rd\in K$. For such $d\ne0$
with $L_R(d)\ge0$,
\[
 \ip{Rd}{Bd}=\ip{Rd}{Cd}
       =\norm{Rd}^2+\varepsilon L_R(d)>0 .
\]
Thus on the compact set $\{\norm d=1,\ L_R(d)\ge0\}$ at least one of
$\ip{Rd}{Ad}$ and $\ip{Rd}{Bd}$ is strictly positive.
By continuity the disjunction
\[
 \ip{Rd}{J(x)d}>0 \quad\text{or}\quad
 \ip{Rd}{DJ(z)[w]d}>0
\]
holds uniformly for $x,z$ near zero and $w$ near $e$, independently.
By homogeneity it holds for all nonzero $d$ with $L_R(d)\ge0$.
For small nonzero $x$ with $w=x/\norm x$ close to $e$, apply the
scalar mean value theorem to $s\mapsto\ip{Rd}{J(sw)d}$ between
$0$ and $\norm x$. If the first alternative fails, the derivative
at the intermediate point is positive, and the value at zero is
nonnegative. This gives \eqref{eq:shift} with $c=0$ on a convex set
\[
 \{x:\norm x<r,\ \alpha\norm x<\ip x e\}
\]
for $r>0$ small and $0<\alpha<1$ sufficiently close to one.
Lemma~\ref{lem:chord} applies. The corresponding open caps cover the
unit directions in $K$. Choose a countable subcover. Every relevant
trajectory stays in one chosen set after some integer time, so
countably many null preimages suffice.
\end{proof}

The quantifier in \eqref{eq:criterion} allows the test vector $h$
to depend on the limiting direction $e$. The next section exploits
this freedom on the original vertex set.

\section{Squares with arbitrary splitting of the corners}\label{sec:square}
Call a phase a square if $\cos(4(\theta_i-\theta_j))=1$ for all
$i,j$. Thus the phases lie on a rotated square modulo $2\pi$.
Call an equilibrium flat if its Hessian is positive semidefinite.
Thus the flat squares satisfy the first two variation tests of
Lemma~\ref{lem:necessary} with $D=0$.

The direction of negative curvature in Section~\ref{sec:comparison} may depend on the direction of approach. We must test relative motion even within one corner if its induced graph is disconnected.

\paragraph{Relation to O'Keeffe's square saddles.}
For $b>0.7$, O'Keeffe~\cite[Section~III and Appendix~B]{OKdynamics}
proves that each occupied corner of a nonsynchronous flat square
induces a connected subgraph. The Hessian then has three neutral
directions after common rotation is removed. To see their role, let
$s_j$ shift corner $j$ rigidly, $d_j=s_{j+1}-s_j$ with indices modulo
four, and $m$ count edges across each adjacent pair of corners.
The four counts agree by torque balance. Since $\sum_j d_j=0$,
O'Keeffe's identity~\cite[eqs.~(6)--(8)]{OKdynamics} reads
\[
 V(\theta+s)-V(\theta)
 =m\sum_{j=0}^3\sin d_j
 =4m\sin\frac{d_0+d_1}{2}\sin\frac{d_1+d_2}{2}\sin\frac{d_0+d_2}{2}.
\]
Here $s$ takes the value $s_j$ at every vertex of corner $j$.
The leading term is a product of three coordinates.
O'Keeffe analyzes the resulting three-dimensional center flow
by a directional blow-up, then lifts nullity along stable fibers
\cite[Proposition~2 and Appendices~C--E]{OKdynamics}.

The identity for rigid shifts survives splitting. What fails at
$b\le0.7$, as noted in~\cite[Section~VI]{OKdynamics}, is the guarantee
that these shifts span the kernel. A component of a corner may now
move independently of the others. We test the mixed third variation
in \emph{every} kernel direction and compare trajectories in $H$
itself. The number of components plays no role in the estimate.

\begin{proposition}\label{prop:square}
On every connected graph the union of the basins of nonsynchronous
square equilibria has Lebesgue measure zero.
\end{proposition}
\begin{proof}
Work on $H$ first. Squares in $H$ form a countable set. Each
difference is an integer multiple of $\pi/2$, and these finitely many
integers determine the point since its mean is zero.
Lemma~\ref{lem:ordinary} and integer-time pullbacks handle each square
with a negative curvature direction. Subtracting the mean of a test
vector leaves the Hessian unchanged, so it suffices to treat flat squares.

Fix a nonsynchronous flat square $\theta$. Orient each edge once,
write $\Delta v=v_i-v_j$ along that edge, and let $c=\cos\Delta\theta$.
The Hessian is $Q(v)=\sum_{\{i,j\}}c(\Delta v)^2$. For the two vectors
$X_i=\cos\theta_i$, $Y_i=\sin\theta_i$,
the calculation in \eqref{eq:projective} gives
$Q(X)+Q(Y)=2\sum_{\{i,j\}}c(1-c)\ge0$.
Since $c\in\{-1,0,1\}$ every summand is nonpositive. Hence
no edge has $c=-1$. Both centered vectors are neutral and
at least one is nonzero. A vector $e$ is neutral exactly when
$\Delta e=0$ on all edges with $c=1$. This imposes no equality
between disconnected components within a corner.

Take a nonzero neutral $e\in H$. The mixed third variation is
\[
 T(e,h,h)=-\sum_{\{i,j\}}\sin(\Delta\theta)\,\Delta e\,(\Delta h)^2 .
\]
For $r\in\R$ put
\[
 x_i(r)=r\cos\theta_i-e_i\sin\theta_i,\qquad
 y_i(r)=r\sin\theta_i+e_i\cos\theta_i .
\]
Both vectors are neutral for every $r$. On edges with $c=0$, expanding
the squared difference of $(r+\mathrm i e_i)e^{\mathrm i\theta_i}$
gives
\[
 (\Delta x)^2+(\Delta y)^2
 =2r^2+e_i^2+e_j^2+2r\sin(\Delta\theta)\,\Delta e .
\]
On the remaining edges $\Delta e=0$. Thus, with $C$ denoting the
left side below at $r=0$ and $S=\sum_{\{i,j\}}(\Delta e)^2$,
\begin{equation}\label{eq:trace}
 T(e,x(r),x(r))+T(e,y(r),y(r))=C-2r^2DV(\theta)[e]-2rS .
\end{equation}
Stationarity kills the quadratic term. Connectivity and $e\ne0$ in
$H$ give $S>0$. For $r=(C+1)/(2S)$ the sum is $-1$. Center the
vector giving a negative term. Its edge differences are unchanged,
giving \eqref{eq:criterion} on $H$. Both variations are defined
on individual vertices, so the argument also covers split corners.

Translate $\theta$ to the origin. Corollary~\ref{cor:secants} and
the null pullbacks of Section~\ref{sec:analysis} give the remaining
hypotheses of Lemma~\ref{lem:cone}. Finally take the countable union
and lift along the conserved mean.
\end{proof}

\paragraph{A split example.}
Use four corners of sizes $10,15,10,15$ with complete adjacent
interfaces. Split each size-$10$ corner into two disjoint $5$-cliques,
and use a clique at each other corner. Every degree is $34$.
Here $d(G)=34/49>\mu_0$ and $b=0.7$. The square is balanced with
six components within the corners and five neutral directions on $H$.
Thus the three rigid shifts miss two neutral directions. In fact the
cubic on this five-dimensional kernel cannot be a product of three
linear forms. Any three such forms have a common nonzero kernel vector
$e$, forcing $T(e,h,h)=0$ for every neutral $h$, contrary to
\eqref{eq:trace} and the choice of $r$ above.

\section{Which equilibria survive the Hessian test?}\label{sec:transfer}

It remains to exclude nonsynchronous equilibria other than squares and those covered by Lemma~\ref{lem:ordinary}. We check which steps of Part~\ref{part:static} require local minimality. Rotating a set of vertices gives zero torque and a
nonnegative second variation across the cut. These follow by summing
the equilibrium equations and testing the Hessian on the indicator
of the set. The more general trial variations use the same two facts
with arbitrary multipliers and directions. Rotations and reflections
preserve both. The third conclusion of Lemma~\ref{lem:necessary},
vanishing of the cubic on the Hessian kernel, can fail here.
We therefore retain the squares treated in Section~\ref{sec:square}
and dispense with the neighbourhood exclusion of
Proposition~\ref{prop:tangent}.

For example, place the vertices of the cycle $C_4$ at
$0,\pi/2,\pi,3\pi/2$ in cyclic order. The two torques at each
vertex cancel and the Hessian is zero. Thus even at $b=3/4$ a nonsynchronous square can have a positive semidefinite Hessian.

\begin{proposition}\label{prop:transfer}
For $b\ge\mu_0$, every equilibrium with positive semidefinite Hessian
is supported on a square.
\end{proposition}

\begin{proof}
Suppose there is a counterexample. In the notation of
Section~\ref{sec:necessary}, with the diagonal included in $A$,
our assumptions on the phases are exactly
\begin{equation}\label{eq:replacement}
 D>0,\qquad \sum_j A_{ij}s_{ij}=0\quad(\text{all }i),\qquad
 H_\theta(v)=\sum_{\{i,j\}\in E}c_{ij}(v_i-v_j)^2\ge0
 \quad(\text{all }v).
\end{equation}
Indeed, equality in $|\rho_4|\le1$ holds exactly on squares.
Throughout we use $0<D$ directly in place of the stronger cutoff
$D>D_*$ from Section~\ref{sec:tangent}.

\paragraph{Trial inequalities.}
Taking a single vertex as the cut gives $\sum_j A_{ij}c_{ij}\ge1$.
Since $b>1/2$ gives connectedness and $D>0$ excludes synchrony,
the semicircle argument for \eqref{eq:firstdisk} yields $r\le1-b$.
For the general trials, the proof of \eqref{eq:envelope} gives
Lemma~\ref{lem:sector-envelope} under \eqref{eq:replacement}.
Indeed, multiply the expression $\mathcal K$ of \eqref{eq:sector-cost}
by $A_{ij}$ and average over ordered pairs. The sine term vanishes,
factoring the positive semidefinite matrix gives a sum of Hessian
tests, and the two nonnegative weights use the closed degree. Hence
\begin{equation}\label{eq:dual}
 2\nu\,\mathbb E w\le\mathbb E[A_{ij}\mathcal K]\le\mathbb E P
 \qquad(\nu\le b,\quad P\ge\max(\mathcal K,0)).
\end{equation}

\paragraph{Localization.}
At the fixed floor $\alpha=.6929$, the weighted trial of
Section~\ref{sec:necessary} in \eqref{eq:dual} gives
\[
 \alpha(1-.46677r)\le .75040-.91210r+.74742r^2.
\]
The difference of the right and left sides is convex and negative at
$.115$ and $.5$, so $r\le1-b<.5$ implies $r<.115$.
In the proof of Lemma~\ref{lem:second} use $\alpha<3/4$ even if
$b\ge3/4$. Padding the missing edges to row sum $n(1-\alpha)$
uses nonnegative diagonal weights. The force identity follows from
stationarity and the principal-axis test follows from the Hessian
bound. Thus
\[
 (2\alpha-1)^2r^2\le [(1-\alpha)(1+s)-r^2](3-4\alpha-s)/2 .
\]
The bracket is positive since $r\le1-\alpha$, so $s\le.2284$.

In Section~\ref{sec:localize} the two fourth-harmonic tests use Gram
squares, degree slacks, moment bounds and Hessian tests. Their
equalities are trigonometric identities and consequences of zero
torque. Thus $|\rho_4|>.6$ and then $|\rho_4|>.9$ as before.
Rotate to $\rho_4=1-D$, then use quarter turns and reflection to
arrange $0\le Y\le X$ for $X+\mathrm iY=\rho_1$. The four projection
tests start from $X<.115$, $X+Y<.163$ and
$|\operatorname{Re}\rho_2|\le.2284$. They yield $X\le.048$ and
$X+Y\le.055$, giving the two bounds of
Proposition~\ref{prop:global-localization} that we need,
\[
 0<D<.1,\qquad r^2\le .048^2+.007^2=.002353.
\]

\paragraph{Sector masses.}
Keep the aligned phases and assign the nearest quarter turns as in
Section~\ref{sec:sectors}. Carry the chosen labels, including any ties,
through the symmetries giving $x,y\ge0$ and $z\le x-y$ in
\eqref{eq:sector-inverse}. For the sector trial use $\nu=\mu_0$
in \eqref{eq:dual}. The terms involving $\mathbb E\sin4\theta$
vanish, the averaged quadratic term is nonpositive, and
$\mathbb E\sin^2(2\theta)=D/2$. This proves the implication
\eqref{eq:sector-row} for $F_0$ and, by reflection, its counterpart
for $F_1$. The successive algebraic bounds on $F=\max(F_0,F_1)$
and the masses therefore give
\begin{align*}
 x,y&\le .09,\qquad |z|\le .2284+D/2,\qquad F\le .122D,\\
 D\le.005&\quad\Longrightarrow\quad x+y\le.052,\qquad F\le.097D.
\end{align*}

\paragraph{Large deficits, $.005\le D<.1$.}
The proof of Lemma~\ref{lem:sector-face} first uses $F\le.122D$,
then applies \eqref{eq:sector-row} again with an affine bound on
the same aligned phases. This yields the refined face inequality
and hence the cover by five tetrahedra. After subdivision, the
24 intervals for the eight regions in Proposition~\ref{prop:large-atlas}
supply nonnegative mixtures of the scores in \eqref{eq:sector-score}
that are strictly positive at every labeled angle. Yet
\eqref{eq:dual} with $\nu=\alpha$, dropping the nonpositive quadratic
term as in Lemma~\ref{lem:sector-mixture}, gives for each score
\[
 \mathbb E[h\mathcal S]\le0,\qquad
 h=\tfrac14\sin^2(2\theta),\qquad \mathbb E h=D/8>0.
\]
The mixture coefficients are common to all vertices. Taking the same
mixture of these inequalities gives a contradiction.

\paragraph{Small deficits, $0<D\le.005$.}
The sharper bounds imply \eqref{eq:small-caps}. With the normalization
of Section~\ref{sec:small}, the actual masses $M_j=Nm_j$ therefore
satisfy $M=\sum_v t_v C_v$ in one of twelve tetrahedra. Give each
vertex mass $N/n$, put $L=\mu_0N$, and write $T=\int\omega$ for the
moment denoted by $V$ in \eqref{eq:small-mom}. Alignment and
$8U\omega=1-\cos4t$ give
\[
 \int\sin4t=0,\qquad .7071T\le\int U\omega=ND/8\le.002391,
 \qquad 0<T\le.003382 .
\]
For each corner $v$ use the trial at the actual mass vector $M$.
Include the degree weights of all the corrections in $w$ and set
$\widetilde K=K+\sum_{ae}\lambda_{ae}K_{ae}$. Taking
$P=(\widetilde K)_+$ in \eqref{eq:dual} at $\nu=\mu_0$ and multiplying
by $N^2$ gives $\iint(\widetilde K)_+\ge2L\int w$, with ordered pairs
including the diagonal.

The inequalities \eqref{eq:small-pair} concern $K$. To apply them to
$\widetilde K$, observe that the correction is nonnegative on the
ideal adjacency $A^0$ of same or adjacent sectors. On opposite sectors,
$K_{ae}\le2$ and $\sum_{ae}\lambda_{ae}\le11T$, so
$\widetilde K-K\le22T\le.079$. These signs and the allowance
$.079(1-A^0_{ij})$ in \eqref{eq:small-pair} give
\[
 (\widetilde K)_+\le A^0_{ij}\widetilde K+\mathcal P-.035\omega\omega'.
\]
Integration as in Lemma~\ref{lem:small-pair} yields
\eqref{eq:small-debit} with $.011=.035/2-.0065$.
The interpolation in \eqref{eq:small-mix} is cubic in the barycentric
weights and requires no third-variation condition on the energy.
With the positive scales $\alpha_v$ it gives
\[
 0<.011T^2\sum_v t_v\alpha_v
 \le\int\omega\sum_v t_v\alpha_v\mathcal C_v(M)\le0 .
\]
This contradiction completes the proof.
\end{proof}

Thus every nonsynchronous critical point at this degree floor has a
negative second variation or a nonzero cubic on the Hessian kernel.
In the latter case \eqref{eq:trace} gives the stronger directional
condition needed for the dynamical conclusion.

\section{An open basin below the threshold}\label{sec:basin}

The Hessian gap in Section~\ref{sec:lower} gives an open basin once we remove common rotation.

\begin{proposition}\label{prop:lower}
For every $\tau<\mu_0$ there is a finite simple graph with
$\delta(G)/(n-1)\ge\tau$ and a nonempty open set in $\R^n$ from
which every solution converges to a nonsynchronous equilibrium.
In particular $\mu_g\ge\mu_0$.
\end{proposition}

\begin{proof}
Fix $\tau<\mu_0$ and take the graph and equilibrium $\theta$ from
Proposition~\ref{prop:s7-lower}. The key to attraction is the strict
Hessian bound in its proof. Indeed, \eqref{eq:s7-lift} controls both
the cluster means and the deviations within each cluster. Fixing a
vertex $a_0$, we obtained $\eta>0$ such that
\[
 H_\theta(u)\ge\eta\norm u^2\qquad\text{whenever }u_{a_0}=0.
\]
For $v\in H=\one^\perp$ put $u=v-v_{a_0}\one$. The edge differences
are unchanged, so
\[
 H_\theta(v)=H_\theta(u)\ge\eta\big(\norm v^2+n v_{a_0}^2\big)
 \ge\eta\norm v^2 .
\]

Put $p=P\theta$. Along a solution $x(t)$ the centered displacement
$z=Px-p$ satisfies $\dot z=F_p(z)=F(p+z)$, since the field takes
values in $H$ and is invariant under common shifts. Thus $F_p(0)=0$
and $\ip v{DF_p(0)v}=-H_\theta(v)\le-\eta\norm v^2$ on $H$.
By differentiability there is an $r>0$ such that
$2\ip z{F_p(z)}\le-\eta\norm z^2$ whenever $\norm z<r$.
Hence $e^{\eta t}\norm{z(t)}^2$ is nonincreasing up to the first
exit from this ball. If $\norm{z(0)}<r$, this precludes exit and
gives exponential convergence to zero.

The set $A=\{x\in\R^n:\norm{Px-p}<r\}$ is open and contains $\theta$.
For each $x\in A$ the unique solution starting at $x$ converges to
$p+\bar x\one$ by conservation of the mean. This limit is a common
shift of $\theta$ and hence nonsynchronous. Thus $A$ has positive
Lebesgue measure and projects to a nonempty open set on $\T^n$.
This argument uses neither of the two cited analytic theorems.
\end{proof}

\section{The dynamical threshold}\label{sec:global}

There may be uncountably many equilibria. We take a countable cover by neighbourhoods on which a single estimate controls all trapped trajectories.

\begin{proof}[Proof of Theorem~\ref{thm:main}\textup{(b)}]
Proposition~\ref{prop:convergence} gives a stationary limit in $H$
for every initial point. By second countability we may cover all
points with a negative curvature direction by countably many balls
from Lemma~\ref{lem:ordinary}. An orbit with limit in such a ball
stays there after some integer time. Its possible initial points
form a null set by the inverse-time estimate in Section~\ref{sec:analysis}.
This argument covers even a continuum of unstable equilibria.

For $b\ge\mu_0>1/2$ every pair of closed neighbourhoods meets,
so $G$ is connected. Proposition~\ref{prop:transfer} forces every
remaining nonsynchronous limit to be a square. Proposition~\ref{prop:square}
excludes their basins up to a null set. Adding the conserved mean gives
the full real-phase conclusion. For $d(G)\ge\mu_0$ we have
$b=d(G)+(1-d(G))/n\ge\mu_0$.
Together with Proposition~\ref{prop:lower}, this proves
$\{\tau:\mathcal U_g(\tau)\}=[\mu_0,\infty)$, including its left endpoint.
Taking the infimum and using part~(a) yields
\[
 \boxed{\displaystyle\mu_g=\mu_c=\mu_0.}
\]
\end{proof}

\section{Formal verification in Lean 4}\label{sec:verify}

\paragraph{From search to a proof.}
The search starts with a desired contradictory inequality and a family
of admissible angular functions. The linear variables include
multipliers of force identities, and positive semidefinite matrices
encode sums of Hessian tests. Sampling the angular domain gives a
tractable optimization problem. A strictly positive margin on sampled
points is useful for finding coefficients, but interpolation can
still fail between the samples. Failed sign checks led to finer regions,
additional constraints, and new choices of the trial field.
The construction at the singular slope was handled algebraically
before checking the remaining polynomial signs.

Once a candidate passed these tests, scripts produced integer or
rational data and Lean declarations. Three checks play different
roles. Identities establish that the symbolic expression being bounded
is the physical expression. Sign proofs check all required intervals,
including boundary values. Covering proofs show that every hypothetical
counterexample is tested by at least one of those bounds. These roles
can be seen in Sections~\ref{sec:localize}--\ref{sec:small}.
In particular, finding a good numerical solution is not a premise
of the final theorem.\formalnote{%
\leanref{CurrentHardFinal}{KuramotoCore.Round12.Current.hard_valid},
\leanref{SectorAssembly}{KuramotoCore.Round12.SectorTrial.critical_eq_of_atlas},
\leanref{SmallJetFastBridge}{KuramotoCore.Round12.SmallArc.Jet.Accelerated.exclusion},
\leanref{Round12Exact}{criticalConnectivity_eq}.}

\subsection{The two analytic hypotheses}\label{sec:inputs}

The Lean theorem for part~(b) is an implication. Its two hypotheses
are the propositions \code{Lojasiewicz} and \code{LimitingSecants}
in the namespace \code{Dynamics.Cited}. We give their content here.
In both, let $E$ be any finite-dimensional real inner product space,
$V:E\to\R$ analytic at every point of $E$, and $g:E\to E$ the
gradient of $V$ everywhere.

\paragraph{\L{}ojasiewicz gradient inequality.}
For every $p\in E$ with $g(p)=0$, there exist $0<a<1$, $c>0$ and
$r>0$ such that for all $z\in E$,
\[
 \norm{z-p}<r\quad\Longrightarrow\quad
 c\,|V(z)-V(p)|^{1-a}\le\norm{g(z)} .
\]
We use the local inequality in Haraux~\cite[Theorem~0.2]{Haraux}.
The constants and the exponent may depend on $p$.

\paragraph{Kurdyka--Mostowski--Parusi\'nski limiting secants.}
Suppose $g(0)=0$. For every $X:\R\to E$ with $X(0)\ne0$,
$\dot X(t)=-g(X(t))$ at every $t\ge0$ and $X(t)\to0$ as
$t\to\infty$, there is an $e\in E$ such that
\[
 \norm e=1,\qquad \norm{X(t)}^{-1}X(t)\longrightarrow e
 \quad(t\to\infty).
\]
The finite-length assertion in~\cite[Theorem~7.1]{KMP} implies this
limit by the arc-length argument of Corollary~\ref{cor:secants}.

These are precisely the hypotheses in
\href{https://github.com/tch-netizen/kuramoto-critical-connectivity/blob/fc3bfde6be19f7831fe3b44542c8d64cddf7cc26/dynamics/lean/CitedTheorems.lean}{\code{dynamics/lean/CitedTheorems.lean}}.
Neither is a Lean axiom. The formalization supplies the analytic
and differential hypotheses for the energy, constructs the global
flow, and proves the measure and graph arguments. Part~(a) and
Propositions~\ref{prop:transfer} and~\ref{prop:lower} are independent
of both analytic inputs.

\subsection{Static sources and checks}

The \href{https://github.com/tch-netizen/kuramoto-critical-connectivity}{public repository}
contains the verification drivers and source manifests. For
Part~\ref{part:static} we use commit
\href{https://github.com/tch-netizen/kuramoto-critical-connectivity/tree/0f7b7a11c82d91cceb10f426a03019ffa6849dad}{\texttt{0f7b7a11c82d91cceb10f426a03019ffa6849dad}}.
The graph definitions are in \term{lean/KuramotoCore.lean}.
The critical threshold is in \term{lean/CriticalThreshold.lean}.
The static equality is in \term{lean/Round12Exact.lean}.
All 1,439 proof files in \term{lean/} match the snapshots of the full
verification run byte for byte. The run checked the theorem in a clean
directory using no earlier project objects.

The toolchain is Lean 4.19.0~\cite{lean} with Mathlib~\cite{mathlib}
at commit \term{c44e0c8ee63ca166450922a373c7409c5d26b00b}. The other
package revisions are fixed by the Lake manifest. With Git, elan and
Python 3.10 or later, the following commands reproduce the static build. On Windows, \term{python} can replace
\term{python3}.
{\small
\begin{verbatim}
git clone https://github.com/tch-netizen/kuramoto-critical-connectivity.git
cd kuramoto-critical-connectivity
git checkout 0f7b7a1
elan toolchain install leanprover/lean4:v4.19.0
python3 scripts/verify.py --hashes-only
lake exe cache get
python3 scripts/verify.py --jobs 2
\end{verbatim}
}
The last command takes several hours on a workstation. It compiles the
1,439 proof modules in import order with a fresh object directory and
rejects compiler errors or warnings in the proof. A separate process
checks the six statements in \term{Challenge.lean} with Mathlib alone.
Only that file has deliberate proof placeholders. The final probe
imports \term{Solution}, which imports \term{Round12Exact}. It checks
the axiom lists for all six proved statements. For the original
equality it also checks the type explicitly.
\begin{quote}\small
\begin{verbatim}
example : KuramotoCore.criticalConnectivity =
    KuramotoCore.S7Explicit.mu0 := criticalConnectivity_eq
#check @criticalConnectivity_eq
#print axioms criticalConnectivity_eq
\end{verbatim}
\end{quote}
The resulting axiom list is exactly
\[
 \texttt{[propext, Classical.choice, Quot.sound]} .
\]
The separate full audit also queried the 12,677 public theorems and
lemmas in the dependency closure. The release driver needs only the
final probe to check the dependencies of the equality. The trusted
components include the Lean kernel, the installed toolchain and the
imported compiled packages. Hashes identify the sources. They cannot
certify that the formal statement captures the intended question.
For that purpose we give Table~\ref{tab:core} and the statement audit
in the source package.

\subsection{Dynamical sources and checks}\label{sec:dyn-checks}

The \href{https://github.com/tch-netizen/kuramoto-critical-connectivity/tree/fc3bfde6be19f7831fe3b44542c8d64cddf7cc26/dynamics}{dynamical proof} is at commit
\href{https://github.com/tch-netizen/kuramoto-critical-connectivity/tree/fc3bfde6be19f7831fe3b44542c8d64cddf7cc26}{\texttt{fc3bfde6be19f7831fe3b44542c8d64cddf7cc26}}.
The static Lean sources at the two commits are byte-identical.
The standalone statement is in \code{DynamicalChallenge.lean}.
The file \code{ChallengeMatch.lean} identifies its definitions with
the internal ones by definitional equality. The proof in
\code{DynamicalSolution.lean} then applies the main result.
The table lists the corresponding declarations. The prefix
is \code{Dynamics.Quarter}.

\begin{center}\small
\begin{tabular}{@{}ll@{}}
\toprule
Result & Lean declaration\\
\midrule
Proposition~\ref{prop:transfer} & \code{flatTransfer_mu0}\\
Proposition~\ref{prop:lower}, open basin & \code{nonsync_open_basin_mu0}\\
Lower bound & \code{lowerFamily_mu0}\\
All sufficient thresholds & \code{universalDynamics_iff_mu0_le}\\
Threshold and endpoint & \code{exact_dynamic_threshold}\\
Equality with the static threshold & \code{dynamicalThreshold_eq_static}\\
\bottomrule
\end{tabular}
\end{center}

\paragraph{Transferring the static proof.}
The replay begins with a predicate defined in \code{FlatInputs}.
Its local name is \code{Dynamics.Inputs.IsLocalMinimum}, and it denotes
exactly the three conditions in \eqref{eq:replacement}.
Five new lemmas supply the vertex conditions, the Hessian test,
invariance under rotation and reflection, and a contradiction when
the fourth harmonic has modulus one. The last lemma uses $D>0$.

Starting from eight statements, \code{FlatTransport} traces the
dependencies affected by this change, including the auxiliary
predicates for aligned phases and sector masses. The resulting list
contains 313 declarations from 121 modules. The predicate and the
five lemmas account for six of them. For the other 307 the procedure
substitutes names in the original types and proof terms or definition
bodies. \code{FlatRecheck} sends each new declaration through
\code{Lean.addDecl} for kernel checking. Unchanged arithmetic results
are used directly. The two contradictions in Section~\ref{sec:transfer}
are combined in \code{FlatFinish}.

\paragraph{Reproduction.}
In a fresh clone, run the following commands from the repository root.
The first Python command checks both inventories. The second rebuilds
the proofs and checks the statements and axiom reports.
{\small
\begin{verbatim}
git checkout fc3bfde
python3 scripts/verify_dynamics.py --hashes-only
python3 scripts/verify_dynamics.py --jobs 2
\end{verbatim}
}
All ten jobs of
\href{https://github.com/tch-netizen/kuramoto-critical-connectivity/actions/runs/49216417740}{GitHub Actions run \texttt{49216417740}}
passed at this commit. Eight jobs rebuilt the static proof. The ninth
compiled all 60 dynamical modules. The tenth checked the exact types
and axiom lists of \code{exact_dynamic_threshold},
\code{Dynamics.Challenge.solution}, \code{lowerFamily_mu0},
\code{flatTransfer_mu0} and \code{universalDynamics_iff_mu0_le}.
Each had exactly the three kernel dependencies displayed above.
The two analytic hypotheses remain visible in the types of the
dynamical threshold results.

\section{Discussion}\label{sec:discussion}

The seven-cluster construction predicts where the upper bound becomes sharp. Its limiting proportions make one direction of a quadratic estimate degenerate. Section~\ref{sec:small} keeps the corresponding square exact.\formalnote{%
\leanref{QuarterSupport}{KuramotoCore.QuarterSupport.hessian_rank_nonpos},
\leanref{S7LeadingForm}{KuramotoCore.S7Analytic.preScaledForm_zero},
\leanref{SmallJetStar}{KuramotoCore.Round12.SmallArc.Jet.starLead_eq}.}

The degree bound restricts the possible limits. At a nonsynchronous square, connectivity alone makes the basin null. The key is to test relative motions within each corner as well as the three shifts between corners.

Can a short analytic argument replace the sign checks in Sections~\ref{sec:localize}--\ref{sec:small}? Must nonsynchronous local minima approaching the threshold reproduce the phase and edge distributions of the seven-cluster family?

\paragraph{Provenance and use of AI.}
Ting-Chun Huang designed and directed the research and takes responsibility as sole author. OpenAI Codex autonomously generated the mathematical arguments and Lean code, ran the searches and verification, and drafted the manuscript. A separate AI review without access to the research conversation checked only the static statement and the non-circularity of the scalar definition. This review did not constitute external peer review.

\paragraph{Acknowledgements.}
The author acknowledges Kevin P. O'Keeffe's work on the seven-cluster
construction and trial rotations, his communication of the independent
proof~\cite{OKindependent}, the earlier work on synchronization
cited in Section~\ref{sec:intro}, and the Lean and Mathlib communities
for the infrastructure used in the verification.

\bibliographystyle{plain}
\bibliography{references}

\clearpage
\appendix
\section{Lean declarations for the static proof}\label{app:lean}

Each row links back to the proof. At commit \texttt{0f7b7a1}, read a pair
\emph{file, name} as \term{lean/file.lean} and \term{KuramotoCore.name}.
The declaration \term{criticalConnectivity_eq} in \term{Round12Exact}
has no namespace prefix. Section~\ref{sec:verify} gives the verification commands.

\begingroup
\setlength{\LTleft}{0pt}
\setlength{\LTright}{0pt}
\setlength{\tabcolsep}{3pt}
\fontsize{8.2pt}{10.1pt}\selectfont
\begin{longtable}{@{}>{\raggedleft\arraybackslash}p{26pt}>{\raggedright\arraybackslash}p{\dimexpr\linewidth-32pt\relax}@{}}
\toprule
\textbf{Ref.}&\textbf{Source file and declaration}\\
\midrule
\endfirsthead
\toprule
\textbf{Ref.}&\textbf{File and declaration (omitting \texttt{lean/}, \texttt{.lean} and the \texttt{KuramotoCore.} prefix)}\\
\midrule
\endhead
\bottomrule
\endfoot
\leanrows
\end{longtable}
\endgroup

\end{document}